\documentclass[a4paper,11pt]{article}
\usepackage[left=30mm, top=30mm, right=30mm, bottom=30mm, nohead, nofoot]{geometry}
	
    \usepackage{float}
	\usepackage{amsmath,amsfonts,amssymb,amsthm,mathtools} 
	\usepackage{icomma} 
	
	\usepackage{wrapfig} 
	\usepackage{rotating}
    \usepackage{subfigure}
	\usepackage{hhline}
	\usepackage{lscape}
	\usepackage[usenames,dvipsnames,svgnames,table,rgb]{xcolor}
	
	\usepackage{enumitem}
	\setlist{nolistsep, leftmargin=5mm}
	
	\usepackage{array,tabularx,tabulary,booktabs} 
	\usepackage{longtable} 
	\usepackage{multirow} 
	
	\usepackage{multicol} 
	
	\usepackage{extsizes} 
	\usepackage{geometry} 
    \usepackage{hyperref}
	
	\usepackage{setspace} 
	\usepackage{lastpage} 
	\usepackage{soul} 
	\usepackage{bbding}
	\usepackage{hyperref}
	\usepackage[usenames,dvipsnames,svgnames,table,rgb]{xcolor}
	\hypersetup{ 
	colorlinks=true, 
	linkcolor=black, 
	citecolor=black, 
	filecolor=black, 
	urlcolor=ForestGreen 
	}
	
	\usepackage{environ}
	\makeatletter
	\newsavebox{\measure@tikzpicture}
	\NewEnviron{scaletikzpicturetowidth}[1]{%
	\def\tikz@width{#1}%
	\begin{lrbox}{\measure@tikzpicture}%
	\BODY
	\end{lrbox}%
	\pgfmathparse{#1/\wd\measure@tikzpicture}%
	\BODY
	}
	\makeatother
	
    \usepackage{verbatim}
	
	\usepackage{attachfile2}
	\attachfilesetup{appearance=true,
	color=0 0 0
	}
	
	\usepackage{forest} 
	\usepackage{vowel} 
	\usepackage{philex} 

	\usepackage{sectsty}
	\sectionfont{\normalsize}
	\subsectionfont{\normalsize}
	\usepackage{titlesec}
	\newlength{\bibitemsep}
	\newlength{\bibparskip}
	\let\oldthebibliography\thebibliography
	\renewcommand\thebibliography[1]{%
	\oldthebibliography{#1}%
	\setlength{\parskip}{\bibitemsep}%
	\setlength{\itemsep}{\bibparskip}%
	}
\usepackage{tikz}

\usepackage{pstricks}
\usetikzlibrary{arrows.meta, positioning, decorations.pathreplacing}
\usetikzlibrary{patterns}
\usepackage{alltt}
\usepackage{amsthm}
\usepackage{amssymb}
\usepackage{amsmath}
\usepackage{tikz-cd}
\usepackage{hyperref}
\usepackage{xcolor}

\newtheorem{theorem}{Theorem}[section]
\newtheorem*{Theorem}{Theorem}
\newtheorem*{Corollary}{Corollary}
\newtheorem{lemma}[theorem]{Lemma}
\newtheorem{corollary}[theorem]{Corollary}
\newtheorem{proposition}[theorem]{Proposition}

\newtheorem{remark}[theorem]{Remark}
\newtheorem{definition}[theorem]{Definition}
\newtheorem*{notation}{Notation}

\newcommand{\Cr}[1]{\mathcal{#1}} 
\newcommand{\tens}{\otimes} 

\begin{document}

\title{Cactus actions on short semistandard tableaux and modified Bender–Knuth involutions.}
\author{Igor Svyatnyy\footnote{\textsc{Igor \, K. \, Svyatnyy: \, National\, Research\, University\, Higher\, School\, of\, \,Economics, \,Usacheva\, Street 6,\, 119048,\, Moscow,\, Russia.}\, \texttt{igor.svyatnyy@outlook.com}}}

\definecolor{zzttqq}{rgb}{0.26666666666666666,0.26666666666666666,0.26666666666666666}
\definecolor{cqcqcq}{rgb}{0.7529411764705882,0.7529411764705882,0.7529411764705882}
\maketitle

\begin{abstract}

Let $\Cr{B}$ be a crystal arising from a finite-dimensional representation of a semisimple Lie algebra $\mathfrak{g}$. The cactus group $\mathcal{C}_N$ acts on $\Cr{B}^{\otimes N}$, see \cite{Henriques_Kamnitzer}. If $\Cr{B}$ is a generalized minuscule crystal (i.e.\ a sum of minuscule crystals), then the local generators $\mathbf{t}_i\in\mathcal{C}_N$ found in \cite{Chmutov} act on $\Cr{B}^{\otimes N}$ by well-known local van Leeuwen moves \cite{Leeuwen}. The exterior algebra $\Lambda\mathbb{C}^n$ carries natural structures of $A_{n-1}$, $B_n$, and $D_n$-modules. We study the action of the local generators $\mathbf{t}_i$ on the $N$-th tensor power of the crystals arising from $\Lambda\mathbb{C}^n$. In \cite{Westbury}, this action was explicitly described in type $A$ using Bender--Knuth involutions on semistandard Young tableaux. We give an analogous description in types $B$ and $D$ via modified Bender--Knuth involutions on suitable subsets of semistandard Young tableaux. As a secondary result, we present coordinate formulas for the action of $\mathbf{t}_i$ on the tensor power of a generalized minuscule crystal in types $A_n$, $B_n$, and $C_n$.

\end{abstract}

\tableofcontents

\section{Introduction}

\subsection{Background}

We use conventions for crystals established in \cite{Henriques_Kamnitzer}. For
each dominant integral weight $\lambda$ of a semisimple Lie algebra
$\mathfrak{g}$, denote by $\Cr{B}_{\lambda}$ the highest-weight crystal that
arises from the highest-weight module $V_\lambda$. Denote by $P$ and $P_+$ the
weight lattice and the set of dominant integral weights of $\mathfrak{g}$. Let
$W$ be the Weyl group of $\mathfrak{g}$. A crystal $\Cr{B}_{\lambda}$ is called
\textit{minuscule} if $\lambda$ is a \textit{dominant minuscule} weight, see
page 2 of \cite{Lenart}.

We call $\Cr{B}_{msq}$ a \textit{generalized minuscule crystal} if it is a direct
sum of distinct minuscule crystals, i.e.
$\Cr{B}_{msq} = \Cr{B}_{\lambda_1} \oplus \ldots \oplus \Cr{B}_{\lambda_k}$,
where $\lambda_1, \ldots, \lambda_k$ are distinct dominant minuscule weights.
The weights of a minuscule crystal form a single $W$-orbit, so there is exactly
one element of each weight. Then, the underlying set of a minuscule crystal
$\Cr{B}_{\lambda}$ is $W\lambda \subset P$. Since each Weyl orbit has exactly one
dominant integral weight, it follows that the underlying set of
$\Cr{B}_{msq}$ can be treated as a union of the $W$-orbits $W \lambda_i$.

Crystals can be tensored together. The resulting crystal corresponds to the
crystal arising from the tensor product of the respective representations
\cite{Kashiwara_1995}. For a generalized minuscule crystal $\Cr{B}_{msq}$ we
have the decomposition formula
\begin{gather*}
    \Cr{B}_{\lambda} \tens \Cr{B}_{msq}
    = \bigoplus_{\substack{\mu \in \Cr{B}_{msq}\\ \lambda + \mu \in P_+}}
    \Cr{B}_{\lambda + \mu},
\end{gather*}
where the highest-weight element of $\Cr{B}_{\lambda + \mu}$ is
$(b_\lambda, \mu)$. Here $b_{\lambda}$ is a highest-weight element in
$\Cr{B}_{\lambda}$.

As a consequence, we obtain the decomposition formula for the tensor power of a
generalized minuscule crystal
\begin{gather*}
    \Cr{B}_{msq}^{\tens N}
    \cong \bigoplus_{(\mu_1, \mu_2, \ldots ,\mu_N) \in \max\Cr{B}_{msq}^{\tens N}}
    \Cr{B}_{\mu_1 + \mu_2 + \ldots + \mu_N},
\end{gather*}
where
\begin{gather*}
    \max \Cr{B}_{msq}^{\tens N}
    = \Big\{(\mu_1, \mu_2, \ldots, \mu_N) \mid
    \mu_i \in \Cr{B}_{msq},\
    \sum_{i=1}^{k} \mu_i \in P_+\
    \forall k \in \{1,2,\ldots, N\} \Big\}
\end{gather*}
is the set of highest-weight elements of $\Cr{B}_{msq}^{\tens N}$.

The set $\max \Cr{B}_{msq}^{\tens N}$ equals the set of dominant minuscule paths
of length $N$ with the weights from $\Cr{B}_{msq}$, see Section 4.1 of
\cite{Leeuwen}.

In \cite{Henriques_Kamnitzer}, Henriques and Kamnitzer constructed, for crystals
arising from finite-dimensional representations of a semisimple Lie algebra
\(\mathfrak{g}\), a family of functorial isomorphisms called commutors
\[
\sigma_{\Cr{B}_1,\Cr{B}_2}\colon \Cr{B}_1\tens \Cr{B}_2 \to \Cr{B}_2\tens \Cr{B}_1.
\]

Lenart expressed the local van Leeuwen moves (see Section 4.1 of \cite{Leeuwen}
and especially Rule 4.1.1)
\[
\Cr{B}_{\kappa}\tens \Cr{B}_{\omega'}\tens \Cr{B}_{\omega}
\to
\Cr{B}_{\kappa}\tens \Cr{B}_{\omega}\tens \Cr{B}_{\omega'},
\]
where \(\kappa\in P_+\) and \(\omega, \omega'\) are dominant minuscule weights,
as compositions of these commutors, see Corollary 4.2 in \cite{Lenart}.

Later, Westbury \cite{Westbury}, in Definition 3.1, introduced, for arbitrary
(normal) crystals \(A,B,C\), the notion of a \textit{local rule}
\[
\tau_{B,C}^{A}\colon A \tens B \tens C \rightarrow A \tens C \tens B
\]
defined as a composition of commutors by the same formula as local van Leeuwen move in
(\cite{Lenart}, Corollary 4.2).

Using the family of commutors, one defines an action of the cactus group
$\Cr{C}_N$ by automorphisms on the tensor power of a crystal
\(\Cr{B}^{\tens N}\), see Section 3.1 of \cite{Henriques_Kamnitzer}. In the work
of Michael Chmutov, Max Glick, and Pablo Pylyavskyy, an alternative description
of the cactus group $\Cr{C}_N$ in terms of local generators $\mathbf{t}_i$ was
presented, see Theorem 1.8 in \cite{Chmutov}. The generator $\mathbf{t}_i$ acts
on $\Cr{B}^{\tens N}$ by the local rule
$\tau_{\Cr{B}, \Cr{B}}^{\Cr{B}^{\tens(i-1)}}$ defined in \cite{Westbury}.

The main purpose of this work is to realize the action of the local generators
$\mathbf{t}_i \in \Cr{C}_N$ on $\Cr{B}_{msq}^{\tens N}$ in concrete tableau
models. It is clear from Schur's lemma (see \cite{Henriques_Kamnitzer}) that
automorphisms of crystals permute the connected components with the same highest
weight. Hence it suffices to compute the action of $\mathbf{t}_i$ on the set of
highest-weight elements of $\Cr{B}_{msq}^{\tens N}$. We will see that, for
concrete generalized minuscule crystals, the sets
$\max \Cr{B}_{msq}^{\tens N}$ can be expressed in terms of subsets of
semistandard Young tableaux so that the action of $\mathbf{t}_i$ in these
tableau models is a variation of the Bender-Knuth involution.

For $\mathfrak{g} = A_n, B_n, C_n$, we will also present the explicit coordinate
formulas for the action of local generators $\mathbf{t}_i$ on an arbitrary tensor
power $\Cr{B}_{msq}^{\tens N}$.

\subsection{Tableau models}

For an \(n\)-dimensional vector space \(V\), its exterior algebra \(\Lambda V\)
has a natural structure of an \(A_{n-1}\)-, \(B_n\)-, or \(D_n\)-module. In types
\(B\) and \(D\), the corresponding crystals are generalized minuscule crystals.
In type \(A\), we consider the truncated exterior algebra
\(\bigoplus_{k=0}^{n-1}\Lambda^{k}V\); its crystal, denoted by
\(\Cr{B}_{\Lambda}\), is also a generalized minuscule crystal, whereas the crystal
corresponding to the full \(\Lambda V\) is not. In type \(B\), the crystal
corresponding to \(\Lambda V\) (equivalently, to the highest-weight module
\(V_{\Lambda_n}\cong \Lambda V\)) is denoted by \(\Cr{B}_{\Lambda_n}\), and in
type \(D\) it is denoted by \(\Cr{B}_{S}\). In each case we consider the
\(N\)-th tensor power of the respective generalized minuscule crystal. For each
of these crystals, the set of highest-weight elements is indexed by a subset of
the set of semistandard Young tableaux. We now define these subsets separately,
independently of the crystal context.

We begin with the necessary combinatorial definitions.

A \textbf{short Young diagram of type $B$ (resp. $D$) of height $N$ and width $n$} is a Young diagram with at most $n$ columns whose first column contains at most $N/2$ cells (resp. whose first two columns contain at most $N$ cells). We denote the set of such diagrams by $\operatorname{SYD}^{B}(N,n)$ (resp. $\operatorname{SYD}^{D}(N,n)$).

Let $\operatorname{SSYT}(N,n)$ denote the set of semistandard Young tableaux with entries in $\{1,\dots, N\}$ and at most $n$ columns. For $k\ge 1$, let
\[
\operatorname{SSYT}^{k}(N,n)\subset \operatorname{SSYT}(N,n)
\]
denote the subset consisting of those tableaux in which each entry $1, \dots, N$ occurs at most $k$ times.  Finally, let $\operatorname{SSYT}(N,n)^{t}$ denote the set of tableaux obtained by transposing the elements of $\operatorname{SSYT}(N,n)$, i.e. the corresponding transposed semistandard Young tableaux with entries in $\{1,\dots, N\}$.

A \textbf{short semistandard Young tableau of type $B$ (resp. of type $D$) of height $N$ and width $n$} is a sequence of Young diagrams $(\nu^{1},\nu^{2},\ldots,\nu^{N})$ such that $\nu^{i}\in \operatorname{SYD}^{B}(i,n)$ (resp. $\nu^{i}\in \operatorname{SYD}^{D}(i,n)$) for all $i$, and such that $\nu^{i}\backslash \nu^{i-1}$ is a horizontal strip for all $i=1,\ldots,N$; here we set $\nu^{0}=\varnothing$. Such a sequence can be viewed as a short Young diagram $\nu^{N}$ filled with numbers from $1$ to $N$, so that the cells of the skew diagram $\nu^{k}\backslash \nu^{k-1}$ are filled with the number $k$. We denote the set of all such tableaux by $\operatorname{SSSYT}^{B}(N,n)$ (resp. $\operatorname{SSSYT}^{D}(N,n)$).

Observe that
\[
\operatorname{SSSYT}^{B}(N, n)\subset \operatorname{SSSYT}^{D}(N,n)\subset \operatorname{SSYT}(N, n).
\]

For $i=1,\ldots,N-1$, let $\tau_{i}$ denote the $i$-th \textit{Bender--Knuth involution} on $\operatorname{SSYT}(N,n)$. It is easy to see that the Bender--Knuth involutions do not preserve the shortness condition, neither for type $B$ nor for type $D$. In this paper we define variations $\tau_{i}^{B}$ and $\tau_{i}^{D}$ on $\operatorname{SSSYT}^{B}(N, n)$ and $\operatorname{SSSYT}^{D}(N, n)$, respectively, which do preserve the corresponding shortness conditions.  Both $\tau_{i}^{B}$ and $\tau_{i}^{D}$ coincide with $\tau_{i}$ whenever $\tau_{i}$ preserves the respective shortness condition. Precise definitions of $\tau_i^{B}$ and $\tau_i^{D}$ can be found in section \ref{Bender-Knuth}.

The main result obtained in this paper is the following. 

\begin{Theorem}[Theorems \ref{th_A1}, \ref{th_B1}, \ref{th_D1}]
There is a natural bijection $\Cr{K}_N^{A}$ (see Propositions \ref{prop_A1} and \ref{prop_A2})  between the sets $\max \Cr{B}_{\Lambda}^{\tens N}$ and $\operatorname{SSYT}^{n-1}(N, n)^{t}$  such that for $a \in \max \Cr{B}_{\Lambda}^{\tens N}$$$(\Cr{K}_N^{A}(\mathbf{t}_i \cdot a))^{t} = \tau_i(\Cr{K}_N^{A} (a)^{t}).$$

There is a natural bijection $\Cr{K}_N^{B}$ (see Propositions \ref{prop_B1} and \ref{prop_B2}) between the sets $\max \Cr{B}_{\Lambda_n}^{\tens N}$ and $\operatorname{SSYT}^{B}(N, n)^{t}$ such that for $a \in \max \Cr{B}_{\Lambda_n}^{\tens N}$ $$(\Cr{K}_N^{B}(\mathbf{t}_i \cdot a))^{t} = \tau_i^{B}(\Cr{K}_N^{B} (a)^{t}).$$

There is a natural bijection $\Cr{K}_N^{D}$ (see Propositions \ref{prop_D1} and \ref{prop_D2}) between the sets $\max \Cr{B}_{S}^{\tens N}$ and $\operatorname{SSYT}^{D}(N, n)^{t}$  such that for $a \in \max \Cr{B}_{S}^{\tens N}$ $$(\Cr{K}_N^{D}(\mathbf{t}_i \cdot a))^{t} = \tau_i^{D}(\Cr{K}_N^{D} (a)^{t}).$$ 

\end{Theorem}

The above result (with a minor deviation) for type \(A\) was mentioned in
section $5.5$ of \cite{Westbury}. Our contribution here is establishing the variations of the
Bender-Knuth involutions that appear in types \(B\) and \(D\). 

\subsection{Coordinate formulas}

As before, let $\mathfrak{g}$ be a complex semisimple Lie algebra with a Cartan subalgebra $\mathfrak{h}$. Denote by $I$ the set of vertices of the Dynkin diagram of $\mathfrak{g}$ and let $R$ be the set of roots of $\mathfrak{g}$. For each root $\alpha$ we denote by $\alpha^\vee$ be the corresponding coroot.  For each $i \in I$ we denote by $\alpha_i$ the corresponding simple root. For $\nu \in P$, consider its decomposition in the basis of $\mathfrak{h}^{*}$ consisting of fundamental weights $\{\Lambda_i\}_{i \in I}$, and denote by $\nu^{(i)}$ the coefficient
of the fundamental weight $\Lambda_i$ in this decomposition, so that
\begin{gather*}
\nu = \sum_{i \in I} \nu^{(i)}\Lambda_i.
\end{gather*}

For a pair $(\lambda, \mu)$, where $\lambda \in P_+$ and
$\mu \in \Cr{B}_{msq}$, we define the set of \textit{free intervals},
denoted by $\mathfrak{F}_{\lambda,\mu}$. Each free interval is a pair
$(F, \theta)$, where $F$ is a maximal by inclusion subset of $I$ such that
$\lambda^{(i)}=0$ for all $i \in F$ and the corresponding set of vertices
forms a connected subdiagram of the Dynkin diagram of $\mathfrak{g}$, and
$\theta$ is a map from $F$ to $\{0,\pm1\}$ such that
$\theta(i)=\mu^{(i)}$ for all $i \in F$.

We say that a free interval $(F, \theta)$ is \textit{positive} if
$\theta \geqslant 0$, and \textit{negative} otherwise. The set of negative
free intervals is denoted by $\mathfrak{F}_{\lambda,\mu}^{-}$. If $\theta \not \equiv 0$, then we call a free interval $(F, \theta)$ 
\textit{non-degenerate}. 

Assuming a natural order on $I$, let $F_{\min}$ and $F_{\max}$ denote the
minimal and maximal elements of $F$. For negative free intervals, let
$j_{\min}$ and $j_{\max}$ denote the minimal and maximal indices
$i \in F$ such that $\theta(i) \neq 0$.  Set $\theta_{min} := \theta(j_{min})$, $\theta_{max} := \theta(j_{max})$ and $ \theta_{sum}:= \sum_{i \in F} \theta(i)$.
If $\mathfrak{g} = A_n, B_n, C_n, D_n$ we have that $I = \{1, \ldots, n\}$ and the order comes from the order on $F \subset I$ on the integers. 

We say that the type of a free interval $(F, \theta)$ is the type of the
Dynkin subdiagram of $\mathfrak{g}$ corresponding to the subset $F$. By
$\mathfrak{F}^{X}_{\lambda,\mu}$ we denote the set of free intervals of type
$X$. By $\mathfrak{F}^{X-}_{\lambda, \mu}$ we denote the subset of negative free intervals of type $X$. 

For non-degenerate free intervals $(F, \theta)$ of types $A,B,C$, we define the
\textit{center of mass} $\mathbf{c}_{(F,\theta)}$ by
\begin{gather*}
\mathbf{c}_{(F,\theta)} =
\begin{cases}
\displaystyle
\sum_{j \in F} \theta(j)\cdot j
 - \min(0, \theta_{\max})\cdot(F_{\max}+1)
 - \min(0, \theta_{\min})(F_{\min}-1),
 & \text{if } F \in \mathfrak{F}_{\lambda,\mu}^{A};\\[1ex]
F_{\max},
 & \text{if } F \in \mathfrak{F}_{\lambda,\mu}^{B};\\[1ex]
F_{\min},
 & \text{if } F \in \mathfrak{F}_{\lambda,\mu}^{C}.
\end{cases}
\end{gather*}

Using the concept of a free interval we obtain the coordinate formulas for the action of  local generators $\mathbf{t}_i \in \Cr{C}_N$ on the highest weight elements of tensor power of the arbitrary generalized minuscule crystal for $\mathfrak{g}= A_n, B_n, C_n$. 

\begin{Theorem}
Let $\mathfrak{g}$ be one of the classical Lie algebras $A_n, B_n, C_n$. Let $\lambda \in P_+$ and $\mu$ be an element in a generalized minuscule crystal $\Cr{B}_{msq}$. Denote by $b_{\lambda}$ the highest weight element of the crystal $\Cr{B}_{\lambda}$. Then, $$\mathbf{hwe}( \Cr{B}_\lambda \tens \Cr{B}_{msq}, b_\lambda \tens \mu) = b_\lambda \tens \mu^*,$$
where 
\begin{gather*}
\begin{split}
    \mu^{*} = \mu - \sum_{(F,\theta) \in \mathfrak{F}_{\lambda, \mu}^{-}} \Big(\sum_{j \in F} \theta{(j)} \Lambda_j - \Lambda_{\mathbf{c}_{(F, \theta)}}\Big) - \\ - \sum_{(F, \theta) \in {\mathfrak{F}^{A,B-}_{\lambda, \mu}}} \min(0, \theta_{\max}) \cdot \langle \alpha_{F_{\max}}, \alpha^{\vee}_{F_{\max} + 1}  \rangle \Lambda_{{F}_{\max}+1} + \min(0, \theta_{\min}) \cdot \langle \alpha_{F_{\min}}, \alpha^{\vee}_{F_{\min} - 1}  \rangle \Lambda_{{F}_{\min}-1} - \\
    - \sum_{(F, \theta) \in {\mathfrak{F}^{C-}_{\lambda, \mu}}} \min(0, \theta_{\max}) \cdot \langle \alpha_{F_{\max}}, \alpha^{\vee}_{F_{\max} + 1}  \rangle \Lambda_{{F}_{\max}+1} +  (|\theta_{sum}|+ 1)\cdot \langle \alpha_{F_{\min}}, \alpha^{\vee}_{F_{\min} - 1}  \rangle \Lambda_{{F}_{\min}-1} 
\end{split}
\end{gather*}
Here $\mathfrak{F}_{\lambda, \mu}^{-}$ is a set of negative free intervals of the pair $(\lambda, \mu)$.  In the formula above we assume that $\Lambda_{0} = \Lambda_{n+1} = 0$ and $\alpha_{0}^{\vee}= \alpha_{n+1}^{\vee} = 0$.
\end{Theorem}

As a direct consequence, we obtain the explicit formula for the action of $\mathbf{t}_i$ on $\max \Cr{B}_{msq}^{\tens N}$.  

\begin{Corollary}
Let $\mathfrak{g}$ be one of the classical Lie algebras $A_n, B_n, C_n$ and $\Cr{B}_{msq}$ be a generalized minuscule crystal. Let $(\mu_1, \mu_2, \ldots, \mu_N) \in \operatorname{max} \Cr{B}_{msq}^{\tens N}$. Then $$\mathbf{t}_i \rhd (\mu_1, \mu_2, \ldots, \mu_N) =(\mu_1,\ldots, \mu_{i-1}, \mu_{i+1}^*,\mu_i^*, \mu_{i+2},\ldots, \mu_N),$$ where $\mu_{i+1}^* \in \Cr{B}_{msq}$ such that for $\lambda  = \mu_1 + \ldots + \mu_{i-1}$: 
\begin{gather*}
\begin{split}
    \mu_{i+1}^{*} = \mu_{i+1} - \sum_{(F,\theta) \in \mathfrak{F}_{\lambda, \mu_{i+1}}^{-}} \Big(\sum_{j \in F} \theta{(j)} \Lambda_j - \Lambda_{\mathbf{c}_{(F, \theta)}}\Big) - \\ - \sum_{(F, \theta) \in {\mathfrak{F}^{A,B-}_{\lambda, \mu_{i+1}}}} \min(0, \theta_{\max}) \cdot \langle \alpha_{F_{\max}}, \alpha^{\vee}_{F_{\max} + 1}  \rangle \Lambda_{{F}_{\max}+1} + \min(0, \theta_{\min}) \cdot \langle \alpha_{F_{\min}}, \alpha^{\vee}_{F_{\min} - 1}  \rangle \Lambda_{{F}_{\min}-1}  - \\
    - \sum_{(F, \theta) \in {\mathfrak{F}^{C-}_{\lambda, \mu_{i+1}}}} \min(0, \theta_{\max}) \cdot \langle \alpha_{F_{\max}}, \alpha^{\vee}_{F_{\max} + 1}  \rangle \Lambda_{{F}_{\max}+1} +  (|\theta_{sum}|+ 1)\cdot \langle \alpha_{F_{\min}}, \alpha^{\vee}_{F_{\min} - 1}  \rangle \Lambda_{{F}_{\min}-1} ,
\end{split}\\
\mu_i^{*} = \mu_{i} + \mu_{i+1} - \mu_{i+1}^{*}
\end{gather*}
Here $\mathfrak{F}_{\lambda, \mu_{i+1}}^{-}$ is a set of negative free intervals of the pair $(\lambda, \mu_{i+1})$.  In the formula above we assume that $\Lambda_{0} = \Lambda_{n+1} = 0$ and $\alpha_{0}^{\vee}= \alpha_{n+1}^{\vee} = 0$.
\end{Corollary}

\subsection{This paper is organized as follows}

\hspace{2mm}\quad In Section~\ref{background_crystals} we provide preliminary material on crystals
and give the decomposition formula for the tensor power of a generalized
minuscule crystal as a direct sum of highest-weight crystals, see Corollary
\ref{cor_2.1}.

In Section~\ref{cactus_group_action} we establish that the local generators of
the cactus group act on the tensor power of a generalized minuscule crystal via
the local moves of van Leeuwen, see Corollary \ref{cor_3.1}.

In Section~\ref{Combinatorial_interpretation} we express the action of the local
generators of the cactus group on certain generalized minuscule crystals using
modified Bender-Knuth involutions on subsets of the set of semistandard Young
tableaux, see Theorems \ref{th_A1}, \ref{th_B1}, \ref{th_D1}.

In Section~\ref{coordinate_formulas} we establish coordinate formulas for the
action of the local generators of the cactus group on the tensor power of an
arbitrary generalized minuscule crystal in types \(A\), \(B\), and \(C\), see Theorem \ref{th_4.1}.

\subsection{Acknowledgments}
I am grateful to my scientific advisor Leonid Rybnikov for drawing my attention to the subject and for the extremely useful discussions and references.

\section{Background on Crystals}
\label{background_crystals}
The aim of this section is to give a brief review of the theory of crystals introduced by Kashiwara. We are going to follow the articles \cite{Henriques_Kamnitzer}, \cite{Kashiwara_1995}, \cite{Joseph}. 

\subsection{Crystals}

This subsection mostly follows the article \cite{Henriques_Kamnitzer}.

We first fix notation. Let $\mathfrak{g}$ be a complex semisimple Lie algebra with Cartan subalgebra $\mathfrak{h}$, and let $\langle \cdot, \cdot \rangle$ denote the canonical pairing between $\mathfrak{h}^{*}$ and $\mathfrak{h}$. Let $R \subset \mathfrak{h}^{*}$ be its finite root system and $R_+$ the set of positive roots. For each $\alpha \in R$, let $\alpha^{\vee}$ be the corresponding coroot. Let $P$ be the weight lattice of $\mathfrak{g}$ and $P_+$ its set of dominant integral weights. Let $I$ be the set of vertices of the Dynkin diagram of $\mathfrak{g}$, and let $\{\Lambda_i\}_{i \in I}$, $\{\alpha_i\}_{i \in I}$, and $\{\alpha_i^{\vee}\}_{i \in I}$ be the fundamental weights, simple roots, and simple coroots, respectively. Finally, let $\{s_i\}_{i \in I}$ be the simple reflections and $W$ the Weyl group they generate.

We first recall the definition of a crystal. The definition here is slightly different from the original one given by Kashiwara \cite{Kashiwara_1995}. That is because in this paper we only consider what Joseph \cite{Joseph} calls ''normal crystals''. For those crystals the original definition can be reduced to the one below.

\begin{definition}
\label{def_1.1}
A \textbf{$\mathfrak{g}$-crystal} (or simply a \textbf{crystal}) is a set $\Cr{B}$ together with maps
    \[
        \operatorname{wt}: \Cr{B} \to P,
        \qquad
        \varepsilon_{i}, \varphi_{i}: \Cr{B} \to \mathbb{Z}
    \]
and \textbf{root operators}
    \[
        \tilde e_i, \tilde f_i : \Cr{B} \sqcup \{0\} \to \Cr{B} \sqcup \{0\},
        \qquad
        \tilde e_i 0 = \tilde f_i 0 = 0,
    \]
for all $i \in I$. Here $0$ is an additional element that does not belong to $\Cr{B}$. They are subject to the following axioms:
\begin{enumerate}
    \item for all $b \in \Cr{B}$ we have $\varphi_i(b) - \varepsilon_i(b) = \langle\operatorname{wt}(b), \alpha_i^{\vee} \rangle$;
    \item $\varepsilon_i(b) = \max \{k: \tilde e_i^{k} b \neq 0 \}$ and $\varphi_i(b) = \max \{k : \tilde f_i^{k} b \neq 0 \}$ for all $b \in \Cr{B}$ and $i \in I$;
    \item if $b \in \Cr{B}$ and $\tilde e_i b \neq 0$, then $\operatorname{wt}(\tilde e_i b) = \operatorname{wt}(b) + \alpha_i$; similarly, if $b \in \Cr{B}$ and $\tilde f_i b \in \Cr{B}$, then $\operatorname{wt}(\tilde f_i b) = \operatorname{wt}(b) - \alpha_i$;
    \item for all $b, b' \in \Cr{B}$ we have $b' = \tilde e_i b \Leftrightarrow b = \tilde f_i b'$.
\end{enumerate}
\end{definition}

One may regard $\Cr{B}$ as the weight basis for some representation of $\mathfrak{g}$, with the root operators representing the actions of the Chevalley generators.

We will need the following operations on crystals. The \textbf{direct sum} of two crystals is their disjoint union, with the crystal structure inherited componentwise. For two crystals $\Cr{A}$ and $\Cr{B}$ we define their \textbf{tensor product} $\Cr{A} \tens \Cr{B}$ as follows:
\[
\Cr{A} \tens \Cr{B} = \{(a, b) \mid a \in \Cr{A},\ b \in \Cr{B}\},
\qquad
\operatorname{wt}(a, b) = \operatorname{wt}(a) + \operatorname{wt}(b).
\]
The root operators are given by the formulas
\[
\tilde e_i (a, b) =
\begin{cases}
(a, \tilde e_i b), & \text{if } \varepsilon_i(b) > \varphi_i(a), \\
(\tilde e_i a, b), & \text{otherwise},
\end{cases}
\qquad
\tilde f_i (a, b) =
\begin{cases}
(a, \tilde f_i b), & \text{if } \varepsilon_i(b) \geqslant \varphi_i(a), \\
(\tilde f_i a, b), & \text{otherwise}.
\end{cases}
\]
We extend these formulas by setting $(a, 0) = (0, b) = 0$.

Crystals can be visualized as coloured oriented graphs. The \textbf{crystal graph} of a $\mathfrak{g}$-crystal $\Cr{B}$ is a coloured oriented graph with vertex set $\Cr{B}$ and arrows
\[
u \overset{i}{\longrightarrow} v
\quad\text{iff}\quad
u, v \in \Cr{B},\ v = \tilde f_i u.
\]
A crystal $\Cr{B}$ is called \textbf{connected} if its crystal graph is connected. The \textbf{connected components} of $\Cr{B}$ are the connected components of the respective crystal graph. A connected component of a crystal is again a crystal, and any crystal is a direct sum of its connected components.

For the restriction to subalgebras, we need the following notation.

\begin{definition}
\label{def_1.5}
Let $J \subseteq I$. The Lie subalgebra $\mathfrak{g}_J \subset \mathfrak{g}$ \textbf{associated with} $J$ is the semisimple subalgebra of $\mathfrak{g}$ generated by $e_i, f_i$ for $i \in J$ together with the Cartan subalgebra $\mathfrak{h}_J$ spanned by $\{\alpha_i^\vee \mid i \in J\}$, where $e_i, f_i$ are the Chevalley generators corresponding to the simple root $\alpha_i$. The weight lattice of $\mathfrak{g}_J$ is given by
\[
P_J := \bigoplus_{i \in J} \mathbb{Z}\,\Lambda_i^{J},
\]
where $\Lambda_i^{J}$ is the restriction of the fundamental weight $\Lambda_i \in P$ of $\mathfrak{g}$ to the Cartan subalgebra $\mathfrak{h}_J$. Note that $\Lambda_i^J = 0$ for $i \notin J$, since $\Lambda_i(\alpha_j^\vee) = \delta_{ij}$ for all $j \in J$.
\end{definition}

Any $\mathfrak{g}$-crystal $\Cr{B}$ naturally gives rise to a $\mathfrak{g}_J$-crystal $\Cr{B}^{J}$. It has the same underlying set $\Cr{B}$ and the structure maps $\varepsilon_i, \varphi_i, \tilde e_i, \tilde f_i$ for $i \in J$. The crystal graph of $\Cr{B}^{J}$ is obtained from the crystal graph of $\Cr{B}$ by erasing the edges corresponding to indices $i \notin J$.

The weight map $\operatorname{wt}_J := \operatorname{res}_J \circ \operatorname{wt}$ is the composition of the weight map $\operatorname{wt}: \Cr{B} \to P$ with the restriction map $\operatorname{res}_J: P \to P_J$ defined by
\[
\operatorname{res}_{J}\Big( \sum_{i \in I} x_i \Lambda_i \Big) = \sum_{i \in J} x_i \Lambda_i^{J}.
\]

We will mostly work with highest weight crystals.

\begin{definition}
\label{def_1.6}
A crystal $\Cr{B}$ is called a \textbf{highest weight crystal of highest weight} $\lambda \in P_+$ if there exists an element $b_\lambda$ (called a \textbf{highest weight element}) such that $\operatorname{wt}(b_\lambda) = \lambda$, $\tilde e_i b_\lambda = 0$ for all $i \in I$, and the whole $\Cr{B}$ is generated by $b_\lambda$ under the operators $\tilde f_i$.
\end{definition}

Evidently, any highest weight crystal is connected. For $\lambda \in P_+$ we denote by $\Cr{B}_\lambda$ the crystal corresponding (in a somewhat complicated way) to the irreducible representation $V_\lambda$ of the Lie algebra $\mathfrak{g}$, see Example 7.1 in \cite{Kashiwara_1995}. Then $\Cr{B}_\lambda$ is a highest weight crystal of highest weight $\lambda$, see Theorem 4.2 in \cite{Kashiwara_1995}.

Following \cite{Henriques_Kamnitzer}, we now define the category \texttt{$\mathfrak{g}$-Crystals}. Its objects are crystals $\Cr{B}$ such that each connected component of $\Cr{B}$ is isomorphic to some $\Cr{B}_\lambda$. Morphisms are the maps between the underlying sets that commute with all the root operators $\tilde e_i, \tilde f_i$ for $i \in I$ and send $0$ to $0$.


The category \texttt{$\mathfrak{g}$-Crystals} is closed under the tensor product operation defined above. This follows from the fact that its objects arise from crystal bases of $U_q(\mathfrak{g})$-modules in the category $\Cr{O}_{int}(\mathfrak{g})$, defined in Section 2.4 of \cite{Kashiwara_1995}. It is also compatible with restriction to the associated semisimple subalgebra, meaning that if $\Cr{B}$ is an object of \texttt{$\mathfrak{g}$-Crystals}, then $\Cr{B}^{J}$ is an object of the category of $\mathfrak{g}_J$-crystals.

From now on the word ``crystal'', unless specifically said otherwise, means an object of \texttt{$\mathfrak{g}$-Crystals}.

We will use the following standard fact.

\begin{proposition}[Schur's lemma]
\label{prop_1.1}
$\operatorname{Hom}(\Cr{B}_\lambda, \Cr{B}_\mu)$ consists only of the identity map when $\lambda = \mu$, and is empty otherwise.
\end{proposition}

Note that the tensor product of crystals is not symmetric, i.e. the map
\[
\text{flip} : \Cr{B}_1 \tens \Cr{B}_2 \to \Cr{B}_2 \tens \Cr{B}_1,
\qquad
(b_1, b_2) \mapsto (b_2, b_1),
\]
is not a morphism of crystals. In \cite{Henriques_Kamnitzer}, Henriques and Kamnitzer, based on an idea of Berenstein, defined natural isomorphisms
\[
\sigma_{\Cr{B}_1, \Cr{B}_2} : \Cr{B}_1 \tens \Cr{B}_2 \to \Cr{B}_2 \tens \Cr{B}_1,
\]
such that $\sigma_{\Cr{B}_1, \Cr{B}_2} \circ \sigma_{\Cr{B}_2, \Cr{B}_1} = 1$ for any crystals $\Cr{B}_1, \Cr{B}_2$. This family of maps is called the \textbf{commutor}.

Later on Kamnitzer and Tingley \cite{Kamnitzer_Tingley} proved that the action of the above commutor on the highest weight elements is given by Kashiwara's involution on the crystal $\Cr{B}_{\infty}$, see \cite{Kashiwara_1995}. Another realization of the commutor was given by Cristian Lenart in \cite{Lenart}.

\subsection{Minuscule crystals. Decomposition of the tensor power of a minuscule crystal.}

A weight $\lambda \in P$ is called \textbf{minuscule} if $\langle \lambda, \alpha^{\vee}\rangle \in \{0, \pm 1\}$ for all $\alpha \in R$. Every weight in the $W$-orbit of a minuscule weight is also minuscule.

The irreducible representation $V_\lambda$ corresponding to the dominant minuscule weight $\lambda$ is called a \textbf{minuscule representation}. It is characterized by the fact that its set of weights $P[V_{\lambda}] \subset P$ is a single $W$-orbit, and each non-zero weight space has dimension $1$. That is, $P[V_\lambda] = W\lambda$ and $\dim V_{\lambda}[\mu] = 1$ for each $\mu \in P[V_\lambda]$.

For the classical Lie algebras, the dominant minuscule weights are classified as follows.

\begin{center}
\renewcommand{\arraystretch}{1.3}  
\begin{tabular}{@{} c >{\centering\arraybackslash}p{5cm} }
\toprule
$\mathfrak{g}$ & Nonzero dominant minuscule weights \\
\midrule
$A_n$ & $\Lambda_i$,\; $1 \leqslant i \leqslant n$ \\
\addlinespace
$B_n$ & $\Lambda_n$ \\
\addlinespace
$C_n$ & $\Lambda_1$ \\
\addlinespace
$D_n$ & $\Lambda_1,\; \Lambda_{n-1},\; \Lambda_n$ \\
\bottomrule
\end{tabular}
\end{center}

We now pass from weights to crystals.

\begin{definition}
    \label{def_2.1}
    A highest weight crystal $\Cr{B}_{\lambda}$ is called \textbf{minuscule} if $\lambda$ is a dominant minuscule weight.
\end{definition}

A minuscule crystal $\Cr{B}_{\lambda}$ can be explicitly described as follows. The underlying set of $\Cr{B}_{\lambda}$ is the $W$-orbit $W\lambda$. For $\mu \in W\lambda$ we define
\begin{equation} \label{minusculeepsphi}
    \varepsilon_i(\mu) =
    \begin{cases}
        1, & \text{if } \langle \mu, \alpha_i^{\vee} \rangle = -1, \\
        0, & \text{otherwise},
    \end{cases}
    \qquad
    \varphi_i(\mu) =
    \begin{cases}
        1, & \text{if } \langle \mu, \alpha_i^{\vee} \rangle = 1, \\
        0, & \text{otherwise}.
    \end{cases}
\end{equation}
The root operators are defined as follows, for any $\mu \in \Cr{B}_\lambda$:
\[
    \tilde f_i(\mu) := s_i(\mu) = \mu - \alpha_i \quad \text{if } \langle \mu, \alpha_i^{\vee}\rangle = 1,
    \qquad
    \tilde e_i(\mu) := s_i(\mu) = \mu + \alpha_i \quad \text{if } \langle \mu, \alpha_i^{\vee}\rangle = -1.
\]
In all other cases, the root operators send $\mu$ to $0$. We identify the underlying set of $\Cr{B}_\lambda$ with $W\lambda \subset P$, so that $\operatorname{wt}(\mu) = \mu$ for all $\mu \in W\lambda$.

It is useful to consider direct sums of distinct minuscule crystals. Distinct dominant weights lie in distinct $W$-orbits, hence the underlying sets of distinct minuscule crystals are disjoint. We use the notation $\Cr{B}_{msq}$ for a crystal that is a direct sum of distinct minuscule crystals, that is,
\[
\Cr{B}_{msq} = \bigoplus_{i=1}^{k} \Cr{B}_{\lambda_i},
\]
where $\lambda_i \neq \lambda_j$ whenever $i \neq j$. The underlying set of such a crystal is
\[
\coprod_{i=1}^{k} W\lambda_i \subset P,
\]
so it may be identified with a subset of the weight lattice. We call such a crystal a \textbf{generalized minuscule crystal}.

We now describe the tensor product of a highest weight crystal with a generalized minuscule crystal.

\begin{proposition}
\label{prop_2.5}
    Let $\Cr{B}_{msq}$ be a generalized minuscule crystal and $\Cr{B}_\lambda$ a highest weight crystal of highest weight $\lambda \in P_+$. Then
    \[
    \Cr{B}_\lambda \tens \Cr{B}_{msq} \cong \bigoplus_{\substack{\mu \in \Cr{B}_{msq}, \\ \lambda + \mu \in P_+}} \Cr{B}_{\lambda + \mu},
    \]
    and the highest weight element of the connected component $\Cr{B}_{\lambda + \mu}$ is of the form
    \[
    (b_\lambda, \mu),
    \]
    where $b_\lambda$ is the highest weight element of $\Cr{B}_\lambda$.
\end{proposition}

\begin{proof}
By the definition of the tensor product, every highest weight element of $\Cr{B}_{\lambda} \tens \Cr{B}_{msq}$ is of the form $(b_{\lambda}, \mu)$, where $\mu \in \Cr{B}_{msq}$. Such an element is a highest weight element if and only if
\[
\tilde e_i (b_\lambda, \mu) = 0 \quad \text{for all } i \in I.
\]
This is equivalent to
\[
\varepsilon_i(\mu) \leqslant \varphi_i(b_{\lambda}) = \langle \lambda, \alpha_i^{\vee} \rangle \quad \text{for all } i \in I.
\]
Using the crystal axiom $\varphi_i(\mu) - \varepsilon_i(\mu) = \langle \mu, \alpha_i^{\vee} \rangle$, we obtain
\[
\langle \lambda + \mu, \alpha_i^{\vee}\rangle = \langle\lambda, \alpha_i^{\vee}\rangle + \varphi_i(\mu) - \varepsilon_i(\mu) \geqslant 0 \quad \text{for all } i \in I,
\]
so $\lambda + \mu \in P_+$.

Conversely, suppose that $\lambda + \mu \in P_+$. Then
\[
\langle\lambda, \alpha_i^{\vee}\rangle + \varphi_i(\mu) - \varepsilon_i(\mu) \geqslant 0 \quad \text{for all } i \in I.
\]
Since $\mu$ belongs to a minuscule crystal, we have $\langle \mu, \alpha_i^{\vee} \rangle \in \{-1, 0, 1\}$ and $\varepsilon_i(\mu), \varphi_i(\mu) \in \{0, 1\}$. In particular, if $\varepsilon_i(\mu) = 1$, then $\varphi_i(\mu) = 0$. Therefore, as $\langle\lambda, \alpha_i^{\vee}\rangle \geqslant 0$, we get
\[
\langle\lambda, \alpha_i^{\vee}\rangle - \varepsilon_i(\mu) \geqslant 0 \quad \text{for all } i \in I,
\]
which means that $\varepsilon_i(\mu) \leqslant \langle \lambda, \alpha_i^{\vee} \rangle = \varphi_i(b_\lambda)$. Hence $\tilde e_i(b_\lambda, \mu) = 0$ for all $i \in I$, so $(b_\lambda, \mu)$ is a highest weight element.
\end{proof}

For a crystal $\Cr{B}$, denote by $\max \Cr{B}$ the set of highest weight elements in $\Cr{B}$.

From Proposition \ref{prop_2.5} we obtain the following description of the highest weight elements of a tensor power.

\begin{corollary}
\label{cor_2.1}
    The set of highest weight elements of the crystal $\Cr{B}_{msq}^{\tens N}$ is given by
    \begin{gather}
    \max \Cr{B}_{msq}^{\tens N} = \Big\{(\mu_1, \mu_2, \ldots, \mu_N) \;\Big|\; \mu_i \in \Cr{B}_{msq},\ \sum_{i=1}^{k} \mu_i \in P_+ \ \forall k \in \{1,2,\ldots, N\} \Big\}.
    \end{gather}
    Thus $\Cr{B}_{msq}^{\tens N}$ admits the following decomposition:
    \begin{gather}
    \Cr{B}_{msq}^{\tens N} \cong \bigoplus_{(\mu_1, \mu_2, \ldots ,\mu_N) \in \max \Cr{B}_{msq}^{\tens N}} \Cr{B}_{\mu_1 + \mu_2 + \ldots + \mu_N}.
    \end{gather}
\end{corollary}

For certain generalized minuscule crystals the set $\max \Cr{B}_{msq}^{\tens N}$ has  nice combinatorial interpretations, which will be discussed in detail in Section \ref{Combinatorial_interpretation}. 


\section{Cactus group action}
\label{cactus_group_action}
In this section we recall the action of the cactus group on tensor powers of crystals, following \cite{Henriques_Kamnitzer}. Following \cite{Chmutov}, we then present an alternative description of the cactus group in terms of local generators and study their action on tensor powers of generalized minuscule crystals.

Recall that for any two crystals $\Cr{A}$ and $\Cr{B}$ there is a commutor
\[
\sigma_{\Cr{A},\Cr{B}} : \Cr{A}\tens\Cr{B} \to \Cr{B}\tens\Cr{A}.
\]
Let $\Cr{B}_1,\Cr{B}_2,\ldots,\Cr{B}_N$ be crystals. For $1\le p\le r<q\le N$ we define a natural isomorphism $\sigma_{p,r,q}$ by
\[
\sigma_{p,r,q} := 1_{\Cr{B}_1\tens\cdots\tens\Cr{B}_{p-1}}
\tens \sigma_{\Cr{B}_p\tens\cdots\tens\Cr{B}_r,\ \Cr{B}_{r+1}\tens\cdots\tens\Cr{B}_q}
\tens 1_{\Cr{B}_{q+1}\tens\cdots\tens\Cr{B}_N}.
\]

Using these isomorphisms, for $1\le p\le q\le N$ we define isomorphisms $s_{p,q}$ recursively by
\[
s_{p,p+1} := \sigma_{p,p,p+1},
\qquad
s_{p,q} := \sigma_{p,p,q}\circ s_{p+1,q} \quad \text{for } q-p>1,
\]
and we set $s_{p,p}:=1$ by convention. The isomorphism $s_{p,q}$ reverses the segment $[p,q]$, i.e. it sends $\Cr{B}_p\tens\cdots\tens\Cr{B}_q$ to $\Cr{B}_q\tens\cdots\tens\Cr{B}_p$.

\begin{notation}
For $p<q$ we denote by $\tilde{s}_{p,q}$ the involutive element of the symmetric group $S_N$ that reverses the segment $[p,q]$:
\[
\tilde{s}_{p,q} =
\begin{pmatrix}
1 & \ldots & p-1 & p & \ldots & q & q+1 & \ldots & N \\
1 & \ldots & p-1 & q & \ldots & p & q+1 & \ldots & N
\end{pmatrix}.
\]
This is the permutation induced by the isomorphism $s_{p,q}$ on the factors.
\end{notation}

\begin{definition}
\label{def_3.1}
Let $\mathcal{C}_N$ be the group with generators $\mathbf{s}_{p,q}$ for $1\le p<q\le N$ and relations:
\begin{enumerate}
    \item $\mathbf{s}_{p,q}^{2} = 1$;
    \item $\mathbf{s}_{p,q}\mathbf{s}_{k,l} = \mathbf{s}_{k,l}\mathbf{s}_{p,q}$ if the intervals $[p,q]$ and $[k,l]$ are disjoint;
    \item $\mathbf{s}_{p,q}\mathbf{s}_{k,l} = \mathbf{s}_{m,n}\mathbf{s}_{p,q}$ if $[p,q]$ contains $[k,l]$, where $m = \tilde{s}_{p,q}(l)$ and $n = \tilde{s}_{p,q}(k)$.
\end{enumerate}
The group $\mathcal{C}_N$ is called the \textbf{cactus group}.
\end{definition}

Let $\Cr{B}$ be a crystal. There is a natural action of the cactus group $\mathcal{C}_N$ on $\Cr{B}^{\tens N}$ by automorphisms. Define the map $\psi_{\Cr{B}} : \mathcal{C}_N \to \operatorname{Aut}(\Cr{B}^{\tens N})$ by
\[
\psi_{\Cr{B}} : \mathbf{s}_{p,q} \mapsto s_{p,q} \in \operatorname{Aut}(\Cr{B}^{\tens N}).
\]
Lemma 3 and Lemma 4 of \cite{Henriques_Kamnitzer} imply that $\psi_{\Cr{B}}$ is a group homomorphism.

In the work of Michael Chmutov, Max Glick, and Pavlo Pylyavskyy \cite{Chmutov} another presentation of the cactus group was given.

\begin{theorem}[Theorem 1.8 in \cite{Chmutov}]
\label{th_3.1}
Let $\mathcal{G}_N$ be the group with generators $\mathbf{t}_i$, $i\in\{1,2,\ldots,N-1\}$. Set
\[
\mathbf{s}_i = \mathbf{t}_1(\mathbf{t}_2\mathbf{t}_1)\ldots (\mathbf{t}_i\mathbf{t}_{i-1}\ldots \mathbf{t}_1).
\]
Then $\mathcal{G}_N$ is the group subject to the relations
\begin{align*}
\mathbf{t}_i^{2} &= 1, \\
\mathbf{t}_i\mathbf{t}_j &= \mathbf{t}_j\mathbf{t}_i, && \text{if } |i - j| > 1, \\
(\mathbf{t}_i\mathbf{s}_{k-1}\mathbf{s}_{k-j}\mathbf{s}_{k-1})^{2} &= 1, && \text{where } i+1 < j < k.
\end{align*}
Moreover, $\mathcal{G}_N$ is isomorphic to the cactus group $\mathcal{C}_N$. The isomorphism is determined by
\[
\mathbf{t}_1 \mapsto \mathbf{s}_{1,2},
\qquad
\mathbf{t}_2 \mapsto \mathbf{s}_{1,2}\mathbf{s}_{1,3}\mathbf{s}_{1,2},
\qquad
\mathbf{t}_i \mapsto \mathbf{s}_{1,i}\mathbf{s}_{1,i+1}\mathbf{s}_{1,i}\mathbf{s}_{1,i-1} \quad \text{for } i>2,
\]
in one direction and
\[
\mathbf{s}_{i,j} \mapsto \mathbf{s}_{j-1}\mathbf{s}_{j-i}\mathbf{s}_{j-1}
\]
in the other.
\end{theorem}

We identify $\mathcal{G}_N$ with $\mathcal{C}_N$ and call the generators $\mathbf{t}_i$ of $\mathcal{C}_N$ the \textbf{local generators}. The action of the local generators $\mathbf{t}_i$ on $\Cr{B}^{\tens N}$ given by $\psi_{\Cr{B}}$ can be expressed as a composition of at most two commutors.

\begin{proposition}[Proposition 3.4 in \cite{Svyatnyy_2026}]
\label{prop_3.2}
Let $\Cr{B}$ be a crystal. The local generators $\mathbf{t}_i$ of $\mathcal{C}_N$, for $i\in\{2,\ldots,N-1\}$, act on $\Cr{B}^{\tens N}$ by the following composition of commutors:
\begin{equation} \label{eq_24}
\psi_{\Cr{B}}(\mathbf{t}_i) = \sigma_{1,1,i} \circ \sigma_{1,i,i+1} \in \operatorname{Aut}(\Cr{B}^{\tens N}),
\end{equation}
where $\sigma_{p,r,q}$ is the isomorphism defined at the beginning of this section.

For $i=1$ the isomorphism $\sigma_{1,1,1}$ is not defined; we set $\sigma_{1,1,1}:=\operatorname{id}$, so that \eqref{eq_24} also holds for $i=1$.
\end{proposition}

\begin{remark}
\label{rem_56}
Note that as $\mathbf{t}_i^2 = 1$, we have $$\psi_{\Cr{B}}(\mathbf{t}_i) = \psi_{\Cr{B}}(\mathbf{t}_i)^{-1} =   \sigma_{1, 1, i+1} \circ  \sigma_{1, i-1, i},$$ since  \begin{gather*}
    \sigma_{1,1,i+1} \circ \sigma_{1,i,i+1} = \sigma_{1,i,i+1}  \circ \sigma_{1,1,i+1} = 1, \qquad  \sigma_{1,1,i} \circ \sigma_{1,i-1,i} = \sigma_{1,i-1,i}  \circ \sigma_{1,1,i} = 1.
\end{gather*}
\end{remark}

Our goal is to study the action of the local generators $\mathbf{t}_i$ of the cactus group $\mathcal{C}_N$ on the $N$-th tensor power of a generalized minuscule crystal $\Cr{B}_{msq}$.  It follows from Schur's lemma \ref{prop_1.1} that an automorphism of a crystal permutes its connected components (which are highest weight crystals) of the same highest weight. Thus it suffices to compute the action of the generators $\mathbf{t}_i$ on the highest weight elements of $\Cr{B}_{msq}^{\tens N}$.

\begin{notation}
Let $b$ be an element of a crystal $\Cr{B}$. We denote the highest weight element of the connected component of $\Cr{B}$ containing $b$ by $\mathbf{hwe}(\Cr{B}, b)$.
\end{notation}

The following proposition is a reformulation of Corollary 4.2 in \cite{Lenart}. 

\begin{proposition}
\label{prop_3.3}
Let $\lambda \in P_+$ and let $\Cr{B}_{msq}$ be a generalized minuscule crystal. Let $(b_\lambda, \mu, \nu) \in \operatorname{max}(\Cr{B}_{\lambda} \tens \Cr{B}_{msq} \tens \Cr{B}_{msq})$. Then
\[
 \sigma_{\Cr{B}_{msq}, \Cr{B}_{\lambda}\tens \Cr{B}_{msq}} \circ (\sigma_{\Cr{B}_{\lambda}, \Cr{B}_{msq}} \tens 1_{\Cr{B}_{msq}}): (b_\lambda, \mu, \nu) \mapsto (b_\lambda, \nu^*, \mu^*),
\]
where $\nu^* \in \Cr{B}_{msq}$ is the unique element such that
\[
(b_{\lambda}, \nu^*) = \mathbf{hwe}(\Cr{B}_{\lambda} \tens \Cr{B}_{msq},\ b_{\lambda} \tens \nu),
\qquad
\mu^{*} = \mu + \nu - \nu^{*}.
\]
Or equivalently, \[\nu^{*} = \operatorname{dom}_W(\lambda +\nu) - \lambda, \qquad \mu^{*} = \mu + \nu - \nu^{*}, \]
where $\operatorname{dom}_W(\lambda+\nu)$ denotes the dominant weight in the Weyl orbit of  $\lambda + \nu$. 
\end{proposition}

Proposition~\ref{prop_3.3} gives a formula for the local move of Van Leeuwen (\cite{Leeuwen}, Rule~4.1.1) on \(\operatorname{max}(\Cr{B}_{\lambda} \tens \Cr{B}_{msq} \tens \Cr{B}_{msq})\) as a composition of commutors. Comparing this with the result of Proposition~\ref{prop_3.2} and Remark~\ref{rem_56}, we see that the local generators of the cactus group \(\Cr{C}_N\) act on \(\Cr{B}_{msq}^{\tens N}\) by local moves of Van Leeuwen. Hence the following corollary.

\begin{corollary}
\label{cor_3.1}
Let $\Cr{B}_{msq}$ be a generalized minuscule crystal. Consider the highest weight element $(\mu_1, \mu_2, \ldots, \mu_N) \in \operatorname{max} \Cr{B}_{msq}^{\tens N}$. Then
\[
\mathbf{t}_i \rhd (\mu_1, \mu_2, \ldots, \mu_N) =(\mu_1,\ldots, \mu_{i-1}, \mu_{i+1}^*,\mu_i^*, \mu_{i+2},\ldots, \mu_N),
\]
where $\mu_{i+1}^* \in \Cr{B}_{msq}$ is the unique element such that, for $\lambda = \mu_1 + \ldots + \mu_{i-1}$,
\[
(b_{\lambda}, \mu_{i+1}^{*}) = \mathbf{hwe}(\Cr{B}_{\lambda} \tens \Cr{B}_{msq},\ b_{\lambda} \tens \mu_{i+1})
\qquad
\text{and}
\qquad
\mu_i^{*} = \mu_i + \mu_{i+1} - \mu_{i+1}^{*}.
\]
\end{corollary}
\begin{proof}
This follows directly from Proposition \ref{prop_3.3} and Proposition \ref{prop_3.2}
\end{proof}

Thus, in order to compute the action of the local generators $\mathbf{t}_i$ on $\max \Cr{B}_{msq}^{\tens N}$ explicitly, we need to determine the highest weight element of the connected component of $\Cr{B}_\lambda \tens \Cr{B}_{msq}$ containing $(b_\lambda, \mu)$, where $b_\lambda$ is a highest weight element of the crystal $\Cr{B}_\lambda$. 

\section{Combinatorial interpretation of the local generators action}
\label{Combinatorial_interpretation}
As was mentioned earlier, for some specific generalized minuscule crystals $\Cr{B}_{msq}$ the set $\max \Cr{B}_{msq}^{\tens N}$ has a nice combinatorial interpretation. Hence, the action of local generators $\mathbf{t}_i \in \Cr{C}_N$ on $\max \Cr{B}_{msq}^{\tens N}$ can be described in a purely combinatorial way. This section is dedicated to computing this description. 

\subsection{Cell tableaux, short semistandard Young tableaux}

In this subsection we introduce the necessary combinatorial constructions.

A \textbf{cell diagram} of height $n$ is a left-aligned figure composed of cells, with at most $n$ rows. The set of all such diagrams is denoted by $\mathfrak{D}(n)$.

We call a \textbf{cell tableau} of height $n$ and width $N$ a sequence of nested cell diagrams
\[
(D^{1}, D^{2}, \ldots, D^{N})
\]
such that $D^{i} \in \mathfrak{D}(n)$ for all $i$, and for every $i = 1, \ldots, N$ the skew diagram $D^{i} \setminus D^{i-1}$ is a vertical strip. Such a sequence can be viewed as the cell diagram $D^{N}$ filled with numbers from $1$ to $N$: the cells of $D^{k} \setminus D^{k-1}$ are filled with the number $k$. The set of cell tableaux of height $n$ and width $N$ is denoted by $\mathfrak{T}(N,n)$.

Denote by $\operatorname{YD}(n)$ the set of Young diagrams with at most $n$ columns.

A \textbf{semistandard Young tableau} of height $N$ and width $n$ is a sequence of nested Young diagrams
\[
(D^{1}, D^{2}, \ldots, D^{N})
\]
such that $D^{i} \in \operatorname{YD}(n)$ for all $i$, and for every $i = 1, \ldots, N$ the skew diagram $D^{i} \setminus D^{i-1}$ is a horizontal strip. Such a sequence can be viewed as the Young diagram $D^{N}$ filled with numbers from $1$ to $N$: the cells of $D^{k} \setminus D^{k-1}$ are filled with the number $k$. The set of semistandard Young tableaux of height $N$ and width $n$ is denoted by $\operatorname{SSYT}(N,n)$.

A \textbf{short Young diagram of type $B$} (resp.\ $D$) of height $N$ and width $n$ is a Young diagram with at most $n$ columns whose first column contains at most $N/2$ cells (resp.\ whose first two columns contain at most $N$ cells). We denote this set by $\operatorname{SYD}^{B}(N, n)$ (resp.\ $\operatorname{SYD}^{D}(N, n)$).

A \textbf{short semistandard Young tableau of type $B$} (resp.\ of type $D$) of height $N$ and width $n$ is a sequence of Young diagrams $(\nu^{1}, \nu^{2}, \ldots, \nu^{N})$ such that $\nu^{i} \in \operatorname{SYD}^{B}(i, n)$ (resp.\ $\nu^{i} \in \operatorname{SYD}^{D}(i,n)$) for all $i$, and such that $\nu^i/\nu^{i-1}$ is a horizontal strip for all $i = 1, \ldots, N$; here we set $\nu^0 = \varnothing$. Such a sequence can be viewed as a short Young diagram $\nu^{N}$ filled with numbers from $1$ to $N$, so that the cells of $\nu^{k}/\nu^{k-1}$ are filled with the number $k$. We denote the set of all such tableaux by $\operatorname{SSSYT}^{B}(N, n)$ (resp.\ $\operatorname{SSSYT}^{D}(N, n)$).

Note that
\[
\operatorname{SSSYT}^{B}(N,n) \subset \operatorname{SSSYT}^{D}(N,n) \subset \operatorname{SSYT}(N,n).
\]

\subsection{Bender--Knuth involutions and their variations}
\label{Bender-Knuth}

There are well-known operations on the set of semistandard Young tableaux $\operatorname{SSYT}(N,n)$, called Bender--Knuth involutions. They are defined as follows.

Let $Y \in \operatorname{SSYT}(N,n)$. For $i \le j$, denote by $Y_{[i,j]}$ the skew semistandard Young tableau formed by all cells containing the numbers $i, i+1, \dots, j$.

Any row of $Y_{[i,i+1]}$, read from left to right, consists of
\begin{itemize}[leftmargin=*, itemsep=2pt, topsep=4pt]
    \item $a$ cells labelled $i$, each having the cell labelled $i+1$ directly underneath it;
    \item $b$ cells labelled $i$ with no cell underneath;
    \item $c$ cells labelled $i+1$ with no cell underneath;
    \item $d$ cells labelled $i+1$, each having a cell labelled $i$ above it.
\end{itemize}

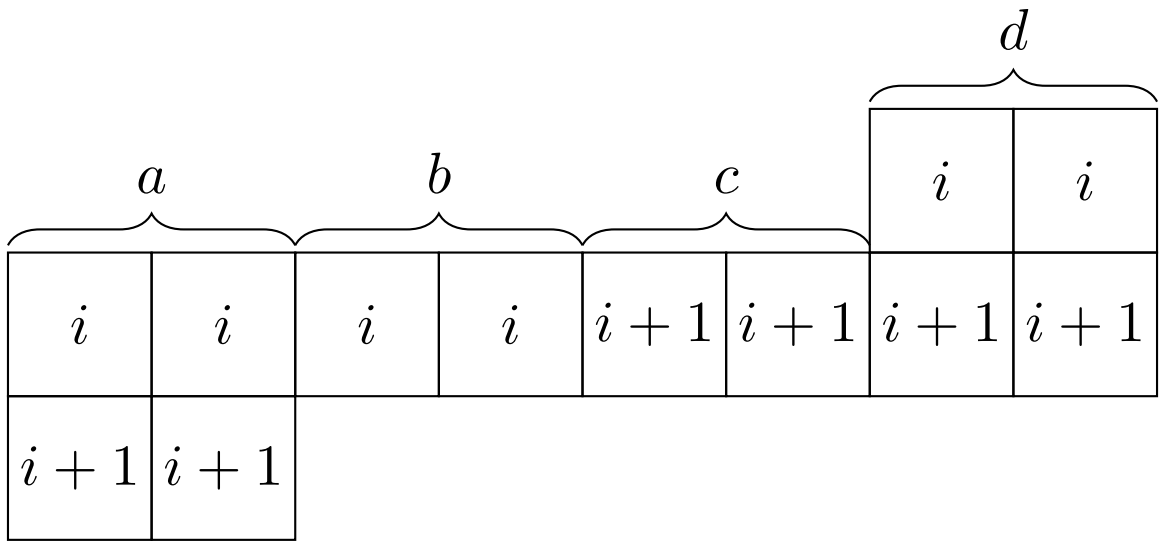
\begin{center}
\begin{tikzpicture}[scale=0.95, every node/.style={font=\normalsize}]

  \draw (0,1) rectangle ++(1,1) node[midway] {$i$};
  \draw (1,1) rectangle ++(1,1) node[midway] {$i$};
  \draw (0,0) rectangle ++(1,1) node[midway] {$i+1$};
  \draw (1,0) rectangle ++(1,1) node[midway] {$i+1$};

  \draw (2,1) rectangle ++(1,1) node[midway] {$i$};
  \draw (3,1) rectangle ++(1,1) node[midway] {$i$};

  \draw (4,1) rectangle ++(1,1) node[midway] {$i+1$};
  \draw (5,1) rectangle ++(1,1) node[midway] {$i+1$};

  \draw (6,1) rectangle ++(1,1) node[midway] {$i+1$};
  \draw (7,1) rectangle ++(1,1) node[midway] {$i+1$};
  \draw (6,2) rectangle ++(1,1) node[midway] {$i$};
  \draw (7,2) rectangle ++(1,1) node[midway] {$i$};

  \draw[decorate, decoration={brace, amplitude=6pt}]
        (0,2.05) -- (2,2.05) node[midway, above=6pt] {$a$};
  \draw[decorate, decoration={brace, amplitude=6pt}]
        (2,2.05) -- (4,2.05) node[midway, above=6pt] {$b$};
  \draw[decorate, decoration={brace, amplitude=6pt}]
        (4,2.05) -- (6,2.05) node[midway, above=6pt] {$c$};
  \draw[decorate, decoration={brace, amplitude=6pt}]
        (6,3.05) -- (8,3.05) node[midway, above=6pt] {$d$};

\end{tikzpicture}
\end{center}

Let $Y'_{[i,i+1]}$ be the tableau obtained from $Y_{[i,i+1]}$ by interchanging the values $b$ and $c$ in each row. By definition, $\tau_i(Y)$ is the result of replacing $Y_{[i,i+1]}$ with $Y'_{[i,i+1]}$ inside $Y$. This is again a semistandard Young tableau belonging to $\operatorname{SSYT}(N,n)$.

The map $\tau_i$ is called the \emph{$i$-th Bender--Knuth involution}. It is immediate from the definition that $\tau_i$ is an involution on $\operatorname{SSYT}(N,n)$. Moreover, the Bender--Knuth involutions are local: $\tau_i$ acts only on the cells containing the values $i$ and $i+1$.

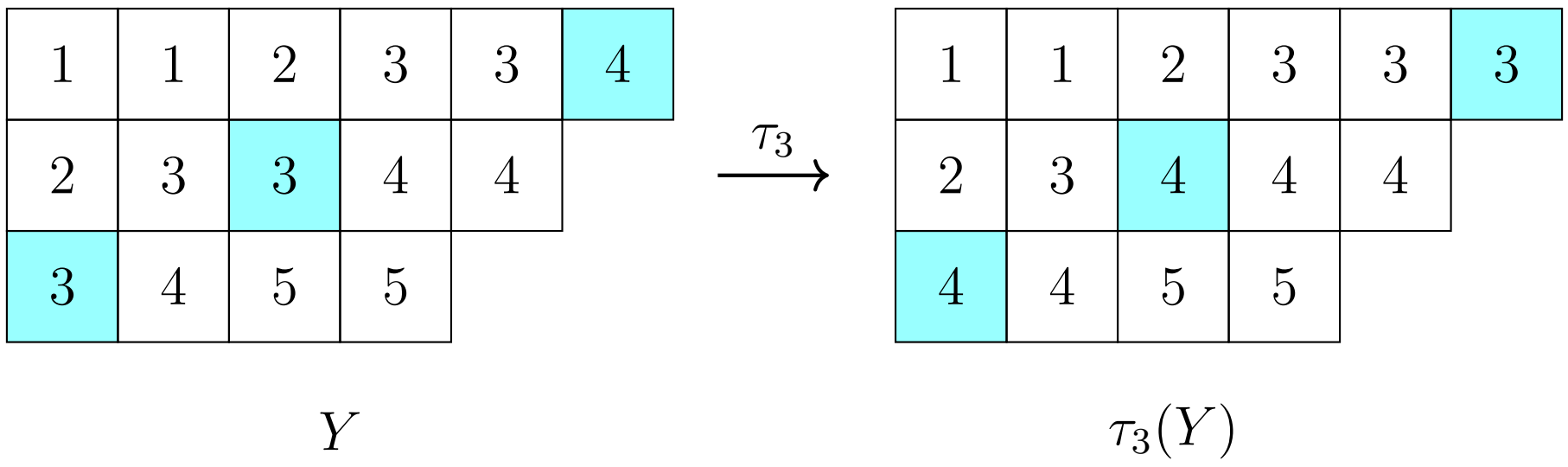
\begin{figure}[htbp]
    \centering
    \begin{tikzpicture}[scale=0.85, every node/.style={font=\large}]

        \fill[cyan!40] (5,2) rectangle ++(1,1);
        \fill[cyan!40] (2,1) rectangle ++(1,1);
        \fill[cyan!40] (0,0) rectangle ++(1,1);
        \foreach \x/\v in {0/1, 1/1, 2/2, 3/3, 4/3, 5/4} {
            \draw (\x,2) rectangle ++(1,1) node[midway] {\v};
        }
        \foreach \x/\v in {0/2, 1/3, 2/3, 3/4, 4/4} {
            \draw (\x,1) rectangle ++(1,1) node[midway] {\v};
        }
        \foreach \x/\v in {0/3, 1/4, 2/5, 3/5} {
            \draw (\x,0) rectangle ++(1,1) node[midway] {\v};
        }
        \node at (3,-0.8) {$Y$};

        \draw[->, thick] (6.4,1.5) -- (7.4,1.5)
            node[midway, above] {$\tau_3$};

        \begin{scope}[xshift=8cm]
            \fill[cyan!40] (5,2) rectangle ++(1,1);
            \fill[cyan!40] (2,1) rectangle ++(1,1);
            \fill[cyan!40] (0,0) rectangle ++(1,1);
            \foreach \x/\v in {0/1, 1/1, 2/2, 3/3, 4/3, 5/3} {
                \draw (\x,2) rectangle ++(1,1) node[midway] {\v};
            }
            \foreach \x/\v in {0/2, 1/3, 2/4, 3/4, 4/4} {
                \draw (\x,1) rectangle ++(1,1) node[midway] {\v};
            }
            \foreach \x/\v in {0/4, 1/4, 2/5, 3/5} {
                \draw (\x,0) rectangle ++(1,1) node[midway] {\v};
            }
            \node at (2.5,-0.8) {$\tau_3(Y)$};
        \end{scope}
    \end{tikzpicture}
    \caption{Example of the action of the Bender--Knuth involution $\tau_3$.}
\end{figure}

The Bender--Knuth involution $\tau_i$ on $\operatorname{SSYT}(N,n)$ does not preserve the subsets $\operatorname{SSSYT}^{B}(N,n)$ and $\operatorname{SSSYT}^{D}(N,n)$. We define modified Bender--Knuth involutions $\tau_i^{B}$ and $\tau_i^{D}$ that do.

\medskip
\paragraph{The involution $\tau_i^{D}$ on $\operatorname{SSSYT}^{D}(N,n)$.}
\label{tauD}
Let $Y \in \operatorname{SSSYT}^{D}(N,n)$. Consider $\tau_i(Y) \in \operatorname{SSYT}(N,n)$. If $\tau_i(Y) \in \operatorname{SSSYT}^{D}(N,n)$, then the action of $\tau_i^{D}$ coincides with the action of $\tau_i$.

The only way $\tau_i(Y)$ can fail to be short of type $D$ is if the first two columns of ${\tau_i(Y)}_{[1, i]}$ contain more than $i$ cells. Observe that this can only happen when $Y_{[1,i-1]}$ contains exactly $i-1$ cells in the first two columns and there are exactly two cells in the first two columns of the skew tableau $Y_{[i,i+1]}$, one in each column. After applying $\tau_i$, both these cells must have $i$ inside. If these two cells lie in different rows, we say that the tableau is of the \textbf{type $1$}; if they lie in the same row, we say that it is of the \textbf{type $2$}.

Note that type $1$ tableaux have the following description.
\begin{itemize}[leftmargin=*, itemsep=2pt, topsep=4pt]
    \item There are exactly $i-1$ cells in the first two columns of $Y_{[1, i-1]}$, and there are exactly two cells in the first two columns of the skew tableau $Y_{[i, i+1]}$, one in each column.
    \item In the last row of $Y_{[i,i+1]}$ there is exactly one cell containing the number $i+1$.
    \item In the penultimate row of $Y_{[i, i+1]}$ there is a cell containing $i+1$ above which there is no cell containing $i$.
\end{itemize}

Then $\tau_i^{D}$ acts as follows:
\begin{itemize}[leftmargin=*, itemsep=2pt, topsep=4pt]
    \item The last row of $Y_{[i,i+1]}$ is left unchanged.
    \item In the penultimate row of $Y_{[i,i+1]}$, the first cell containing $i+1$ is changed to $i$. After that, we apply the Bender--Knuth involution to all rows starting from the penultimate row.
\end{itemize}

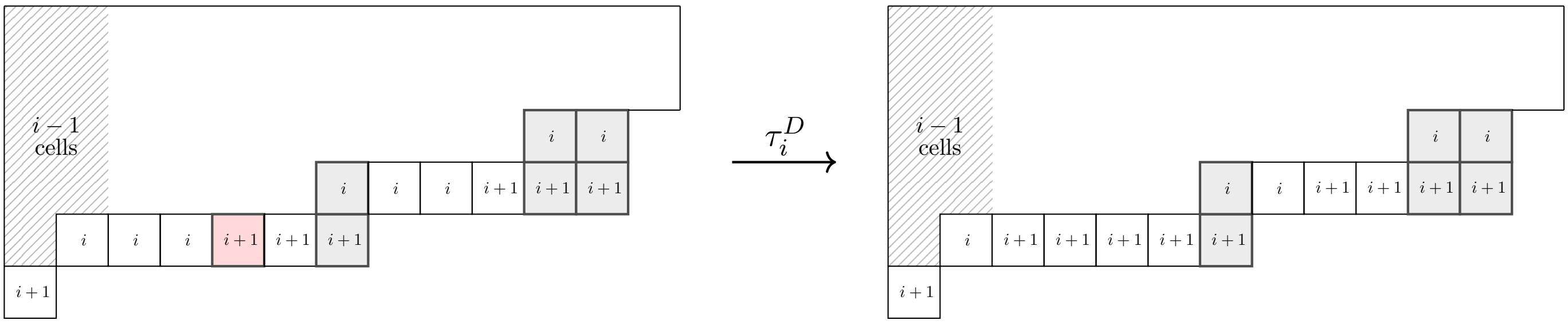
\begin{figure}[htbp]
\centering
\begin{tikzpicture}[scale = 0.6]

\fill[pattern=north east lines, pattern color=gray!50] (2,1) rectangle (4,6);
\node[scale=0.7] at (3,3.7) {$i-1$};
\node[scale=0.7] at (3,3.3) {cells};

\draw (2,0) rectangle (3,1);
\draw (3, 0.5) circle (0pt)  node[scale = 0.5, anchor=east]{$i+1$};

\filldraw[fill=white, draw=black] (3,1) rectangle (4,2);
\draw (3.7, 1.5) circle (0pt)  node[scale = 0.5, anchor=east]{$i$};
\draw (4,1) rectangle (5,2);
\draw (4.7, 1.5) circle (0pt)  node[scale = 0.5, anchor=east]{$i$};
\draw (5,1) rectangle (6,2);
\draw (5.7, 1.5) circle (0pt)  node[scale = 0.5, anchor=east]{$i$};
\filldraw[color=black!70, fill=red!15,  thick] (6,1) rectangle (7,2);
\draw (7, 1.5) circle (0pt)  node[scale = 0.5, anchor=east]{$i+1$};
\draw (7,1) rectangle (8,2);
\draw (8, 1.5) circle (0pt)  node[scale = 0.5, anchor=east]{$i+1$};
\filldraw[color=black!70, fill=gray!15,  thick] (8,1) rectangle (9,2);
\draw (9, 1.5) circle (0pt)  node[scale = 0.5, anchor=east]{$i+1$};

\filldraw[color=black!70, fill=gray!15,  thick] (8,2) rectangle (9,3);
\draw (8.7, 2.5) circle (0pt)  node[scale = 0.5, anchor=east]{$i$};
\draw (9,2) rectangle (10,3);
\draw (9.7, 2.5) circle (0pt)  node[scale = 0.5, anchor=east]{$i$};
\draw (10,2) rectangle (11,3);
\draw (10.7, 2.5) circle (0pt)  node[scale = 0.5, anchor=east]{$i$};
\draw (11,2) rectangle (12,3);
\draw (12, 2.5) circle (0pt)  node[scale = 0.5, anchor=east]{$i+1$};
\filldraw[color=black!70, fill=gray!15,  thick] (12,2) rectangle (13,3);
\draw (13, 2.5) circle (0pt)  node[scale = 0.5, anchor=east]{$i+1$};
\filldraw[color=black!70, fill=gray!15,  thick] (13,2) rectangle (14,3);
\draw (14, 2.5) circle (0pt)  node[scale = 0.5, anchor=east]{$i+1$};

\filldraw[color=black!70, fill=gray!15,  thick] (12,3) rectangle (13,4);
\draw (12.7, 3.5) circle (0pt)  node[scale = 0.5, anchor=east]{$i$};
\filldraw[color=black!70, fill=gray!15,  thick] (13,3) rectangle (14,4);
\draw (13.7, 3.5) circle (0pt)  node[scale = 0.5, anchor=east]{$i$};

\draw (2,1) -- (2,6);
\draw (2,6) -- (15,6);
\draw (15,6) -- (15,4);
\draw (15,4) -- (14,4);

\draw[thick,->] (16,3) -- (18,3);
\filldraw[black] (16.40,3.50) circle (0pt) node[anchor=west]{$\tau_i^D$};


\fill[pattern=north east lines, pattern color=gray!50] (19,1) rectangle (21,6);
\node[scale=0.7] at (20,3.7) {$i-1$};
\node[scale=0.7] at (20,3.3) {cells};

\draw (19,0) rectangle (20,1);
\draw (20, 0.5) circle (0pt)  node[scale = 0.5, anchor=east]{$i+1$};

\filldraw[fill=white, draw=black] (20,1) rectangle (21,2);
\draw (20.7, 1.5) circle (0pt)  node[scale = 0.5, anchor=east]{$i$};
\draw (21,1) rectangle (22,2);
\draw (22, 1.5) circle (0pt)  node[scale = 0.5, anchor=east]{$i+1$};
\draw (22,1) rectangle (23,2);
\draw (23, 1.5) circle (0pt)  node[scale = 0.5, anchor=east]{$i+1$};
\draw (23,1) rectangle (24,2);
\draw (24, 1.5) circle (0pt)  node[scale = 0.5, anchor=east]{$i+1$};
\draw (24,1) rectangle (25,2);
\draw (25, 1.5) circle (0pt)  node[scale = 0.5, anchor=east]{$i+1$};
\filldraw[color=black!70, fill=gray!15,  thick] (25,1) rectangle (26,2);
\draw (26, 1.5) circle (0pt)  node[scale = 0.5, anchor=east]{$i+1$};

\filldraw[color=black!70, fill=gray!15,  thick] (25,2) rectangle (26,3);
\draw (25.7, 2.5) circle (0pt)  node[scale = 0.5, anchor=east]{$i$};
\draw (26,2) rectangle (27,3);
\draw (26.7, 2.5) circle (0pt)  node[scale = 0.5, anchor=east]{$i$};
\draw (27,2) rectangle (28,3);
\draw (28, 2.5) circle (0pt)  node[scale = 0.5, anchor=east]{$i+1$};
\draw (28,2) rectangle (29,3);
\draw (29, 2.5) circle (0pt)  node[scale = 0.5, anchor=east]{$i+1$};
\filldraw[color=black!70, fill=gray!15,  thick] (29,2) rectangle (30,3);
\draw (30, 2.5) circle (0pt)  node[scale = 0.5, anchor=east]{$i+1$};
\filldraw[color=black!70, fill=gray!15,  thick] (30,2) rectangle (31,3);
\draw (31, 2.5) circle (0pt)  node[scale = 0.5, anchor=east]{$i+1$};

\filldraw[color=black!70, fill=gray!15,  thick] (29,3) rectangle (30,4);
\draw (29.7, 3.5) circle (0pt)  node[scale = 0.5, anchor=east]{$i$};
\filldraw[color=black!70, fill=gray!15,  thick](30,3) rectangle (31,4);
\draw (30.7, 3.5) circle (0pt)  node[scale = 0.5, anchor=east]{$i$};

\draw (19,1) -- (19,6);
\draw (19,6) -- (32,6);
\draw (32,6) -- (32,4);
\draw (32,4) -- (31,4);

\end{tikzpicture}
\caption{The action of $\tau_i^{D}$ on the type 1 tableaux.}
\label{fig:tD1}
\end{figure}

See Figure \ref{fig:tD1} for an example.

Note that type $2$ tableaux have the following description.
\begin{itemize}[leftmargin=*, itemsep=2pt, topsep=4pt]
    \item There are exactly $i-1$ cells in the first two columns of $Y_{[1, i-1]}$, and there are exactly two cells in the first two columns of the skew tableau $Y_{[i, i+1]}$, one in each column.
    \item In the last row of $Y_{[i, i+1]}$ there are at least two cells containing $i+1$ above which there is no cell containing $i$.
\end{itemize}

Then $\tau_i^{D}$ acts as follows:
\begin{itemize}[leftmargin=*, itemsep=2pt, topsep=4pt]
    \item If the number of cells in the last row of $Y_{[i,i+1]}$ with no cell above them is odd, then we change the entry in the first cell of the last row (from $i$ to $i+1$, or vice versa). Otherwise we leave it unchanged.
    \item In all other rows of $Y_{[i,i+1]}$, we simply apply the involution $\tau_i$.
\end{itemize}

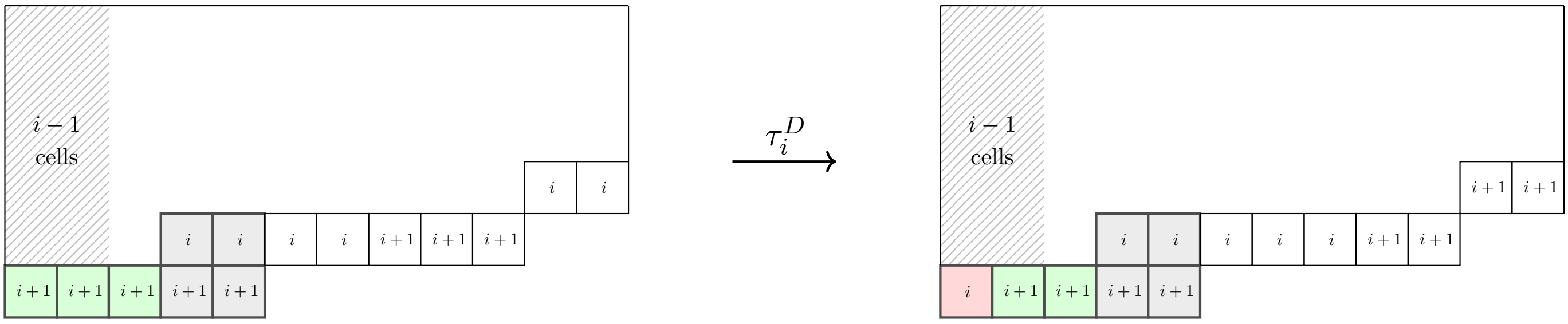
\begin{figure}[htbp]
\centering
\begin{tikzpicture}[scale = 0.6]

\fill[pattern=north east lines, pattern color=gray!50] (2,1) rectangle (4,6);
\node[scale=0.7] at (3,3.7) {$i-1$};
\node[scale=0.7] at (3,3.1) {cells};

\fill[pattern=north east lines, pattern color=gray!50] (20,1) rectangle (22,6);
\node[scale=0.7] at (21,3.7) {$i-1$};
\node[scale=0.7] at (21,3.1) {cells};

\filldraw[color=black!70, fill=green!15,  thick] (2,0) rectangle (3,1);
\draw (3, 0.5) circle (0pt)  node[scale = 0.5, anchor=east]{$i+1$};
\filldraw[color=black!70, fill=green!15,  thick] (3,0) rectangle (4,1);
\draw (4, 0.5) circle (0pt)  node[scale = 0.5, anchor=east]{$i+1$};
\filldraw[color=black!70, fill=green!15,  thick] (4,0) rectangle (5,1);
\draw (5, 0.5) circle (0pt)  node[scale = 0.5, anchor=east]{$i+1$};
\filldraw[color=black!70, fill=gray!15,  thick] (5,0) rectangle (6,1);
\draw (6, 0.5) circle (0pt)  node[scale = 0.5, anchor=east]{$i+1$};
\filldraw[color=black!70, fill=gray!15,  thick](6,0) rectangle (7,1);
\draw (7, 0.5) circle (0pt)  node[scale = 0.5, anchor=east]{$i+1$};
\filldraw[color=black!70, fill=gray!15,  thick] (5,1) rectangle (6,2);
\draw (5.7, 1.5) circle (0pt)  node[scale = 0.5, anchor=east]{$i$};
\filldraw[color=black!70, fill=gray!15,  thick] (6,1) rectangle (7,2);
\draw (6.7, 1.5) circle (0pt)  node[scale = 0.5, anchor=east]{$i$};
\draw (7,1) rectangle (8,2);
\draw (7.7, 1.5) circle (0pt)  node[scale = 0.5, anchor=east]{$i$};
\draw (8,1) rectangle (9,2);
\draw (8.7, 1.5) circle (0pt)  node[scale = 0.5, anchor=east]{$i$};
\draw (9,1) rectangle (10,2);
\draw (10, 1.5) circle (0pt)  node[scale = 0.5, anchor=east]{$i+1$};
\draw (10,1) rectangle (11,2);
\draw (11, 1.5) circle (0pt)  node[scale = 0.5, anchor=east]{$i+1$};
\draw (11,1) rectangle (12,2);
\draw (12, 1.5) circle (0pt)  node[scale = 0.5, anchor=east]{$i+1$};

\draw (12,2) rectangle (13,3);
\draw (12.7, 2.5) circle (0pt)  node[scale = 0.5, anchor=east]{$i$};
\draw (13,2) rectangle (14,3);
\draw (13.7, 2.5) circle (0pt)  node[scale = 0.5, anchor=east]{$i$};

\draw (2,1) -- (2,6);
\draw (2,6) -- (14,6);
\draw (14,6) -- (14,3);

\draw[thick,->] (16,3) -- (18,3);
\filldraw[black] (16.40,3.50) circle (0pt) node[anchor=west]{$\tau_i^D$};

\filldraw[color=black!70, fill=red!15,  thick] (20,0) rectangle (21,1);
\draw (20.7, 0.5) circle (0pt)  node[scale = 0.5, anchor=east]{$i$};
\filldraw[color=black!70, fill=green!15,  thick] (21,0) rectangle (22,1);
\draw (22, 0.5) circle (0pt)  node[scale = 0.5, anchor=east]{$i+1$};
\filldraw[color=black!70, fill=green!15,  thick] (22,0) rectangle (23,1);
\draw (23, 0.5) circle (0pt)  node[scale = 0.5, anchor=east]{$i+1$};
\filldraw[color=black!70, fill=gray!15,  thick] (23,0) rectangle (24,1);
\draw (24, 0.5) circle (0pt)  node[scale = 0.5, anchor=east]{$i+1$};
\filldraw[color=black!70, fill=gray!15,  thick](24,0) rectangle (25,1);
\draw (25, 0.5) circle (0pt)  node[scale = 0.5, anchor=east]{$i+1$};
\filldraw[color=black!70, fill=gray!15,  thick] (23,1) rectangle (24,2);
\draw (23.7, 1.5) circle (0pt)  node[scale = 0.5, anchor=east]{$i$};
\filldraw[color=black!70, fill=gray!15,  thick] (24,1) rectangle (25,2);
\draw (24.7, 1.5) circle (0pt)  node[scale = 0.5, anchor=east]{$i$};
\draw (25,1) rectangle (26,2);
\draw (25.7, 1.5) circle (0pt)  node[scale = 0.5, anchor=east]{$i$};
\draw (26,1) rectangle (27,2);
\draw (26.7, 1.5) circle (0pt)  node[scale = 0.5, anchor=east]{$i$};
\draw (27,1) rectangle (28,2);
\draw (27.7, 1.5) circle (0pt)  node[scale = 0.5, anchor=east]{$i$};
\draw (28,1) rectangle (29,2);
\draw (29, 1.5) circle (0pt)  node[scale = 0.5, anchor=east]{$i+1$};
\draw (29,1) rectangle (30,2);
\draw (30, 1.5) circle (0pt)  node[scale = 0.5, anchor=east]{$i+1$};

\draw (30,2) rectangle (31,3);
\draw (31, 2.5) circle (0pt)  node[scale = 0.5, anchor=east]{$i+1$};
\draw (31,2) rectangle (32,3);
\draw (32, 2.5) circle (0pt)  node[scale = 0.5, anchor=east]{$i+1$};

\draw (20,1) -- (20,6);
\draw (20,6) -- (32,6);
\draw (32,6) -- (32,3);

\end{tikzpicture}
\caption{The action of $\tau_i^{D}$ on the type 2 tableaux.}
\label{fig:td2}
\end{figure}

See Figure \ref{fig:td2} for an example.

\medskip
\paragraph{The involution $\tau_i^{B}$ on $\operatorname{SSSYT}^{B}(N,n)$.}
\label{tauB}
If for $Y \in \operatorname{SSSYT}^{B}(N,n)$ we have $\tau_i(Y) \in \operatorname{SSSYT}^{B}(N,n)$, then the action of $\tau_i^{B}$ on $Y$ coincides with the action of the Bender--Knuth involution $\tau_i$.

Otherwise $\tau_i(Y) \notin \operatorname{SSSYT}^{B}(N,n)$, and the first column of $\tau_i(Y)_{[1,i]}$ contains more than $\frac{i}{2}$ cells. Consequently, the first column of $Y_{[1,i-1]}$ contains exactly $\frac{(i-1)}{2}$ cells, and the last row of $Y_{[i,i+1]}$ consists entirely of cells containing $i+1$ with no cells above them. In this case the involution $\tau_i^{B}$ acts as follows:
\begin{itemize}[leftmargin=*, itemsep=2pt, topsep=4pt]
    \item The last row of $Y_{[i,i+1]}$ is left unchanged.
    \item All other rows are transformed in the same way as under the Bender--Knuth involution $\tau_i$.
\end{itemize}

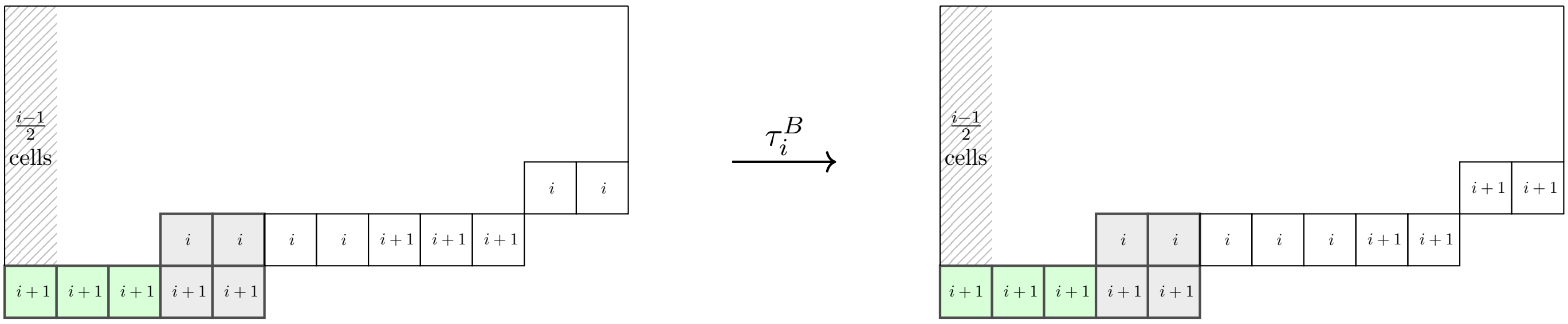
\begin{figure}[htbp]
\centering
\begin{tikzpicture}[scale = 0.6]

\fill[pattern=north east lines, pattern color=gray!50] (2,1) rectangle (3,6);
\node[scale=0.7] at (2.5,3.7) {$\frac{i-1}{2}$};
\node[scale=0.7] at (2.5,3.1) {cells};

\fill[pattern=north east lines, pattern color=gray!50] (20,1) rectangle (21,6);
\node[scale=0.7] at (20.5,3.7) {$\frac{i-1}{2}$};
\node[scale=0.7] at (20.5,3.1) {cells};

\filldraw[color=black!70, fill=green!15,  thick] (2,0) rectangle (3,1);
\draw (3, 0.5) circle (0pt)  node[scale = 0.5, anchor=east]{$i+1$};
\filldraw[color=black!70, fill=green!15,  thick] (3,0) rectangle (4,1);
\draw (4, 0.5) circle (0pt)  node[scale = 0.5, anchor=east]{$i+1$};
\filldraw[color=black!70, fill=green!15,  thick] (4,0) rectangle (5,1);
\draw (5, 0.5) circle (0pt)  node[scale = 0.5, anchor=east]{$i+1$};
\filldraw[color=black!70, fill=gray!15,  thick] (5,0) rectangle (6,1);
\draw (6, 0.5) circle (0pt)  node[scale = 0.5, anchor=east]{$i+1$};
\filldraw[color=black!70, fill=gray!15,  thick](6,0) rectangle (7,1);
\draw (7, 0.5) circle (0pt)  node[scale = 0.5, anchor=east]{$i+1$};
\filldraw[color=black!70, fill=gray!15,  thick] (5,1) rectangle (6,2);
\draw (5.7, 1.5) circle (0pt)  node[scale = 0.5, anchor=east]{$i$};
\filldraw[color=black!70, fill=gray!15,  thick] (6,1) rectangle (7,2);
\draw (6.7, 1.5) circle (0pt)  node[scale = 0.5, anchor=east]{$i$};
\draw (7,1) rectangle (8,2);
\draw (7.7, 1.5) circle (0pt)  node[scale = 0.5, anchor=east]{$i$};
\draw (8,1) rectangle (9,2);
\draw (8.7, 1.5) circle (0pt)  node[scale = 0.5, anchor=east]{$i$};
\draw (9,1) rectangle (10,2);
\draw (10, 1.5) circle (0pt)  node[scale = 0.5, anchor=east]{$i+1$};
\draw (10,1) rectangle (11,2);
\draw (11, 1.5) circle (0pt)  node[scale = 0.5, anchor=east]{$i+1$};
\draw (11,1) rectangle (12,2);
\draw (12, 1.5) circle (0pt)  node[scale = 0.5, anchor=east]{$i+1$};

\draw (12,2) rectangle (13,3);
\draw (12.7, 2.5) circle (0pt)  node[scale = 0.5, anchor=east]{$i$};
\draw (13,2) rectangle (14,3);
\draw (13.7, 2.5) circle (0pt)  node[scale = 0.5, anchor=east]{$i$};

\draw (2,1) -- (2,6);
\draw (2,6) -- (14,6);
\draw (14,6) -- (14,3);

\draw[thick,->] (16,3) -- (18,3);
\filldraw[black] (16.40,3.50) circle (0pt) node[anchor=west]{$\tau_i^B$};

\filldraw[color=black!70, fill=green!15,  thick] (20,0) rectangle (21,1);
\draw (20.95, 0.5) circle (0pt)  node[scale = 0.5, anchor=east]{$i+1$};
\filldraw[color=black!70, fill=green!15,  thick] (21,0) rectangle (22,1);
\draw (22, 0.5) circle (0pt)  node[scale = 0.5, anchor=east]{$i+1$};
\filldraw[color=black!70, fill=green!15,  thick] (22,0) rectangle (23,1);
\draw (23, 0.5) circle (0pt)  node[scale = 0.5, anchor=east]{$i+1$};
\filldraw[color=black!70, fill=gray!15,  thick] (23,0) rectangle (24,1);
\draw (24, 0.5) circle (0pt)  node[scale = 0.5, anchor=east]{$i+1$};
\filldraw[color=black!70, fill=gray!15,  thick](24,0) rectangle (25,1);
\draw (25, 0.5) circle (0pt)  node[scale = 0.5, anchor=east]{$i+1$};
\filldraw[color=black!70, fill=gray!15,  thick] (23,1) rectangle (24,2);
\draw (23.7, 1.5) circle (0pt)  node[scale = 0.5, anchor=east]{$i$};
\filldraw[color=black!70, fill=gray!15,  thick] (24,1) rectangle (25,2);
\draw (24.7, 1.5) circle (0pt)  node[scale = 0.5, anchor=east]{$i$};
\draw (25,1) rectangle (26,2);
\draw (25.7, 1.5) circle (0pt)  node[scale = 0.5, anchor=east]{$i$};
\draw (26,1) rectangle (27,2);
\draw (26.7, 1.5) circle (0pt)  node[scale = 0.5, anchor=east]{$i$};
\draw (27,1) rectangle (28,2);
\draw (27.7, 1.5) circle (0pt)  node[scale = 0.5, anchor=east]{$i$};
\draw (28,1) rectangle (29,2);
\draw (29, 1.5) circle (0pt)  node[scale = 0.5, anchor=east]{$i+1$};
\draw (29,1) rectangle (30,2);
\draw (30, 1.5) circle (0pt)  node[scale = 0.5, anchor=east]{$i+1$};

\draw (30,2) rectangle (31,3);
\draw (31, 2.5) circle (0pt)  node[scale = 0.5, anchor=east]{$i+1$};
\draw (31,2) rectangle (32,3);
\draw (32, 2.5) circle (0pt)  node[scale = 0.5, anchor=east]{$i+1$};

\draw (20,1) -- (20,6);
\draw (20,6) -- (32,6);
\draw (32,6) -- (32,3);

\end{tikzpicture}
\caption{The action of $\tau_i^{B}$.}
\label{fig:tB2}
\end{figure}

See Figure \ref{fig:tB2} for an example.

\subsection{Case $\mathfrak{g}= A_n$}

In this section, we give an explicit description, in terms of automorphisms of
semistandard Young tableaux, of the action of the local generators of the cactus
group on \(\Cr{B}_{\Lambda}^{\otimes N}\), where
\[
\Cr{B}_{\Lambda}
= \bigoplus_{k=1}^{n} \Cr{B}_{\Lambda_k} \oplus \Cr{B}_0 .
\]
Here the crystal \(\Cr{B}_0\) corresponds to the trivial representation (the highest-weight representation of highest weight \(0\)). Note that \(\Cr{B}_{\Lambda}\) is the crystal arising from the \(A_n\)-module \( \bigoplus_{k=0}^{n}\Lambda^{k}\mathbb{C}^{n+1}\). Since every generalized minuscule crystal in type \(A\) is a subcrystal of \(\Cr{B}_{\Lambda}\), an explicit description of the action of the local generators on the tensor power \(\Cr{B}_{\Lambda}^{\otimes N}\) automatically yields an explicit description of their action on the tensor power of any generalized minuscule crystal. More precisely, it suffices to describe their action on highest-weight elements, since a crystal automorphism is uniquely determined by its action on highest-weight elements. To do this, we must first construct a bijection between the set of highest elements of the crystal $\Cr{B}_{\Lambda}^{\otimes N}$ and some subset of semistandard Young tableaux.

Consider the following elements of the weight lattice $P$:
\begin{gather}
\xi_1 = \Lambda_1, \\
\xi_i = \Lambda_i - \Lambda_{i-1} \quad \text{for } i = 2, \ldots, n, \\
\xi_{n+1} = - \sum_{i=1}^{n} \xi_i.
\end{gather}
Clearly, $\xi_1, \ldots, \xi_n$ also generate the weight lattice, since $\Lambda_i = \xi_1 + \ldots + \xi_i$. Each simple root is given by the formula
\[
\alpha_i = \xi_i - \xi_{i+1} \quad \text{for } i = 1, \ldots, n.
\]

\begin{lemma}
\label{lemma_A1}
Let $\lambda = x_1 \xi_1 + x_2 \xi_2 + \ldots + x_{n+1} \xi_{n+1}$. Then $\lambda \in P$ if and only if $x_i - x_j \in \mathbb{Z}$ for all $i, j = 1, 2, \ldots, n+1$. Moreover, $\lambda \in P_+$ if and only if $\lambda \in P$ and $x_1 \geqslant x_2 \geqslant \ldots \geqslant x_{n+1}$.
\end{lemma}

The lemma follows from the equation
\begin{equation}\label{eq_A1}
\lambda = x_1 \xi_1 + x_2 \xi_2 + \ldots + x_{n+1} \xi_{n+1} = (x_1 - x_2) \Lambda_1 + \ldots + (x_n-x_{n+1}) \Lambda_n.
\end{equation}
As a consequence of \eqref{eq_A1}, we obtain
\begin{equation} \label{eq_A0}
\lambda^{(i)} := \langle \lambda, \alpha_i^{\vee}\rangle = x_i - x_{i+1}, \quad \text{for } i = 1, 2, \ldots, n.
\end{equation}
Note that the decomposition of the weight $\lambda$ into a sum of the weights $\xi_i$ is not unique, since $\xi_1 + \ldots + \xi_{n+1} = 0$. Thus the coefficients $x_i$ are defined up to a simultaneous integer shift, i.e.\ $x_i \mapsto x_i + d$ with $d \in \mathbb{Z}$.

We consider the generalized minuscule crystal $\Cr{B}_{\Lambda} = \bigoplus_{i=1}^{n} \Cr{B}_{\Lambda_i} \oplus \Cr{B}_0$. Its underlying set is equal to $\coprod_{i =1}^{n} W\Lambda_i$, where $W$ denotes the Weyl group. The Weyl group acts as the symmetric group $S_{n+1}$ on the coefficients $x_i$. We choose the decomposition for each fundamental weight $\Lambda_i = \xi_1 + \ldots +\xi_i$ (i.e.\ the decomposition in which the coefficient of the weight $\xi_{n+1}$ equals $0$). Then the elements of $\Cr{B}_{\Lambda}$ are the sums $\xi_{i_1} + \ldots + \xi_{i_k}$, where $1 \leqslant i_1 < i_2 < \ldots < i_k \leqslant n+1$ and $0 \leqslant k \leqslant n$, and this representation is unique for this choice of representative. In other words, we choose the decomposition of the element of $ \mu \in \Cr{B}_{\Lambda}$ so that the sum of its coefficients equals the exterior degree of the connected component, i.e. $\mu = \xi_{i_1} + \ldots +\xi_{i_k} \iff \mu \in \Cr{B}_{\Lambda_k}$.

Let $a = (\mu_1, \ldots, \mu_N) \in \Cr{B}_{\Lambda}^{\tens N}$. Each element $\mu \in \Cr{B}_{\Lambda}$ is uniquely represented by a sum of the form $\xi_{i_1} + \ldots + \xi_{i_k}$, where $i_1, i_2, \ldots, i_k$ are pairwise distinct. Fix these representations for the weights $\mu_1, \ldots, \mu_N$. For each $1 \leqslant m \leqslant N$ we define the coefficients $l^{[m]}_i(a)$ by
\begin{equation}
\label{eq_A2}
\mu_1 + \ldots + \mu_m = l_1^{[m]}(a) \xi_1 + \ldots + l_{n+1}^{[m]}(a)\xi_{n+1}.
\end{equation}
Clearly, $l_i^{[m]}(a)$ equals the number of weights $\mu_k$ among $\mu_1, \ldots, \mu_m$ such that the coefficient of $\xi_i$ in the fixed representation of $\mu_k$ is equal to $1$.

Denote by $\operatorname{D}^{m}(a) = (l_1^{[m]}(a), \ldots, l_{n+1}^{[m]}(a))$ the cell diagram with $n+1$ rows that has exactly $l_{j}^{[m]}(a)$ cells in the $j$-th row.

We now encode elements of $\Cr{B}_\Lambda^{\tens N}$ by cell tableaux.

\begin{proposition}
\label{prop_A1}
The map $\Cr{K}^{A}_N : \Cr{B}_{\Lambda}^{\tens N} \xrightarrow{\sim} \mathfrak{T}^{n}(N,n+1)$ defined by
\[
a \mapsto (\operatorname{D}^1(a),\operatorname{D}^2(a), \ldots, \operatorname{D}^N(a))
\]
is a bijection.

Here $\mathfrak{T}^{n}(N, n+1)$ is a subset of cell tableaux of height $n+1$ and width $N$ such that $$ \#\{\text{cells labelled m}\} \leqslant n \quad (1 \leqslant m \leqslant N).$$
\end{proposition}

\begin{proof}
Clearly, $\operatorname{D}^{m}(a) \in \mathfrak{D}(n+1)$ for all $m = 1, \ldots, N$. Furthermore, for each $m$ the skew diagram $\operatorname{D}^{m}(a) \setminus \operatorname{D}^{m-1}(a)$ contains in the $j$-th row exactly $l_j^{[m]} - l_{j}^{[m-1]}$ cells. This number equals the coefficient of $\xi_j$ in the fixed representation of the weight $\mu_m$. Since this coefficient is either $1$ or $0$, we obtain that $\operatorname{D}^{m}(a) \setminus \operatorname{D}^{m-1}(a)$ is a vertical strip. Moreover, in the representation of any element $\mu \in \Cr{B}_{\Lambda}$ as a sum of $\xi_j$ there is a zero coefficient. Consequently, for any $m$ the number of cells in $\operatorname{D}^{m}(a) \setminus \operatorname{D}^{m-1}(a)$ does not exceed $n$. Thus $\Cr{K}^{A}_N$ indeed maps $a$ to a cell tableau in $\mathfrak{T}^{n}(N, n+1)$.

Conversely, from each tableau in $\mathfrak{T}^{n}(N, n+1)$ one uniquely reconstructs an element $a = (\mu_1, \ldots, \mu_N) \in \Cr{B}_{\Lambda}^{\tens N}$ such that $\Cr{K}^{A}_N(a) = (D^1, \ldots, D^N)$ for any $(D^{1}, \ldots, D^N) \in \mathfrak{T}^n(N,n+1)$. Indeed, $\mu_m = \xi_{j_1} + \ldots + \xi_{j_k}$, where $1 \leqslant j_1 < \ldots < j_k \leqslant n+1$ are the indices of the rows where there is a cell with $m$ inside, i.e.\ a cell in the corresponding row of $D^m \setminus D^{m-1}$.
\end{proof}

The set $\mathfrak{T}^n(N, n+1)$ has a crystal structure induced by the bijection $\Cr{K}^{A}_N$. The action of the root operator $\tilde e_i$ on $y \in \mathfrak{T}^{n}(N,n+1)$ is given by
\[
\tilde e_i \cdot y := \Cr{K}^{A}_N \bigl(\tilde e_i \cdot (\Cr{K}^{A}_N)^{-1} (y)\bigr).
\]
Next we want to describe the cell tableaux corresponding to the highest weight elements of $\Cr{B}_{\Lambda}^{\tens N}$, i.e.\ the highest weight elements of the crystal $\mathfrak{T}^{n}(N,n+1)$.

\begin{proposition}
\label{prop_A2}
Let $a \in \Cr{B}_{\Lambda}^{\tens N}$. Then $a \in \max \Cr{B}_{\Lambda}^{\tens N}$ if and only if the corresponding cell tableau $\Cr{K}^{A}_N(a)$ is a transposed semistandard Young tableau of height $N$ and width $n+1$, i.e.\ $\Cr{K}^{A}_N(a)^t \in \operatorname{SSYT}^n(N, n+1)$.

Here $\operatorname{SSYT}^{n}(N, n+1)$ is a subset of semistandard Young tableaux of height $N$ and width $n+1$ $$ \#\{\text{cells labelled m}\} \leqslant n \quad (1 \leqslant m \leqslant N).$$
\end{proposition}

\begin{proof}
Corollary \ref{cor_2.1} shows that
\[
a=(\mu_1,\ldots,\mu_N)\in \max \Cr{B}_{\Lambda}^{\tens N}
\]
if and only if
\[
\mu_1+\cdots+\mu_m\in P_+ \qquad (m=1,\ldots,N).
\]
By Lemma \ref{lemma_A1} and formula \eqref{eq_A2}, the latter condition is equivalent to
\[
l^{[m]}_1\geqslant l^{[m]}_2\geqslant\cdots\geqslant l^{[m]}_{n+1}
\qquad (m=1,\ldots,N),
\]
which in turn is equivalent to
\[
\operatorname{D}^m(a)\in \operatorname{YD}(n+1)^{t} \qquad (m=1,\ldots,N).
\]
By definition of the cell tableau, for each $m=1,\ldots,N$ the skew shape $\operatorname{D}^m(a)\setminus \operatorname{D}^{m-1}(a)$ is a vertical strip. Therefore the above conditions are equivalent to
\[
\Cr{K}^{A}_N(a)
=(\operatorname{D}^{1}(a),\ldots,\operatorname{D}^{N}(a))
\in \operatorname{SSYT}^n(N,n+1)^t,
\]
as desired.
\end{proof}

The action of the local generators $\mathbf{t}_i \in \mathcal{C}_N$ on $\max \Cr{B}_{\Lambda}^{\tens N}$ induces, via the bijection $\Cr{K}^{A}_N$, an action of $\mathbf{t}_i$ on $\max \mathfrak{T}^{n}(N,n+1) = \operatorname{SSYT}^{n}(N, n+1)^{t}$. The goal is to describe the latter explicitly and thereby obtain a combinatorial interpretation of the action of $\mathbf{t}_i$ on $\max \Cr{B}_{\Lambda}^{\tens N}$.

\begin{proposition}
\label{prop_A3}
Let $y=(D^1,\ldots,D^{N-1},D^N)\in\mathfrak{T}^n(N,n+1)$ be such that
\[
(D^1,\ldots,D^{N-1})\in\max\mathfrak{T}^n(N-1,n+1).
\]
The action of the root operator $\tilde e_j$ on $y$ is defined as follows.

If $D^{N-1}_{j+1}=D^{N-1}_{j}$, i.e.\ the numbers of cells with labels less than $N$ in rows $j+1$ and $j$ coincide, and
\begin{itemize}
    \item there is a cell containing $N$ in row $j+1$,
    \item there is no cell containing $N$ in row $j$,
\end{itemize}
then $\tilde e_j y$ is obtained by moving the cell containing $N$ from row $j+1$ up to row $j$. See Figure~\ref{fig:action-ej-A}.

Otherwise, $\tilde e_j y = 0$, where $0$ is the zero element of the crystal $\mathfrak{T}^n(N,n+1)$.
\end{proposition}
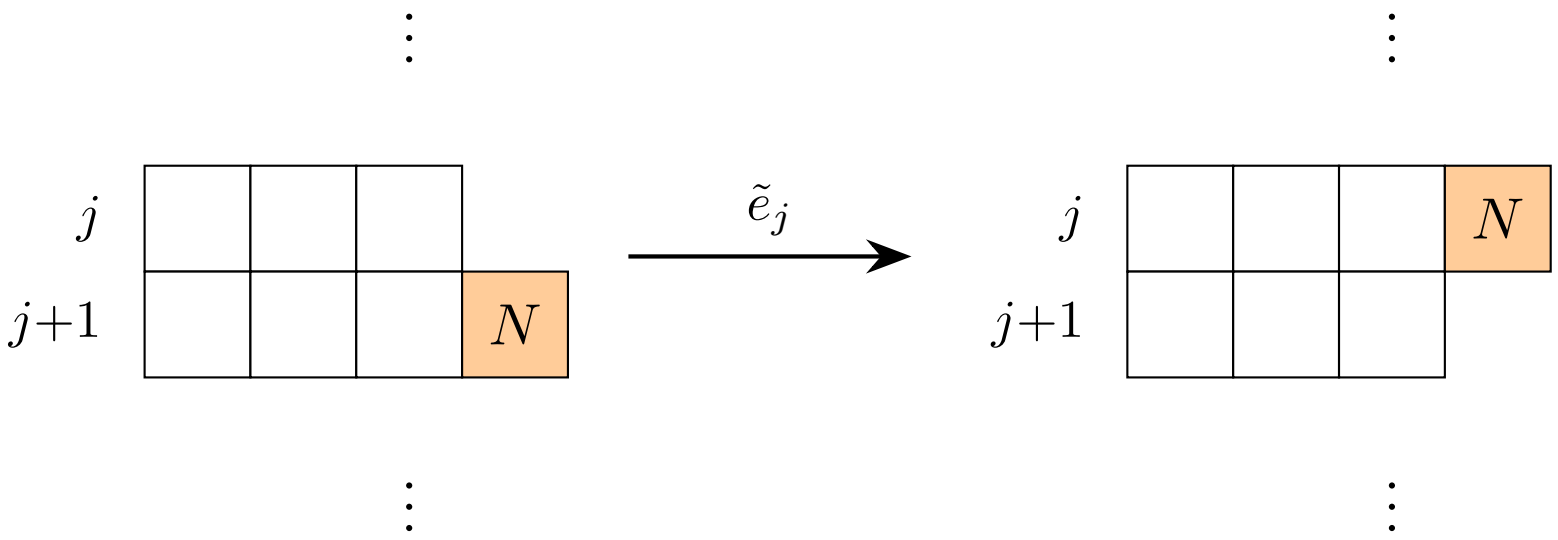
\begin{figure}[htbp]
  \centering
  \begin{tikzpicture}[
      cell/.style={draw, minimum size=0.7cm, inner sep=0pt, outer sep=0pt},
      filled/.style={cell, fill=orange!40},
      empty/.style={cell, fill=white},
      label/.style={font=\small},
      arrow/.style={-{Stealth[length=3mm]}, thick}
  ]

    \begin{scope}[local bounding box=left]
        \node at (1.4, 1.3) {$\vdots$};
        \foreach \c in {0,1,2} { \node[empty] at (\c*0.7, 0) {}; }
        \foreach \c in {0,1,2} { \node[empty] at (\c*0.7, -0.7) {}; }
        \node[filled] at (3*0.7, -0.7) {$N$};
        \node at (1.4, -1.8) {$\vdots$};
        \node[label, anchor=east] at (-0.5, 0)     {$j$};
        \node[label, anchor=east] at (-0.5, -0.7)  {$j{+}1$};
    \end{scope}

    \begin{scope}[xshift=6.5cm, local bounding box=right]
        \node at (1.4, 1.3) {$\vdots$};
        \foreach \c in {0,1,2} { \node[empty] at (\c*0.7, 0) {}; }
        \node[filled] at (3*0.7, 0) {$N$};
        \foreach \c in {0,1,2} { \node[empty] at (\c*0.7, -0.7) {}; }
        \node at (1.4, -1.8) {$\vdots$};
        \node[label, anchor=east] at (-0.5, 0)     {$j$};
        \node[label, anchor=east] at (-0.5, -0.7)  {$j{+}1$};
    \end{scope}

    \draw[arrow]
        ([xshift=0.4cm]left.east) -- ([xshift=-0.4cm]right.west)
        node[midway, above, font=\small] {$\tilde e_j$};

  \end{tikzpicture}
  \caption{Action of $\tilde e_j$.}
  \label{fig:action-ej-A}
\end{figure}
\begin{proof}
Let $a=(\mu_1,\ldots,\mu_N)\in \Cr{B}_{\Lambda}^{\tens N}$ be such that $\Cr{K}^{A}_N(a)=y$. Since $(D^1,\ldots,D^{N-1})\in\max\mathfrak{T}^n(N-1,n+1)$, we have $(\mu_1,\ldots,\mu_{N-1})\in\max\Cr{B}^{\tens N-1}_{\Lambda}$. By the crystal structure on $\mathfrak{T}^n(N,n+1)$,
\[
\tilde e_j y=\Cr{K}^{A}_N(\tilde e_j a),
\]
so $\tilde e_j y = 0$ if and only if $\tilde e_j a = 0$. By the tensor product rule, $\tilde e_j a \neq 0$ if and only if
\begin{equation}
\label{eq_A4}
\varphi_j(\mu_1,\ldots,\mu_{N-1})<\varepsilon_j(\mu_N).
\end{equation}
Let $\lambda=\mu_1+\cdots+\mu_{N-1}$. Since $\mu_N\in\Cr{B}_{\Lambda}$, \eqref{eq_A4} is equivalent to
\begin{equation}
\label{eq_A3}
\varepsilon_j(\mu_N)=1
\quad\text{and}\quad
\varphi_j(\mu_1,\ldots,\mu_{N-1})=\lambda^{(j)}=0.
\end{equation}
Writing
\[
\mu_N=\sum_{i=1}^{n+1}(l_i^{[N]}-l_i^{[N-1]})\xi_i,
\qquad
\lambda=\sum_{i=1}^{n+1}l_i^{[N-1]}\xi_i,
\]
we obtain, using \eqref{minusculeepsphi} and \eqref{eq_A0}, that conditions \eqref{eq_A3} are equivalent to
\[
(l_j^{[N]}-l_j^{[N-1]})-(l_{j+1}^{[N]}-l_{j+1}^{[N-1]})=-1,
\qquad
l_j^{[N-1]}=l_{j+1}^{[N-1]}.
\]
Using the second equation to simplify the first, we get
\[
l_j^{[N]}-l_{j+1}^{[N]}=-1,
\qquad
l_j^{[N-1]}-l_{j+1}^{[N-1]}=0.
\]
Thus $\tilde e_j a\neq0$ if and only if in $y$, rows $j$ and $j+1$ contain the same number of cells with labels $\le N-1$, there is no cell labeled $N$ in row $j$, and there is one in row $j+1$. In this case,
\[
\tilde e_j a=(\mu_1, \ldots, \mu_{N-1}, \mu_N + \alpha_j)=:a'.
\]
Then
\[
\tilde e_j y=\Cr{K}^{A}_N(a')=(D^1, \ldots, D^{N-1}, (D^N)^{*}), \qquad  (D^N)^{*}=(l_1^{[N]}(a'), \ldots, l_{n+1}^{[N]}(a')).
\]
Since $0 \leqslant l_i^{[N]}(b)-l_i^{[N-1]}(b) \leqslant 1$ for $b = a, a'$ and $l_i^{[N-1]}(a) = l_i^{[N-1]}(a')$, we have
\[
|l_i^{[N]}(a')-l_i^{[N]}(a)|\le 1 \qquad i = 1, \ldots, n+1.
\]
Consequently, since
\[
\sum_{i=1}^{n+1}(l_i^{[N]}(a')-l_i^{[N]}(a))\xi_i
=\alpha_j=\xi_j-\xi_{j+1},
\]
we get
\[
l_i^{[N]}(a')=l_i^{[N]}(a) \quad (i\neq j, j+1),
\]
\[
l_j^{[N]}(a')=l_j^{[N]}(a)+1,
\qquad
l_{j+1}^{[N]}(a')=l_{j+1}^{[N]}(a)-1.
\]
Thus $ (D^N)^{*}$ is obtained from $D^N$ by moving a cell from row $j+1$ to row $j$, as required.
\end{proof}

Using Proposition \ref{prop_A3} as a key lemma, we obtain the following description of the action of $\mathbf{t}_i$.

\begin{figure}[htbp]
  \centering
  \begin{tikzpicture}[
      cell/.style={draw, minimum size=0.6cm, inner sep=0pt, outer sep=0pt},
      filled/.style={cell, fill=orange!40},
      empty/.style={cell, fill=white},
      arrow/.style={-{Stealth[length=3mm]}, thick}
  ]

    \begin{scope}[local bounding box=left]
        \def\rowA{{6,4,4,5,5,2,2,3}}
        \foreach \r in {0,...,7} {
            \pgfmathsetmacro{\len}{\rowA[\r]}
            \foreach \c in {0,...,\numexpr\len-1} {
                \node[empty] at (\c*0.6, -\r*0.6) {};
            }
        }
        \node[filled] at (4*0.6, -3*0.6) {$i$};
        \node[filled] at (4*0.6, -4*0.6) {$i$};
        \node[filled] at (2*0.6, -7*0.6) {$i$};
    \end{scope}

    \begin{scope}[xshift=5.5cm, local bounding box=right]
        \def\rowB{{6,5,5,4,4,3,2,2}}
        \foreach \r in {0,...,7} {
            \pgfmathsetmacro{\len}{\rowB[\r]}
            \foreach \c in {0,...,\numexpr\len-1} {
                \node[empty] at (\c*0.6, -\r*0.6) {};
            }
        }
        \node[filled] at (4*0.6, -1*0.6) {$i$};
        \node[filled] at (4*0.6, -2*0.6) {$i$};
        \node[filled] at (2*0.6, -5*0.6) {$i$};
    \end{scope}

    \draw[arrow] ([xshift=0.35cm]left.east) -- ([xshift=-0.35cm]right.west);

  \end{tikzpicture}
  \caption{Illustration for Corollary \ref{cor_A1}.}
  \label{fig:action-t_i-A}
\end{figure}
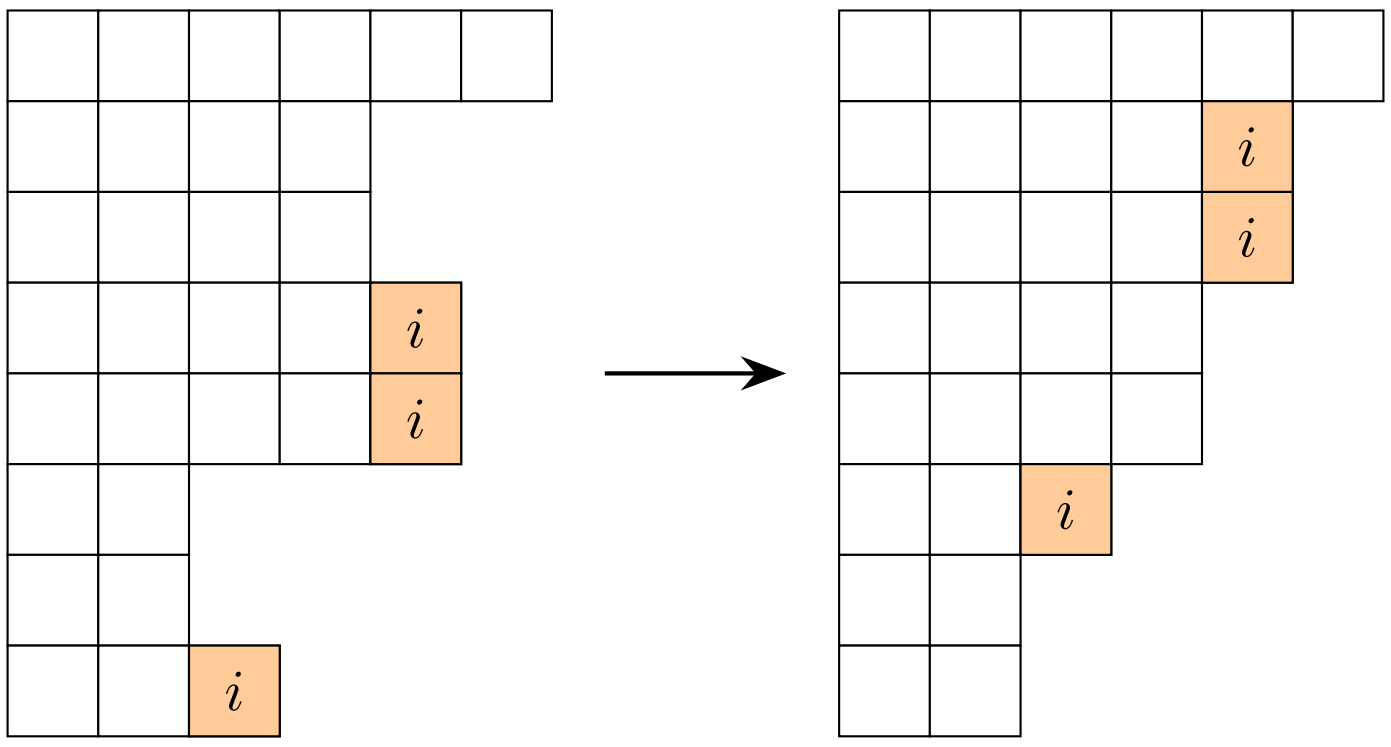

\begin{corollary}
\label{cor_A1}
Let $y = (D^{1}, \ldots, D^{N}) \in \max \mathfrak{T}^{n}(N, n+1)$. Then
\[
\mathbf{t}_i \cdot y = (D^{1}, \ldots, D^{i-1}, (D^{i})^*, D^{i+1}, \ldots, D^N),
\]
where $(D^{1}, \ldots, D^{i-1}, (D^{i})^*) \in \max \mathfrak{T}^n(i, n+1)$ is obtained from the tableau
\[
\bigl(D^{1}, \ldots, D^{i-1}, (D^{i+1}-D^{i}) + D^{i-1}\bigr) \in \mathfrak{T}^{n}(i, n+1)
\]
by moving all cells labelled $i$ upward as far as possible within the columns. See Figure~\ref{fig:action-t_i-A}.
\end{corollary}

\begin{proof}
Let $a=(\mu_1,\ldots,\mu_N)\in\max\Cr{B}_{\Lambda}^{\tens N}$ be such that $\Cr{K}^{A}_N(a)=y$. By definition of the action of $\mathbf{t}_i$ on $\max\mathfrak{T}^*(N,n+1)$,
\[
\mathbf{t}_i\cdot y=\Cr{K}^{A}_N(\mathbf{t}_i\cdot a).
\]
By Corollary \ref{cor_3.1},
\[
\mathbf{t}_i\cdot a
=(\mu_1,\ldots,\mu_{i-1},\mu_{i+1}^{*},\mu_i^{*},\mu_{i+2},\ldots,\mu_N),
\]
where $\mu_{i+1}^{*}$ is such that $(\mu_1,\ldots,\mu_{i-1},\mu_{i+1}^{*})$ is the highest weight element in the connected component of $(\mu_1,\ldots,\mu_{i-1},\mu_{i+1})$ in $\Cr{B}_{\Lambda}^{\tens i}$, and $\mu_i^{*}$ satisfies $\mu_i+\mu_{i+1}=\mu_i^{*}+\mu_{i+1}^{*}$. Hence
\[
\mathbf{t}_i\cdot y
=\Cr{K}^{A}_N(\mu_1,\ldots,\mu_{i-1},\mu_{i+1}^{*},\mu_i^{*},\ldots,\mu_N)
=(D^1,\ldots,D^{i-1},(D^i)^*,D^{i+1},\ldots,D^N).
\]
Indeed, since the $k$-th Young diagram in $y$ depends only on $\mu_1+\cdots+\mu_k$ and total exterior degree of $(\mu_1, \ldots, \mu_{k}) \in \Cr{B}_{\Lambda}^{\tens k}$, the involution $\mathbf{t}_i$ affects only the $i$-th diagram $D^i$. By definition of the crystal structure on $\mathfrak{T}^n(i,n+1)$,
\[
\Cr{K}^{A}_i(\mu_1,\ldots,\mu_{i-1},\mu_{i+1}^{*})
=(D^1,\ldots,D^{i-1},(D^i)^*)
\]
is a highest weight element in the connected component of
\[
\Cr{K}^{A}_i(\mu_1,\ldots,\mu_{i-1},\mu_{i+1})
=(D^1,\ldots,D^{i-1},D^{i-1}+D^{i+1}-D^i).
\]
The last equality follows from
\[
\mu_1+\cdots+\mu_{i-1}+\mu_{i+1}
=\sum_{k=1}^{n+1}\bigl(l_k^{[i-1]}(a)+l_k^{[i+1]}(a)-l_k^{[i]}(a)\bigr)\xi_k.
\]
Thus $(D^1,\ldots,D^{i-1},(D^i)^*)$ is the highest weight element of the connected component of $(D^1,\ldots,D^{i-1},D^{i-1}+D^{i+1}-D^i)$ in $\mathfrak{T}^n(i,n+1)$. By Proposition \ref{prop_A3}, this highest weight element is obtained from $(D^1,\ldots,D^{i-1},D^{i-1}+D^{i+1}-D^i)$ by moving all cells labelled $i$ upward as far as possible within the columns, since
\[
(D^1,\ldots,D^{i-1})
=\Cr{K}^{A}_{i-1}(\mu_1,\ldots,\mu_{i-1})
\in\max\mathfrak{T}^n(i-1,n+1).
\]
\end{proof}

As was proved in Proposition \ref{prop_A2}, the set $\max \mathfrak{T}^n(N, n+1)$ equals the set $\operatorname{SSYT}^n(N,n+1)^t$. The next theorem expresses the action of the local generators $\mathbf{t}_i$ of the cactus group $\mathcal{C}_N$ on $\max \mathfrak{T}^n(N,n+1)$ via the Bender--Knuth involution on semistandard Young tableaux, see Subsection \ref{Bender-Knuth}.

\begin{theorem}
\label{th_A1}
Let $y \in \max \mathfrak{T}^n(N, n+1) = \operatorname{SSYT}^n(N,n+1)^t$. Then
\[
(\mathbf{t}_i \cdot y)^{t} = \tau_i(y^{t}),
\]
where $\tau_i$ denotes the standard Bender--Knuth involution on semistandard Young tableaux defined in Subsection \ref{Bender-Knuth}.
\end{theorem}

\begin{proof}
Let $y=(D^{1},\ldots,D^{N})\in\max\mathfrak{T}^{*}(N,n+1)$. By Corollary~\ref{cor_A1},
\[
\mathbf{t}_i\cdot y=(D^1,\ldots,D^{i-1},(D^i)^*,D^{i+1},\ldots,D^{N}),
\]
where $y^*=(D^1,\ldots,D^{i-1},(D^i)^*)\in\max\mathfrak{T}^{*}(i,n+1)$ is obtained from $y'=(D^1,\ldots,D^{i-1},\,D^{i-1}+D^{i+1}-D^i) \in \mathfrak{T}^{*}(i, n+1)$ by moving all cells labelled $i$ upward as far as possible within the columns.

Consider the skew tableau $y_{[i,i+1]}$ formed by the cells of $y$ labelled $i$ and $i+1$. In each column, read from top to bottom, these cells form four consecutive blocks:
\begin{itemize}[nosep, leftmargin=*]
    \item $a$ cells labelled $i$, each having a cell labelled $i+1$ directly to its right;
    \item $b$ cells labelled $i$ with no cell labelled $i+1$ to the right;
    \item $c$ cells labelled $i+1$ with no cell labelled $i$ to the left;
    \item $d$ cells labelled $i+1$, each having a cell labelled $i$ directly to its left.
\end{itemize}

The corresponding column of $y'_{[i]}$ consists, from top to bottom, of:
\begin{itemize}[nosep, leftmargin=*]
    \item $a$ cells labelled $i$;
    \item $b$ empty positions;
    \item $c$ cells labelled $i$;
    \item $d$ empty positions, each having a cell labelled $i$ directly to its left.
\end{itemize}

By definition, $y^*$ is obtained from $y'$ by moving all cells labelled $i$ upward as far as possible. In the column under consideration this means that the $c$ block moves upward until it merges with the $a$ block. Hence the column of $y^*_{[i]}$ consists, from top to bottom, of:
\begin{itemize}[nosep, leftmargin=*]
    \item $a$ cells labelled $i$;
    \item $c$ cells labelled $i$;
    \item $b$ empty positions;
    \item $d$ empty positions, each having a cell labelled $i$ directly to its left.
\end{itemize}

Now $y^*_{[i]}$ coincides with $(\mathbf{t}_i\cdot y)_{[i]}$. Since the shape of $(\mathbf{t}_i\cdot y)_{[i,i+1]}$ equals that of $y_{[i,i+1]}$, we obtain $(\mathbf{t}_i\cdot y)_{[i,i+1]}$ by adding the $i+1$-cells back into $y^*_{[i]}$ so that the skew shape is restored. Therefore the corresponding column of $(\mathbf{t}_i\cdot y)_{[i,i+1]}$ consists, from top to bottom, of:
\begin{itemize}[nosep, leftmargin=*]
    \item $a$ cells labelled $i$, each having a cell labelled $i+1$ directly to its right;
    \item $c$ cells labelled $i$ with no cell in the same row;
    \item $b$ cells labelled $i+1$ with no cell in the same row;
    \item $d$ cells labelled $i+1$, each having a cell labelled $i$ directly to its left.
\end{itemize}

Thus $\mathbf{t}_i$ acts on each column of $y_{[i,i+1]}$ by swapping the $b$ and $c$ blocks, and is the identity outside $y_{[i,i+1]}$. Transposing, each row of $y^{t}_{[i,i+1]}$ is transformed by swapping its $b$ and $c$ blocks, which is precisely the definition of the Bender--Knuth involution $\tau_i$ (see Subsection~\ref{Bender-Knuth}). Hence $(\mathbf{t}_i\cdot y)^{t}=\tau_i(y^{t})$.
\end{proof}

Theorem \ref{th_A1} provides a combinatorial interpretation of the action of the local generators $\mathbf{t}_i$ on $\max \Cr{B}_{\Lambda}^{\tens N}$.

\begin{remark}
    In \cite{Westbury}, in Section 5.5, an identification was obtained between the local moves on the crystal corresponding to the tensor product of exterior powers of the standard representation of $\operatorname{GL}(n)$ and the action of the Bender--Knuth involutions on semistandard Young tableaux. This is the content of Theorem \ref{th_A1}, with the usual adjustment from $\operatorname{GL}_{n+1}$ to $\mathfrak{sl}_{n+1}$.
\end{remark}


\subsection{Case $\mathfrak{g}= B_n$}

In this section we obtain an explicit description of the action of the local
generators of the cactus group on the \(N\)-th tensor power
\(\Cr{B}_{\Lambda_n}^{\otimes N}\) of the unique nontrivial minuscule crystal in
type \(B\). The crystal \(\Cr{B}_{\Lambda_n}\) arises from the
\(B_n\)-module \(\Lambda\mathbb{C}^{n}\). As before, we describe this action in
terms of automorphisms of semistandard tableaux. To this end, we construct a
bijection between the highest-weight elements of
\(\Cr{B}_{\Lambda_n}^{\otimes N}\) and a subset of semistandard
tableaux. We begin, as before, with some technical preliminaries.

Consider the following elements of the weight lattice $P$:
\begin{gather}
\xi_1 = \Lambda_1, \\
\xi_i = \Lambda_i - \Lambda_{i-1} \quad \text{for } i = 2, \ldots, n-1, \\
\xi_n = 2 \Lambda_n - \Lambda_{n-1}.
\end{gather}
The simple roots are given by
\[
\alpha_i = \xi_i - \xi_{i+1} \quad \text{for } i = 1, \ldots, n-1,
\qquad
\alpha_n = \xi_n.
\]
Clearly, $\xi_1, \ldots, \xi_n$ form a basis of $\mathfrak{h}^{*}$, so every weight $\lambda \in P$ has a unique decomposition $\lambda = x_1 \xi_1 + \ldots + x_n \xi_n$.

As in the case $A_n$, we first describe $P$ and $P_+$ in the basis $\xi_i$.

\begin{lemma}
\label{lemma_B1}
Let $\lambda = x_1 \xi_1 + x_2 \xi_2 + \ldots + x_n \xi_n$. Then $\lambda \in P$ if and only if $x_i \in \frac{1}{2}\mathbb{Z}$ and $x_i - x_j \in \mathbb{Z}$ for all $i, j \in \{1, \ldots, n\}$. Moreover, $\lambda \in P_+$ if and only if $\lambda \in P$ and $x_1 \geqslant x_2 \geqslant \ldots \geqslant x_n \geqslant 0$.
\end{lemma}

The lemma follows from the equality
\begin{equation} \label{eq_B1}
\lambda = x_1\xi_1 + \ldots + x_n \xi_n = (x_1 - x_2) \Lambda_1 + \ldots + (x_{n-1} - x_{n}) \Lambda_{n-1} + 2 x_n \Lambda_n.
\end{equation}
Indeed, the right-hand side lies in $P$ if and only if $x_i - x_{i+1} \in \mathbb{Z}$ for $i=1,\ldots,n-1$ and $2x_n \in \mathbb{Z}$, which is equivalent to $x_i \in \frac{1}{2}\mathbb{Z}$ and $x_i - x_j \in \mathbb{Z}$ for all $i,j$.

It follows immediately from \eqref{eq_B1} that
\begin{gather}
\label{eq_B2}
\lambda^{(i)} := \langle \lambda, \alpha_i^{\vee}\rangle = x_i - x_{i+1}, \quad \text{for } i = 1, 2, \ldots, n-1, \\
\label{eq_B3}
\lambda^{(n)} := \langle \lambda, \alpha_n^{\vee} \rangle = 2x_n.
\end{gather}

For $\mathfrak{g}= B_n$, the only minuscule crystal is $\Cr{B}_{\Lambda_n}$. Its underlying set is the $W$-orbit $W\Lambda_{n}$, where $W$ denotes the Weyl group. In this case the Weyl group is isomorphic to $S_n \ltimes (\mathbb{Z}/2\mathbb{Z})^{n}$ and acts on $P$ by permutations and sign changes of the coefficients $x_i$. Thus the elements of $\Cr{B}_{\Lambda_n}$ are the sums $\sum_{i=1}^{n} x_i \xi_i$ with $x_i = \pm \frac{1}{2}$.

We now encode elements of $\Cr{B}_{\Lambda_n}^{\tens N}$ by cell tableaux.

Let $a = (\mu_1, \ldots, \mu_N) \in \Cr{B}_{\Lambda_n}^{\tens N}$. For each $1 \leqslant m \leqslant N$ we define $l_i^{[m]}(a)$ and $r_{i}^{[m]}(a)$ by
\begin{gather} \label{eq_B4}
\mu_1 + \ldots + \mu_m = \sum_{i=1}^{n}\frac{1}{2}\bigl(r_i^{[m]}(a) - l_{i}^{[m]}(a)\bigr) \xi_i, \\
\label{eq_B4.1}
l_i^{[m]}(a) + r_{i}^{[m]}(a) = m, \quad \text{for } i = 1, 2, \ldots, n.
\end{gather}

\begin{remark}
\label{rem_B1}
The number $l_i^{[m]}(a)$ (resp.\ $r_i^{[m]}(a)$) equals the number of weights $\mu_j$ among $\mu_1, \ldots, \mu_m$ whose coefficient of $\xi_i$ is $-\frac{1}{2}$ (resp.\ $\frac{1}{2}$) in the decomposition of the weight in the basis $\xi_1, \ldots, \xi_n$.
\end{remark}

Let $\operatorname{D}^{m}(a)$ be the cell diagram with $n$ rows in which the $n-j+1$-st row contains exactly $l_{j}^{[m]}(a)$ cells.

\begin{proposition}
\label{prop_B1}
The map $\Cr{K}_N^{B}: \Cr{B}_{\Lambda_n}^{\tens N} \xrightarrow{\sim} \mathfrak{T}(N,n)$ defined by
\[
a \mapsto (\operatorname{D}^1(a),\operatorname{D}^2(a), \ldots, \operatorname{D}^N(a))
\]
is a bijection.
\end{proposition}

\begin{proof}
Let $a=(\mu_1,\ldots,\mu_N)\in\Cr{B}_{\Lambda_n}^{\tens N}$. By Remark~\ref{rem_B1}, the tuple $(\operatorname{D}^1(a),\ldots,\operatorname{D}^N(a))$ is a cell tableau in $\mathfrak{T}(N,n)$. Indeed, for each $j$, the difference $l_j^{[m]}(a) - l_j^{[m-1]}(a)$ is either $0$ or $1$. Hence, in each row of the skew diagram $\operatorname{D}^m(a) \setminus \operatorname{D}^{m-1}(a)$ there is at most one cell, so this skew diagram is a vertical strip.

Conversely, let $y=(D^1,\ldots,D^N)\in\mathfrak{T}(N,n)$. We show that there is a unique element $(\mu_1,\ldots,\mu_N)\in\Cr{B}_{\Lambda_n}^{\tens N}$ satisfying $\Cr{K}_N^{B}(\mu_1,\ldots,\mu_N)=y$. Indeed, for each $m = 1, \ldots, N$ the coefficient of $\xi_j$ in $\mu_m$ is determined by $y$: it equals $-\frac{1}{2}$ if $y$ contains a cell in the $(n-j+1)$-st row labelled $m$, and $\frac{1}{2}$ otherwise. This specifies each $\mu_m$ uniquely, so $\Cr{K}_N^{B}$ is both injective and surjective.
\end{proof}

We endow the set $\mathfrak{T}(N, n)$ with the crystal structure using the bijection $\Cr{K}_N^{B}$. The action of the root operator $\tilde e_i$ on $y \in \mathfrak{T}(N, n)$ is given by
\begin{equation} \label{eq_B5}
\tilde e_i \cdot y := \Cr{K}_N^{B}\bigl(\tilde e_i \cdot (\Cr{K}_N^{B})^{-1}(y)\bigr).
\end{equation}
Next we want to describe the cell tableaux corresponding to the highest weight elements of $\Cr{B}_{\Lambda_n}^{\tens N}$, i.e.\ the set $\max \mathfrak{T}(N, n)$.

\begin{proposition}
\label{prop_B2}
Let $a \in \Cr{B}_{\Lambda_n}^{\tens N}$. Then $a \in \max \Cr{B}_{\Lambda_n}^{\tens N}$ if and only if the corresponding cell tableau $\Cr{K}_N^{B}(a)$ is a transposed short semistandard Young tableau of type $B$ of height $N$ and width $n$, i.e.\ $\Cr{K}_N^{B}(a)^{t} \in \operatorname{SSSYT}^{B}(N, n)$. In other words, the set of highest weight elements of the crystal $\mathfrak{T}(N,n)$, $\max \mathfrak{T}(N,n)$, equals $\operatorname{SSSYT}^{B}(N, n)^{t}$.
\end{proposition}

\begin{proof}
By Corollary~\ref{cor_3.1},
\[
a=(\mu_1,\ldots,\mu_N)\in \max \Cr{B}_{\Lambda_n}^{\tens N}
\iff
\mu_1+\cdots+\mu_m\in P_+ \qquad (m=1,\ldots,N).
\]
Equations \eqref{eq_B4} and \eqref{eq_B4.1} give
\begin{equation} \label{eq_B4.0}
\mu_1+\cdots+\mu_m
=\sum_{i=1}^{n}\Bigl(\frac{m}{2}-l_i^{[m]}\Bigr)\xi_i
\qquad (m=1,\ldots,N).
\end{equation}
Therefore, by Lemma~\ref{lemma_B1} and \eqref{eq_B4}, the condition $\mu_1+\cdots+\mu_m\in P_+$ for all $m$ is equivalent to
\begin{equation}
\label{eq_B4_-1}
\frac{m}{2}\ge l_n^{[m]}(a)\ge l_{n-1}^{[m]}(a)\ge\cdots\ge l_1^{[m]}(a)
\qquad (m=1,\ldots,N),
\end{equation}
which in turn is equivalent to
\[
\operatorname{D}^m(a)^{t}
=(l_n^{[m]},\ldots,l_1^{[m]})^t
\in \operatorname{SYD}^{B}(m,n)
\qquad (m=1,\ldots,N).
\]
Since $\operatorname{D}^m(a)\setminus\operatorname{D}^{m-1}(a)$ is a vertical strip, its transpose $\operatorname{D}^m(a)^t\setminus\operatorname{D}^{m-1}(a)^t$ is a horizontal strip. Hence the above conditions are equivalent to
\[
\Cr{K}_N^{B}(a)^t
=(\operatorname{D}^1(a)^t,\ldots,\operatorname{D}^{N}(a)^t)
\in \operatorname{SSSYT}^B(N,n),
\]
as required.
\end{proof}

By Proposition \ref{prop_B1}, the action of the local generators $\mathbf{t}_i \in \mathcal{C}_N$ on $\max \Cr{B}_{\Lambda_n}^{\otimes N}$ induces, via the bijection $\Cr{K}_N^B$, an action of $\mathbf{t}_i$ on the set $\max \mathfrak{T}(N,n)$, which by Proposition \ref{prop_B2} coincides with the set $\operatorname{SSSYT}^{B}(N, n)^t$. Our goal is to describe the latter explicitly and thereby present a combinatorial interpretation of the action of $\mathbf{t}_i$ on $\max \Cr{B}_{\Lambda_n}^{\otimes N}$.

To understand the cactus group action, we first describe the action of a single root operator.

\begin{proposition}
\label{prop_B3}
Let $y=(D^1,\ldots,D^{N-1},D^N)\in\mathfrak T(N,n)$ be such that
\[
(D^1,\ldots,D^{N-1})\in\max\mathfrak T(N-1,n).
\]
The action of the root operator $\tilde e_j$ on $y$ is defined as follows.

\begin{description}
  \item[Case $j\ne n$.]
  If
  \[
    D^{N-1}_{n-j+1}=D^{N-1}_{n-j},
  \]
  i.e.\ the numbers of cells with labels less than $N$ in rows $n-j+1$ and $n-j$ coincide, and
  \begin{itemize}
    \item there is a cell containing $N$ in row $n-j+1$,
    \item there is no cell containing $N$ in row $n-j$,
  \end{itemize}
  then $\tilde e_j y$ is obtained by moving the cell containing $N$ from row $n-j+1$ up to row $n-j$. Otherwise, $\tilde e_j y=0$. See Figure~\ref{fig:action-ej}.

  \item[Case $j=n$.]
  If
  \[
    D^{N-1}_1=\frac{N-1}{2}
  \]
  and there is a cell containing $N$ in the first row, then $\tilde e_n y$ is obtained by removing this cell. Otherwise, $\tilde e_n y=0$. See Figure \ref{fig:action-en}.
\end{description}

Here $0$ is the zero element of the crystal $\mathfrak T(N,n)$.
\end{proposition}

\begin{proof}
Let $a=(\mu_1,\ldots,\mu_N)\in \Cr{B}_{\Lambda_n}^{\tens N}$ be such that $\Cr{K}_N^{B}(a)=y$. Since $(D^1,\ldots,D^{N-1})$ is a highest weight element, so is $(\mu_1,\ldots,\mu_{N-1})$. By the crystal structure, $\tilde e_j y=\Cr{K}_N^B(\tilde e_j a)$, hence $\tilde e_j y=0$ if and only if $\tilde e_j a=0$. By the tensor product rule, $\tilde e_j a\neq0$ if and only if $\varphi_j(\mu_1,\ldots,\mu_{N-1})<\varepsilon_j(\mu_N)$. Let $\lambda=\mu_1+\cdots+\mu_{N-1}$. Since $\mu_N\in\Cr{B}_{\Lambda_n}$, this is equivalent to
\begin{equation} \label{eq_B6}
\varepsilon_j(\mu_N)=1
\quad\text{and}\quad
\lambda^{(j)}=0.
\end{equation}
Using the decompositions of $\mu_N$ and $\lambda$ in the basis $\{\xi_i\}$, see \eqref{eq_B4.0} and formulas \eqref{minusculeepsphi} and \eqref{eq_B2}, we obtain that condition \eqref{eq_B6} for $j\neq n$ is equivalent to
\[
l_j^{[N-1]}=l_{j+1}^{[N-1]},
\qquad
l_{j+1}^{[N]}-l_j^{[N]}=-1.
\]
In terms of $y$, this means that rows $n-j+1$ and $n-j$ contain the same number of cells with labels $\le N-1$, there is no cell labelled $N$ in row $n-j$, and there is one in row $n-j+1$.

In this case $\tilde e_j a=(\mu_1, \ldots, \mu_{N-1}, \mu_N + \alpha_j)=:a'$, and $\tilde e_j y=\Cr{K}_N^B(a')=(D^1, \ldots, D^{N-1}, (D^N)^*)$, where $(D^N)^* =(l_n^{[N]}(a'), \ldots, l_1^{[N]}(a'))$. Since
\[
\sum_{i=1}^n \bigl(l_i^{[N]}(a)-l_i^{[N]}(a')\bigr)\xi_i
=\alpha_j=\xi_j-\xi_{j+1},
\]
we have
\[
l_i^{[N]}(a')=l_i^{[N]}(a) \quad (i\neq j, j+1),
\]
\[
l_j^{[N]}(a')=l_j^{[N]}(a)-1,
\qquad
l_{j+1}^{[N]}(a')=l_{j+1}^{[N]}(a)+1.
\]
Thus $(D^N)^{*}$ is obtained from $D^N$ by moving one cell from row $n-j+1$ to row $n-j$.

For $j=n$, condition \eqref{eq_B6} is equivalent to
\[
\frac{N-1}{2}-l_n^{[N-1]}=0,
\qquad
l_n^{[N-1]}-l_n^{[N]}=-1,
\]
so the first row of $D^{N-1}$ has exactly $\frac{N-1}{2}$ cells and there is a cell labelled $N$ in the first row. Then $\tilde e_n a=(\mu_1, \ldots, \mu_{N-1}, \mu_N + \alpha_n)=:a'$, and $\tilde e_n y=\Cr{K}_N^B(a')=(D^1, \ldots, D^{N-1}, (D^N)^*)$. Since
\[
\sum_{i=1}^n \bigl(l_i^{[N]}(a)-l_i^{[N]}(a')\bigr)\xi_i
=\alpha_n=\xi_n,
\]
we have
\[
l_i^{[N]}(a')=l_i^{[N]}(a) \quad (i\neq n),
\qquad
l_n^{[N]}(a')=l_n^{[N]}(a)-1.
\]
Thus $(D^N)^{*}$ is obtained from $D^N$ by removing one cell from the first row.
\end{proof}

\begin{figure}[htbp]
  \centering
\begin{tikzpicture}
[
  cell/.style={draw, minimum size=6mm, inner sep=0pt, anchor=south west},
  cellhi/.style={draw, minimum size=6mm, inner sep=0pt, anchor=south west,
                 fill=red!25},
  num/.style={font=\small},
  numhi/.style={font=\small\bfseries, text=red!70!black},
  rowlabelL/.style={font=\scriptsize, anchor=east},
  rowlabelR/.style={font=\scriptsize, anchor=west},
]

\foreach \c in {0,...,3}{
  \node[cell] at (\c*0.6, 3.6) {};
}

\foreach \c in {0,...,2}{
  \node[cell] at (\c*0.6, 3.0) {};
}
\node[rowlabelL] at (-0.1, 3.3) {$n-j$};

\foreach \c in {0,...,2}{
  \node[cell] at (\c*0.6, 2.4) {};
}
\node[cellhi] at (3*0.6, 2.4) {};
\node[numhi] at (3*0.6+0.3, 2.7) {$N$};
\node[rowlabelL] at (-0.1, 2.7) {$n-j+1$};

\foreach \c in {0,...,1}{
  \node[cell] at (\c*0.6, 1.8) {};
}

\draw[->, thick] (2.9, 2.7) -- (4.3, 2.7);
\node at (3.6, 3.05) {$\tilde e_j$};

\begin{scope}[xshift=5.2cm]

  \foreach \c in {0,...,3}{
    \node[cell] at (\c*0.6, 3.6) {};
  }

  \foreach \c in {0,...,2}{
    \node[cell] at (\c*0.6, 3.0) {};
  }
  \node[cellhi] at (3*0.6, 3.0) {};
  \node[numhi] at (3*0.6+0.3, 3.3) {$N$};
  \node[rowlabelR] at (2.4, 3.3) {$n-j$};

  \foreach \c in {0,...,2}{
    \node[cell] at (\c*0.6, 2.4) {};
  }
  \node[rowlabelR] at (2.4, 2.7) {$n-j+1$};

  \foreach \c in {0,...,1}{
    \node[cell] at (\c*0.6, 1.8) {};
  }
\end{scope}

\end{tikzpicture}
\caption{$j \neq n$}
  \label{fig:action-ej}
\end{figure}

\begin{figure}[htbp]
  \centering
\begin{tikzpicture}
[
  cell/.style={draw, minimum size=6mm, inner sep=0pt, anchor=south west},
  cellhi/.style={draw, minimum size=6mm, inner sep=0pt, anchor=south west,
                 fill=red!25},
  num/.style={font=\small},
  numhi/.style={font=\small\bfseries, text=red!70!black},
  rowlabelL/.style={font=\scriptsize, anchor=east},
  brace/.style={decorate, decoration={brace, amplitude=3pt}},
]

\foreach \c in {0,...,2}{
  \node[cell] at (\c*0.6, 3.6) {};
}
\node[cellhi] at (3*0.6, 3.6) {};
\node[numhi] at (3*0.6+0.3, 3.9) {$N$};
\node[rowlabelL] at (-0.1, 3.9) {$1$};

\draw[brace] (0, 4.2) -- (3*0.6, 4.2);
\node[font=\scriptsize] at (0.9, 4.5) {$\frac{N-1}{2}$};

\foreach \c in {0,...,2}{
  \node[cell] at (\c*0.6, 3.0) {};
}

\foreach \c in {0,...,1}{
  \node[cell] at (\c*0.6, 2.4) {};
}

\foreach \c in {0,...,1}{
  \node[cell] at (\c*0.6, 1.8) {};
}

\draw[->, thick] (2.9, 3.3) -- (4.3, 3.3);
\node at (3.6, 3.65) {$\tilde e_n$};

\begin{scope}[xshift=5.2cm]

  \foreach \c in {0,...,2}{
    \node[cell] at (\c*0.6, 3.6) {};
  }

  \foreach \c in {0,...,2}{
    \node[cell] at (\c*0.6, 3.0) {};
  }

  \foreach \c in {0,...,1}{
    \node[cell] at (\c*0.6, 2.4) {};
  }

  \foreach \c in {0,...,1}{
    \node[cell] at (\c*0.6, 1.8) {};
  }
\end{scope}

\end{tikzpicture}
\caption{$j = n$}
  \label{fig:action-en}
\end{figure}

Using Proposition \ref{prop_B3} as a key lemma, we obtain the following description of the action of $\mathbf{t}_i$. In this statement, columns of a cell diagram are numbered from left to right.

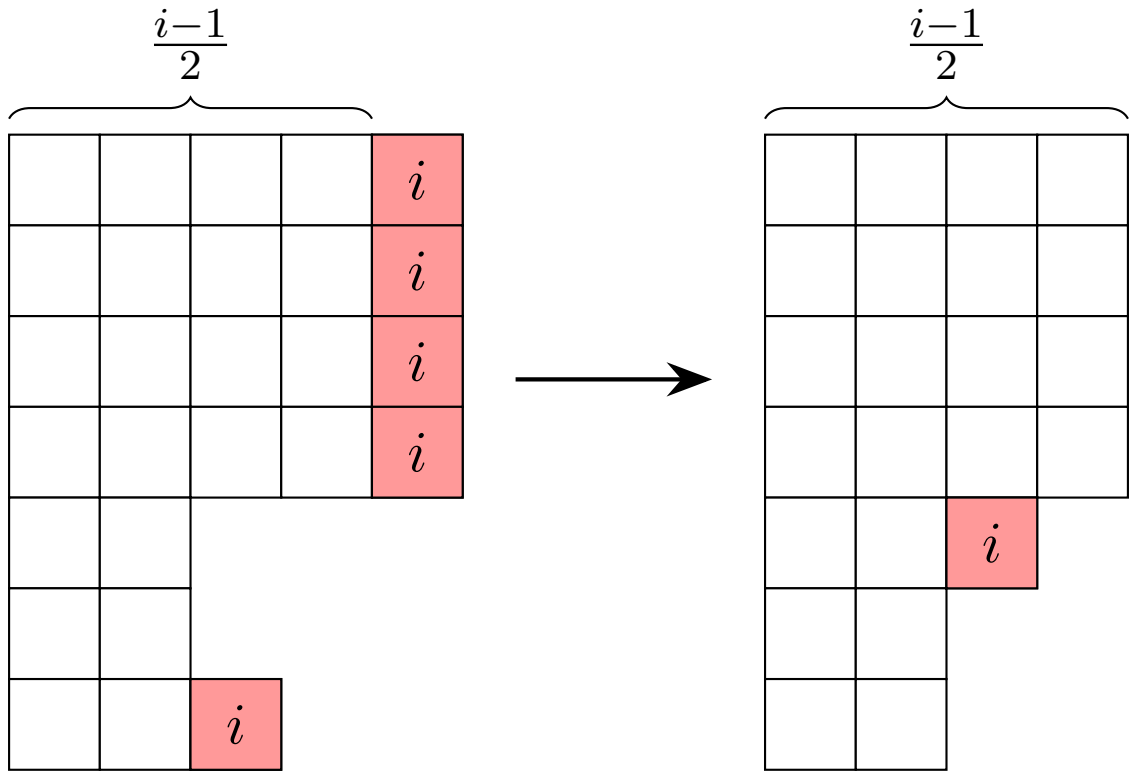
\begin{figure}[htbp]
  \centering
  \begin{tikzpicture}[
      cell/.style={draw, minimum size=0.6cm, inner sep=0pt, outer sep=0pt},
      filled/.style={cell, fill=red!40},
      empty/.style={cell, fill=white},
      arrow/.style={-{Stealth[length=3mm]}, thick}
  ]

    \begin{scope}[local bounding box=left]
        \def\rowA{{5,5,5,5,2,2,3}}

        \foreach \r in {0,...,6} {
            \pgfmathsetmacro{\len}{\rowA[\r]}
            \foreach \c in {0,...,\numexpr\len-1} {
                \node[empty] at (\c*0.6, -\r*0.6) {};
            }
        }

        \node[filled] at (4*0.6, -0*0.6) {$i$};
        \node[filled] at (4*0.6, -1*0.6) {$i$};
        \node[filled] at (4*0.6, -2*0.6) {$i$};
        \node[filled] at (4*0.6, -3*0.6) {$i$};
        \node[filled] at (2*0.6, -6*0.6) {$i$};

        \draw[decorate, decoration={brace, amplitude=4pt, raise=3pt}]
            (-0.3, 0.3) -- (3*0.6+0.3, 0.3);
        \node at (1.5*0.6, 0.9) {$\frac{i-1}{2}$};
    \end{scope}

    \begin{scope}[xshift=5cm, local bounding box=right]
        \def\rowB{{4,4,4,4,3,2,2}}

        \foreach \r in {0,...,6} {
            \pgfmathsetmacro{\len}{\rowB[\r]}
            \foreach \c in {0,...,\numexpr\len-1} {
                \node[empty] at (\c*0.6, -\r*0.6) {};
            }
        }

        \node[filled] at (2*0.6, -4*0.6) {$i$};

        \draw[decorate, decoration={brace, amplitude=4pt, raise=3pt}]
            (-0.3, 0.3) -- (3*0.6+0.3, 0.3);
        \node at (1.5*0.6, 0.9) {$\frac{i-1}{2}$};
    \end{scope}

    \draw[arrow] ([xshift=0.35cm]left.east) -- ([xshift=-0.35cm]right.west);

  \end{tikzpicture}
  \caption{Illustration for Corollary \ref{cor_B1}.}
  \label{fig:action-t_i-B}
\end{figure}

\begin{corollary}
\label{cor_B1}
Let $y = (D^{1}, \ldots, D^{N}) \in \max \mathfrak{T}(N, n)$. Then
\[
\mathbf{t}_i \cdot y = (D^{1}, \ldots, D^{i-1}, (D^{i})^*, D^{i+1}, \ldots, D^N),
\]
where $(D^{1}, \ldots, D^{i-1}, (D^{i})^*) \in \max \mathfrak{T}(i, n)$ is obtained from the tableau
\[
\bigl(D^{1}, \ldots, D^{i-1}, (D^{i+1}-D^{i}) + D^{i-1}\bigr) \in \mathfrak{T}(i, n)
\]
by moving all cells labelled $i$ upward as far as possible within the columns; 
If $D^{i-1}_1 < \frac{i-1}{2}$ then no exceptional deletion needed. If $D_1^{i-1} = \frac{i-1}{2}$, delete the cells in the $\frac{i+1}{2}$-th column.  
See Figure \ref{fig:action-t_i-B}.
\end{corollary}

\begin{proof}
Consider $a=(\mu_1,\ldots,\mu_N)\in\max\Cr{B}_{\Lambda_n}^{\tens N}$ such that $\Cr{K}_N^{B}(a)=y$. The proof that
\[
\mathbf{t}_i \cdot y = (D^{1}, \ldots, D^{i-1}, (D^{i})^{*}, \ldots, D^{N}),
\]
where $y^{*}=(D^{1},\ldots,D^{i-1},(D^{i})^*)$ is a highest weight element of the connected component of $y'=(D^{1},\ldots,D^{i-1},\,D^{i-1}+D^{i+1}-D^{i})\in\mathfrak{T}(i,n)$, is essentially identical to the one given in the proof of Corollary~\ref{cor_A1}. The only modification, aside from replacing $\Cr{K}_{*}^{A}$ by $\Cr{K}_{*}^{B}$, is that
\[
\Cr{K}_N^{B}(\mu_1,\ldots,\mu_{i-1},\mu_{i+1})
=(D^{1}, \ldots, D^{i-1}, D^{i-1}+D^{i+1}-D^{i})
\]
now follows from
\[
\mu_{1}+\cdots+\mu_{i-1}+\mu_{i+1}
=\sum_{k=1}^{n}\Bigl(\frac{i}{2}
-\bigl(l_k^{[i-1]}(a)+l_k^{[i+1]}(a)-l_k^{[i]}(a)\bigr)\Bigr)\xi_k.
\]
By Proposition~\ref{prop_B3}, since \[
(D^1,\ldots,D^{i-1}) =\Cr{K}_{i-1}^{B}(\mu_1, \ldots, \mu_{i-1}) \in\max\mathfrak{T}(i-1,n).
\] this highest weight element of the connected component of $y'$ is obtained from $y'$ by moving all cells labelled $i$ upward as far as possible within the columns and then removing from the $\frac{i+1}{2}$-th column all the cells labelled $i$, if $D^{i-1}_1 = \frac{i-1}{2}$.

\end{proof}

The set $\max \mathfrak{T}(N, n)$ equals the set $\operatorname{SSSYT}^B(N,n)^t$, see Proposition \ref{prop_B2}. The next theorem expresses the action of the local generators $\mathbf{t}_i$ of the cactus group $\mathcal{C}_N$ on $\max \mathfrak{T}(N,n)$ via the Bender--Knuth involution of type $B$ on short semistandard Young tableaux, see Subsection \ref{Bender-Knuth}.

\begin{theorem}
\label{th_B1}
Let $y \in \max \mathfrak{T}(N, n)$. Then
\[
(\mathbf{t}_i \cdot y)^{t} = \tau_i^B(y^{t}),
\]
where $\tau_i^{B}$ denotes the Bender--Knuth involution on short semistandard Young tableaux of type $B$ defined in Subsection \ref{Bender-Knuth}.
\end{theorem}

\begin{proof}
Let $y=(D^{1},\ldots,D^{N})\in\max\mathfrak{T}(N,n)$. By Corollary~\ref{cor_B1},
\[
\mathbf{t}_i\cdot y
=
(D^{1},\ldots,D^{i-1},(D^{i})^{*},D^{i+1},\ldots,D^{N}),
\]
where the tableau
\[
y^{*}=(D^{1},\ldots,D^{i-1},(D^{i})^{*})\in\max\mathfrak{T}(i,n)
\]
is obtained from
\[
y'=(D^{1},\ldots,D^{i-1},\,D^{i-1}+D^{i+1}-D^{i})\in\mathfrak{T}(i,n)
\]
by moving all cells labelled $i$ upward as far as possible within their columns, and then, if the first row of $D^{i-1}$ has exactly $\frac{i-1}{2}$ cells, by deleting from the last column all cells labelled $i$.

We consider two cases.

\medskip
\noindent\textbf{Case 1: $D^{i-1}_{1}<\frac{i-1}{2}$.}

Then no deletion occurs, so $y^{*}$ is obtained from $y'$ simply by moving all cells labelled $i$ upward as far as possible within their columns. Repeating the argument in the proof of Theorem~\ref{th_A1}, we obtain
\[
(\mathbf{t}_i\cdot y)^{t}=\tau_i(y^{t}).
\]
On the other hand, the condition $D^{i-1}_{1}<\frac{i-1}{2}$ is equivalent to saying that the first column of $y^{t}\in\operatorname{SSSYT}^{B}(N,n)$ contains fewer than $\frac{i-1}{2}$ cells whose entries are less than $i$. In this situation, by the definition of the involution $\tau_i^{B}$ (see Subsection \ref{Bender-Knuth}),
\[
\tau_i^{B}(y^{t})=\tau_i(y^{t}).
\]
Hence $\tau_i^{B}(y^{t})=(\mathbf{t}_i\cdot y)^{t}$.

\medskip
\noindent\textbf{Case 2: $D^{i-1}_{1}=\frac{i-1}{2}$.}
We are going to use the notation $y_{[i,j]}$ for the (skew) cell tableau obtained by taking all the cells of $y$ with entries $i, i +1, \ldots, j$. 

Equivalently, the first column of $y^{t}_{[1,i-1]}$ contains exactly $\frac{i-1}{2}$ cells with entries less than $i$. Since $y^{t}\in\operatorname{SSSYT}^{B}(N,n)$ by Proposition \ref{prop_B2}, the first column of $y^{t}_{[1,i]}$ contains at most $\frac{i}{2}$ cells. Hence the last column of $y_{[1,i+1]}$, if it exists, consists only of cells labelled $i+1$. Indeed, if this column contained a cell labelled $i$, then the first column of $y^{t}_{[1,i]}$ would contain more than $\frac{i}{2}$ cells, contradicting the type $B$ shortness condition.

Consider the skew tableau $y_{[i,i+1]}$. As in the proof of Theorem~\ref{th_A1}, in each column these cells form four consecutive blocks: the $a$-block, the $b$-block, the $c$-block, and the $d$-block. The corresponding column in $y'_{[i]}$ admits the same description as in the proof of Theorem~\ref{th_A1}.

The difference appears when passing to $y^{*}_{[i]}$. In the last column (we count starting from the left) of $y_{[i,i+1]}$, if it exists, there are no cells labelled $i$ in the first row, so this column contains only a $c$-block and a $d$-block. Proposition \ref{prop_B3} implies that $y^{*}$ is obtained from $y'$ by moving all cells labelled $i$ upward as far as possible within the columns and then deleting all cells labelled $i$ from the $\frac{i+1}{2}$-th column. Note that, the deletion affects only the last column of $y^{*}_{[i]}$. Therefore every column of $y^{*}_{[i]}$ except the last one is described exactly as in the proof of Theorem~\ref{th_A1}; the last column is obtained from the corresponding column of $y'_{[i]}$ by deleting its $c$-block.

Now $(\mathbf{t}_i\cdot y)_{[i,i+1]}$ is obtained by adding $i+1$-cells to $y^{*}_{[i]}$ so that the skew shape of $y_{[i,i+1]}$ is restored. Consequently, in every column except the last one, this simply swaps the lengths of the $b$-block and the $c$-block. In the last column, $y_{[i,i+1]}$ has only a $c$-block and a $d$-block, while $y^{*}_{[i]}$ has no cells in that column. Hence restoring the shape just restores this column, which consists entirely of $i+1$-cells.

Thus $\mathbf{t}_i$ acts on $y_{[i,i+1]}$ by swapping the $b$- and $c$-blocks in every column except the last one, and acts as the identity everywhere else. After transposition, this is precisely the definition of the involution $\tau_i^{B}$ on $y^{t}\in\operatorname{SSSYT}^{B}(N,n)$ in the case where $y^{t}_{[1,i-1]}$ has exactly $\frac{i-1}{2}$ cells in its first column, see Subsection \ref{Bender-Knuth}. Therefore
\[
(\mathbf{t}_i\cdot y)^{t}=\tau_i^{B}(y^{t}).
\]
\end{proof}

Theorem \ref{th_B1} provides a combinatorial interpretation of the action of the local generators $\mathbf{t}_i$ on $\max \Cr{B}_{\Lambda_n}^{\tens N}$.


\subsection{Case $\mathfrak{g} = D_n$}

In type \(D\), we consider the action of the local generators on the tensor
power of the generalized minuscule crystal
\(\Cr{B}_{S} = \Cr{B}_{\Lambda_{n-1}} \oplus \Cr{B}_{\Lambda_{n}}\).
This crystal arises from the \(D_n\)-module \(\Lambda\mathbb{C}^{n}\). As
before, we describe this action explicitly in terms of automorphisms of
semistandard Young tableaux.

This case was treated in \cite{Svyatnyy_2026}. Here we obtain the same results
by a different method. The case \(\mathfrak{g}=D_n\) is very similar to
\(\mathfrak{g}=B_n\), so most proofs are analogous to those in the \(B_n\)
case.

Consider the following elements of the weight lattice $P$:
\begin{gather}
\xi_1 = \Lambda_1, \\
\xi_i = \Lambda_i - \Lambda_{i-1} \quad \text{for } i = 2, \ldots, n-2, \\
\xi_{n-1} = \Lambda_n + \Lambda_{n-1} - \Lambda_{n-2}, \\
\xi_n = \Lambda_n - \Lambda_{n-1}.
\end{gather}
The simple roots are given by
\[
\alpha_i = \xi_i - \xi_{i+1} \quad \text{for } i = 1, \ldots, n-1,
\qquad
\alpha_n = \xi_{n-1} + \xi_n.
\]
Clearly, $\xi_1, \ldots, \xi_n$ form a basis of $\mathfrak{h}^{*}$, so every weight $\lambda \in P$ has a unique decomposition $\lambda = x_1 \xi_1 + \ldots + x_n \xi_n$.

As before, we first describe $P$ and $P_+$ in the basis $\xi_i$.

\begin{lemma}
\label{lemma_D1}
Let $\lambda = x_1 \xi_1 + x_2 \xi_2 + \ldots + x_n \xi_n$. Then $\lambda \in P$ if and only if $x_i \in \frac{1}{2}\mathbb{Z}$ and $x_i - x_j \in \mathbb{Z}$ for all $i, j \in \{1, \ldots, n\}$. Moreover, $\lambda \in P_+$ if and only if $\lambda \in P$ and
\[
x_1 \geqslant x_2 \geqslant \ldots \geqslant x_{n-1} \geqslant x_n,
\qquad
x_{n-1} + x_n \geqslant 0.
\]
\end{lemma}

The lemma follows from the equality
\begin{equation} \label{eq_D1}
\lambda = x_1\xi_1 + \ldots + x_n \xi_n = (x_1 - x_2) \Lambda_1 + \ldots + (x_{n-2} - x_{n-1}) \Lambda_{n-2} + (x_{n-1} - x_n) \Lambda_{n-1} + (x_{n-1} + x_n) \Lambda_n.
\end{equation}
From \eqref{eq_D1} we obtain
\begin{gather}
\label{eq_D2.1}
\lambda^{(i)} := \langle \lambda, \alpha_i^{\vee}\rangle = x_i - x_{i+1}, \quad \text{for } i = 1, 2, \ldots, n-1; \\
\label{eq_D2.2}
\lambda^{(n)} := \langle \lambda, \alpha_n^{\vee} \rangle = x_{n-1} + x_n.
\end{gather}

Consider the generalized minuscule crystal $\Cr{B}_{S} := \Cr{B}_{\Lambda_{n-1}} \oplus \Cr{B}_{\Lambda_n}$. Its underlying set is $W\Lambda_{n-1} \sqcup W \Lambda_n$, where $W$ denotes the Weyl group. In this case the Weyl group is isomorphic to $S_n \ltimes (\mathbb{Z}/2\mathbb{Z})^{n-1}$ and acts on $P$ by permutations and even sign changes of the coefficients $x_i$. Then the elements of $\Cr{B}_{S}$ are the sums $\sum_{i=1}^{n} x_i \xi_i$ with $x_i = \pm \frac{1}{2}$.

We now encode elements of $\Cr{B}_S^{\tens N}$ by cell tableaux.

For $a = (\mu_1, \ldots, \mu_N) \in \Cr{B}_{S}^{\tens N}$, for each $1 \leqslant m \leqslant N$ and $1 \leqslant i \leqslant n$ define $l_i^{[m]}(a)$ and $r_i^{[m]}(a)$ using the same formulas \eqref{eq_B4}, \eqref{eq_B4.1} as in the previous case $\mathfrak{g} = B_n$. Then, as before, $l_i^{[m]}(a)$ (resp.\ $r_i^{[m]}(a)$) equals the number of weights $\mu_j$ among $\mu_1, \ldots, \mu_m$ whose coefficient of $\xi_i$ is $-\frac{1}{2}$ (resp.\ $\frac{1}{2}$) in the decomposition of the weight in the basis $\xi_1, \ldots, \xi_n$.

As in the case $B_n$, we denote by $\operatorname{D}^{m}(a) = (l_n^{[m]}(a), \ldots, l_1^{[m]}(a))$ the cell diagram with $n$ rows in which the $n-j+1$-st row contains exactly $l_j^{[m]}(a)$ cells.

\begin{proposition}
\label{prop_D1}
The map $\Cr{K}_N^{D}: \Cr{B}_{S}^{\tens N} \xrightarrow{\sim} \mathfrak{T}(N,n)$ defined by
\[
a \mapsto (\operatorname{D}^1(a),\operatorname{D}^2(a), \ldots, \operatorname{D}^N(a))
\]
is a bijection.
\end{proposition}

\begin{proof}
The proof is identical to that of Proposition \ref{prop_B1}.
\end{proof}

As before, we endow the set $\mathfrak{T}(N, n)$ with a crystal structure induced by the bijection $\Cr{K}_N^D$. The action of the root operator $\tilde e_i$ on $y \in \mathfrak{T}(N, n)$ is given by
\begin{equation}
\tilde e_i \cdot y := \Cr{K}_N^{D}\bigl(\tilde e_i \cdot (\Cr{K}_N^{D})^{-1}(y)\bigr).
\end{equation}
Next we describe the cell tableaux corresponding to the highest weight elements of $\Cr{B}_{S}^{\tens N}$.

\begin{proposition}
\label{prop_D2}
Let $a \in \Cr{B}_{S}^{\tens N}$. Then $a \in \max \Cr{B}_{S}^{\tens N}$ if and only if the corresponding cell tableau $\Cr{K}_N^{D}(a)$ is a transposed short semistandard Young tableau of type $D$ of height $N$ and width $n$, i.e.\ $\Cr{K}_N^{D}(a)^{t} \in \operatorname{SSSYT}^{D}(N, n)$. In other words, the set of highest weight elements of the crystal $\mathfrak{T}(N,n)$, $\max \mathfrak{T}(N,n)$, equals $\operatorname{SSSYT}^{D}(N, n)^{t}$.
\end{proposition}

\begin{proof}
The proof is identical to that of Proposition~\ref{prop_B2}, with type $B$ replaced throughout by type $D$. The only modification is in formula~\eqref{eq_B4_-1}: the inequality $\frac{m}{2}\geqslant l_n^{[m]}$ is replaced by $l_n^{[m]}+l_{n-1}^{[m]}\leqslant m$.
\end{proof}

By Proposition \ref{prop_D1}, the action of the local generators $\mathbf{t}_i \in \mathcal{C}_N$ on $\max \Cr{B}_{S}^{\otimes N}$ induces, via the bijection $\Cr{K}^{D}_N$, an action of $\mathbf{t}_i$ on the set $\max \mathfrak{T}(N,n)$, which by Proposition \ref{prop_D2} coincides with the set $\operatorname{SSSYT}^{D}(N, n)^t$. Our goal is to describe the latter explicitly and thereby present a combinatorial interpretation of the action of $\mathbf{t}_i$ on $\max \Cr{B}_{S}^{\otimes N}$.

To understand the cactus group action, we first describe the action of a single root operator.

\begin{figure}[htbp]
  \centering
  \begin{tikzpicture}[
      cell/.style={draw, minimum size=0.6cm, inner sep=0pt, anchor=south west},
      redcell/.style={cell, fill=red!25},
      shaded pattern/.style={pattern=north east lines, pattern color=gray!60},
      numhi/.style={font=\small\bfseries, text=red!70!black},
      rowlabel/.style={font=\scriptsize, anchor=east},
  ]


    \fill[shaded pattern] (0,3.0) -- (1.8,3.0) -- (1.8,3.6) -- (2.4,3.6) -- (2.4,4.2) -- (0,4.2) -- cycle;
    \draw (0,3.0) -- (1.8,3.0) -- (1.8,3.6) -- (2.4,3.6) -- (2.4,4.2) -- (0,4.2) -- cycle;

    \node[redcell] at (2.4, 3.6) {};
    \node[numhi] at (2.4+0.3, 3.9) {$N$};
    \node[redcell] at (1.8, 3.0) {};
    \node[numhi] at (1.8+0.3, 3.3) {$N$};

    \node[rowlabel] at (-0.1, 3.9) {$1$};
    \node[rowlabel] at (-0.1, 3.3) {$2$};

    \node[fill=white, inner sep=1pt, font=\scriptsize] at (1.0, 3.7) {$N{-}1$ cells};

    \node[cell] at (0, 2.4) {};
    \node[cell] at (0.6, 2.4) {};
    \node[cell] at (1.2, 2.4) {};
    \node[cell] at (0, 1.8) {};
    \node[cell] at (0.6, 1.8) {};

    \draw[->, thick] (3.2, 3.3) -- (4.4, 3.3);
    \node at (3.8, 3.65) {$\tilde e_n$};

    \begin{scope}[xshift=5.2cm]

      \fill[shaded pattern] (0,3.0) -- (1.8,3.0) -- (1.8,3.6) -- (2.4,3.6) -- (2.4,4.2) -- (0,4.2) -- cycle;
      \draw (0,3.0) -- (1.8,3.0) -- (1.8,3.6) -- (2.4,3.6) -- (2.4,4.2) -- (0,4.2) -- cycle;

      \node[rowlabel] at (-0.1, 3.9) {$1$};
      \node[rowlabel] at (-0.1, 3.3) {$2$};

      \node[fill=white, inner sep=1pt, font=\scriptsize] at (1.0, 3.7) {$N{-}1$ cells};

      \node[cell] at (0, 2.4) {};
      \node[cell] at (0.6, 2.4) {};
      \node[cell] at (1.2, 2.4) {};
      \node[cell] at (0, 1.8) {};
      \node[cell] at (0.6, 1.8) {};

    \end{scope}

  \end{tikzpicture}
  \caption{Action of $\tilde e_n$ for $j = n$. The shaded cells are the $N-1$ cells in the first two rows.}
  \label{fig:action-en-D}
\end{figure}
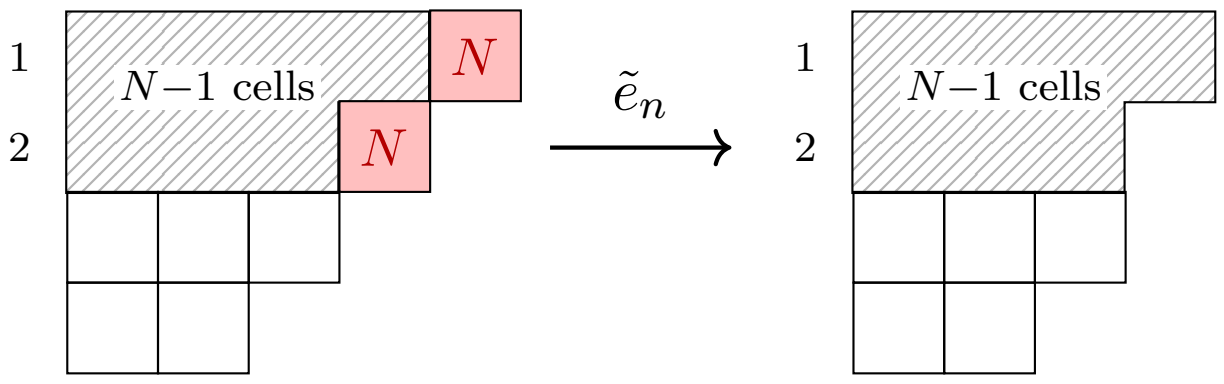

\begin{proposition}
\label{prop_D3}
Let $y=(D^1,\ldots,D^{N-1},D^N)\in\mathfrak T(N,n)$ be such that
\[
(D^1,\ldots,D^{N-1})\in\max\mathfrak T(N-1,n).
\]
The action of the root operator $\tilde e_j$ on $y$ is defined as follows.

\begin{description}
  \item[Case $j\ne n$.]
  If
  \[
  D^{N-1}_{n-j+1}=D^{N-1}_{n-j},
  \]
  i.e.\ the numbers of cells with labels less than $N$ in rows $n-j+1$ and $n-j$ coincide, and
  \begin{itemize}
    \item there is a cell containing $N$ in row $n-j+1$,
    \item there is no cell containing $N$ in row $n-j$,
  \end{itemize}
  then $\tilde e_j y$ is obtained by moving the cell containing $N$ from row $n-j+1$ up to row $n-j$. Otherwise, $\tilde e_j y=0$.

  \item[Case $j=n$.]
  If
  \[
  D^{N-1}_1 + D_2^{N-1}=N-1.
  \]
  and there are cells containing $N$ in both the first and second rows, then $\tilde e_n y$ is obtained by removing them, see figure \ref{fig:action-en-D}. Otherwise, $\tilde e_n y=0$.
\end{description}

Here $0$ is the zero element of the crystal $\mathfrak T(N,n)$.
\end{proposition}

\begin{proof}
The case $j \neq n$ is analogous to the corresponding case in Proposition~\ref{prop_B3}, so we only consider $j = n$. The conditions
\[
\varepsilon_n(\mu_N) = 1
\quad\text{and}\quad
\varphi_n(\mu_1, \ldots, \mu_{N-1}) = \lambda^{(n)} = 0
\]
are equivalent to
\[
l_{n-1}^{[N-1]} + l_n^{[N-1]} = N-1,
\qquad
(l_n^{[N-1]} - l_n^{[N]}) + (l_{n-1}^{[N-1]} - l_{n-1}^{[N]}) = -2.
\]
The first equality says that there are exactly $N-1$ cells in the first two rows of $D^{N-1}$. The second equality implies that there are cells containing $N$ in both the first and second rows of $y$ (exactly one in each row).

In this case,
\[
\tilde e_n (\mu_1, \ldots, \mu_{N-1}, \mu_N)
= (\mu_1, \ldots, \mu_{N-1}, \tilde e_n \mu_N)
= (\mu_1, \ldots, \mu_{N-1}, \mu_N + \alpha_n)
= a'.
\]
Therefore,
\[
\tilde e_n \cdot y = \Cr{K}_N^{D}(a') = (D^1, \ldots, D^{N-1}, (D^N)^{*}),
\]
where $(D^{N})^* = (l_n^{[N]}(a'), \ldots, l_{1}^{[N]}(a'))$. From equation \eqref{eq_B4.0} we obtain
\[
\sum_{i=1}^{n}(l_i^{[N]}(a) - l_i^{[N]}(a')) \xi_i = \alpha_n.
\]
Since $\alpha_n = \xi_{n-1}+ \xi_n$, it follows that
\[
l_i^{[N]}(a') = l_{i}^{[N]}(a) \quad (i \neq n-1, n),
\]
\[
l_n^{[N]}(a') = l_{n}^{[N]}(a)-1,
\qquad
l_{n-1}^{[N]}(a') = l_{n-1}^{[N]}(a)-1.
\]
Thus $(D^{N})^*$ is obtained from $D^N$ by removing one cell from the first row and one cell from the second row.
\end{proof}

Using Proposition \ref{prop_D3} as a key lemma, we obtain the following description of the action of $\mathbf{t}_i$.

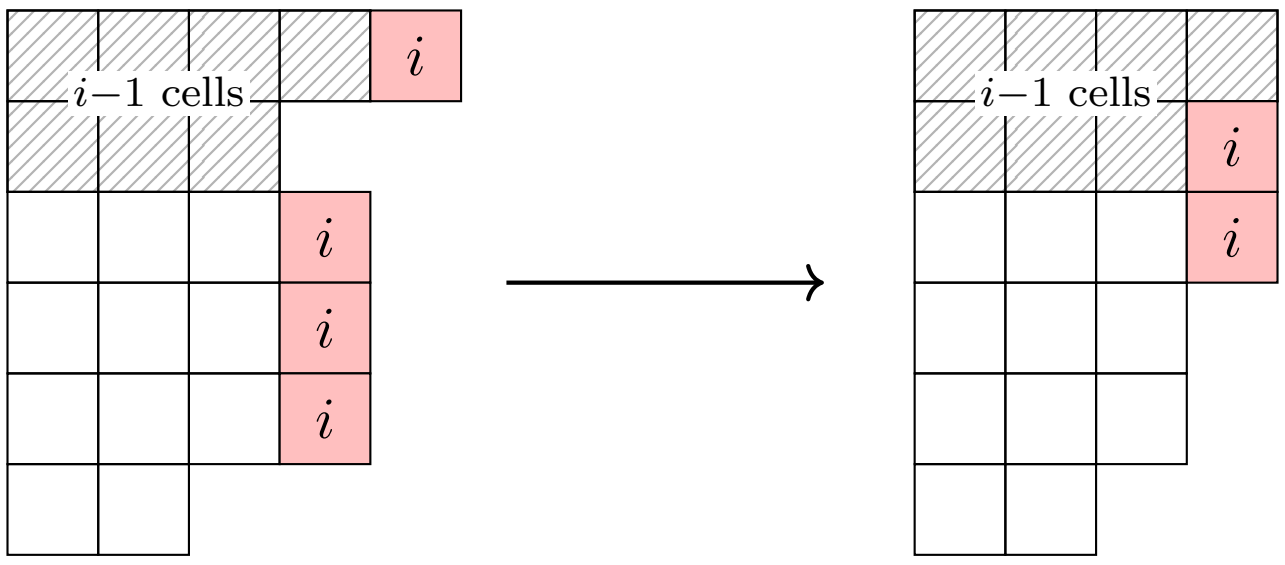
\begin{figure}[htbp]
  \centering
  \begin{tikzpicture}[
      cell/.style={draw, minimum size=0.6cm, inner sep=0pt, anchor=south west},
      redcell/.style={cell, fill=red!25},
  ]


    \fill[pattern=north east lines, pattern color=gray!60]
      (0,3.0) -- (1.8,3.0) -- (1.8,3.6) -- (2.4,3.6) -- (2.4,4.2) -- (0,4.2) -- cycle;
    \draw (0,3.0) -- (1.8,3.0) -- (1.8,3.6) -- (2.4,3.6) -- (2.4,4.2) -- (0,4.2) -- cycle;

    \draw (0,3.6) rectangle (0.6,4.2);
    \draw (0.6,3.6) rectangle (1.2,4.2);
    \draw (1.2,3.6) rectangle (1.8,4.2);
    \draw (1.8,3.6) rectangle (2.4,4.2);
    \draw[fill=red!25] (2.4,3.6) rectangle (3.0,4.2);
    \node at (2.7,3.9) {$i$};

    \draw (0,3.0) rectangle (0.6,3.6);
    \draw (0.6,3.0) rectangle (1.2,3.6);
    \draw (1.2,3.0) rectangle (1.8,3.6);

    \draw (0,2.4) rectangle (0.6,3.0);
    \draw (0.6,2.4) rectangle (1.2,3.0);
    \draw (1.2,2.4) rectangle (1.8,3.0);
    \draw[fill=red!25] (1.8,2.4) rectangle (2.4,3.0);
    \node at (2.1,2.7) {$i$};

    \draw (0,1.8) rectangle (0.6,2.4);
    \draw (0.6,1.8) rectangle (1.2,2.4);
    \draw (1.2,1.8) rectangle (1.8,2.4);
    \draw[fill=red!25] (1.8,1.8) rectangle (2.4,2.4);
    \node at (2.1,2.1) {$i$};

    \draw (0,1.2) rectangle (0.6,1.8);
    \draw (0.6,1.2) rectangle (1.2,1.8);
    \draw (1.2,1.2) rectangle (1.8,1.8);
    \draw[fill=red!25] (1.8,1.2) rectangle (2.4,1.8);
    \node at (2.1,1.5) {$i$};

    \draw (0,0.6) rectangle (0.6,1.2);
    \draw (0.6,0.6) rectangle (1.2,1.2);

    \node[fill=white, inner sep=1pt, font=\scriptsize] at (1.0,3.65) {$i{-}1$ cells};

    \begin{scope}[xshift=6cm]

      \fill[pattern=north east lines, pattern color=gray!60]
        (0,3.0) -- (1.8,3.0) -- (1.8,3.6) -- (2.4,3.6) -- (2.4,4.2) -- (0,4.2) -- cycle;
      \draw (0,3.0) -- (1.8,3.0) -- (1.8,3.6) -- (2.4,3.6) -- (2.4,4.2) -- (0,4.2) -- cycle;

      \draw (0,3.6) rectangle (0.6,4.2);
      \draw (0.6,3.6) rectangle (1.2,4.2);
      \draw (1.2,3.6) rectangle (1.8,4.2);
      \draw (1.8,3.6) rectangle (2.4,4.2);

      \draw (0,3.0) rectangle (0.6,3.6);
      \draw (0.6,3.0) rectangle (1.2,3.6);
      \draw (1.2,3.0) rectangle (1.8,3.6);
      \draw[fill=red!25] (1.8,3.0) rectangle (2.4,3.6);
      \node at (2.1,3.3) {$i$};

      \draw (0,2.4) rectangle (0.6,3.0);
      \draw (0.6,2.4) rectangle (1.2,3.0);
      \draw (1.2,2.4) rectangle (1.8,3.0);
      \draw[fill=red!25] (1.8,2.4) rectangle (2.4,3.0);
      \node at (2.1,2.7) {$i$};

      \draw (0,1.8) rectangle (0.6,2.4);
      \draw (0.6,1.8) rectangle (1.2,2.4);
      \draw (1.2,1.8) rectangle (1.8,2.4);

      \draw (0,1.2) rectangle (0.6,1.8);
      \draw (0.6,1.2) rectangle (1.2,1.8);
      \draw (1.2,1.2) rectangle (1.8,1.8);

      \draw (0,0.6) rectangle (0.6,1.2);
      \draw (0.6,0.6) rectangle (1.2,1.2);

      \node[fill=white, inner sep=1pt, font=\scriptsize] at (1.0,3.65) {$i{-}1$ cells};

    \end{scope}

    \draw[->, thick] (3.3, 2.4) -- (5.4, 2.4);
    \node at (4.35, 2.7) {};

  \end{tikzpicture}
  \caption{Illustration of Case 2}
  \label{fig:corD1-case1}
\end{figure}

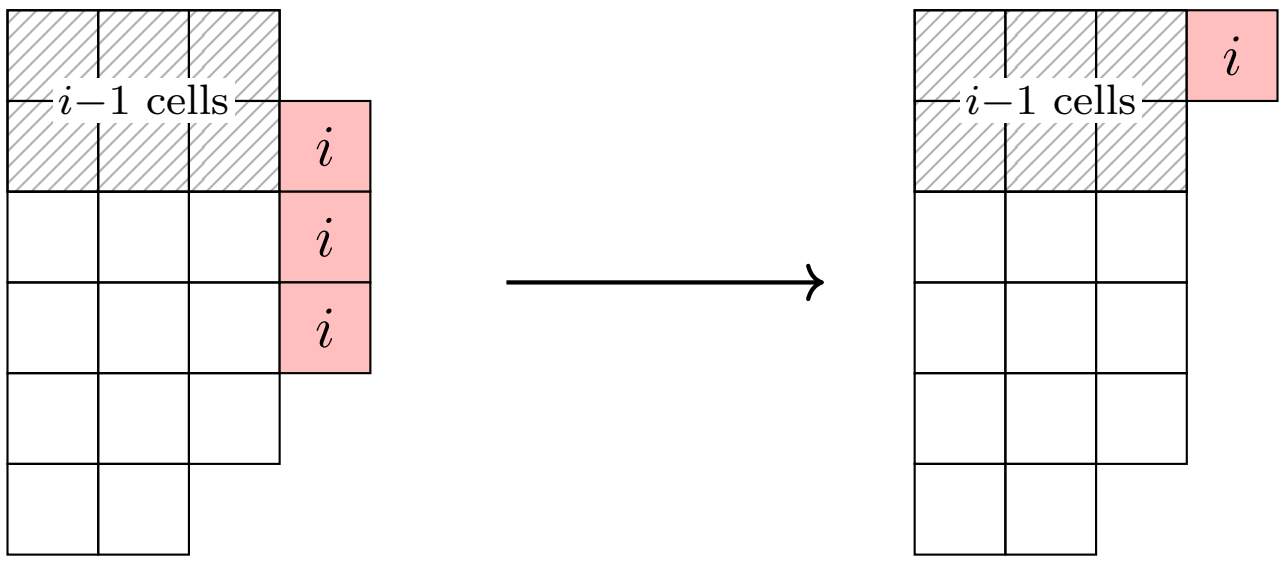
\begin{figure}[htbp]
  \centering
  \begin{tikzpicture}[
      cell/.style={draw, minimum size=0.6cm, inner sep=0pt, anchor=south west},
      redcell/.style={cell, fill=red!25},
  ]


    \fill[pattern=north east lines, pattern color=gray!60]
      (0,3.0) rectangle (1.8,4.2);
    \draw (0,3.0) rectangle (1.8,4.2);

    \draw (0,3.6) rectangle (0.6,4.2);
    \draw (0.6,3.6) rectangle (1.2,4.2);
    \draw (1.2,3.6) rectangle (1.8,4.2);

    \draw (0,3.0) rectangle (0.6,3.6);
    \draw (0.6,3.0) rectangle (1.2,3.6);
    \draw (1.2,3.0) rectangle (1.8,3.6);
    \draw[fill=red!25] (1.8,3.0) rectangle (2.4,3.6);
    \node at (2.1,3.3) {$i$};

    \draw (0,2.4) rectangle (0.6,3.0);
    \draw (0.6,2.4) rectangle (1.2,3.0);
    \draw (1.2,2.4) rectangle (1.8,3.0);
    \draw[fill=red!25] (1.8,2.4) rectangle (2.4,3.0);
    \node at (2.1,2.7) {$i$};

    \draw (0,1.8) rectangle (0.6,2.4);
    \draw (0.6,1.8) rectangle (1.2,2.4);
    \draw (1.2,1.8) rectangle (1.8,2.4);
    \draw[fill=red!25] (1.8,1.8) rectangle (2.4,2.4);
    \node at (2.1,2.1) {$i$};

    \draw (0,1.2) rectangle (0.6,1.8);
    \draw (0.6,1.2) rectangle (1.2,1.8);
    \draw (1.2,1.2) rectangle (1.8,1.8);

    \draw (0,0.6) rectangle (0.6,1.2);
    \draw (0.6,0.6) rectangle (1.2,1.2);

    \node[fill=white, inner sep=1pt, font=\scriptsize] at (0.9,3.6) {$i{-}1$ cells};

    \begin{scope}[xshift=6cm]

      \fill[pattern=north east lines, pattern color=gray!60]
        (0,3.0) rectangle (1.8,4.2);
      \draw (0,3.0) rectangle (1.8,4.2);

      \draw (0,3.6) rectangle (0.6,4.2);
      \draw (0.6,3.6) rectangle (1.2,4.2);
      \draw (1.2,3.6) rectangle (1.8,4.2);
      \draw[fill=red!25] (1.8,3.6) rectangle (2.4,4.2);
      \node at (2.1,3.9) {$i$};

      \draw (0,3.0) rectangle (0.6,3.6);
      \draw (0.6,3.0) rectangle (1.2,3.6);
      \draw (1.2,3.0) rectangle (1.8,3.6);

      \draw (0,2.4) rectangle (0.6,3.0);
      \draw (0.6,2.4) rectangle (1.2,3.0);
      \draw (1.2,2.4) rectangle (1.8,3.0);

      \draw (0,1.8) rectangle (0.6,2.4);
      \draw (0.6,1.8) rectangle (1.2,2.4);
      \draw (1.2,1.8) rectangle (1.8,2.4);

      \draw (0,1.2) rectangle (0.6,1.8);
      \draw (0.6,1.2) rectangle (1.2,1.8);
      \draw (1.2,1.2) rectangle (1.8,1.8);

      \draw (0,0.6) rectangle (0.6,1.2);
      \draw (0.6,0.6) rectangle (1.2,1.2);

      \node[fill=white, inner sep=1pt, font=\scriptsize] at (0.9,3.6) {$i{-}1$ cells};

    \end{scope}

    \draw[->, thick] (3.3, 2.4) -- (5.4, 2.4);
    \node at (4.35, 2.7) {};

  \end{tikzpicture}
  \caption{Illustration of Case 1}
  \label{fig:corD1-case1-odd}
\end{figure}

\begin{corollary}
\label{cor_D1}
Let $y = (D^{1}, \ldots, D^{N}) \in \max \mathfrak{T}(N, n)$. Then
\[
\mathbf{t}_i \cdot y = (D^{1}, \ldots, D^{i-1}, (D^{i})^*, D^{i+1}, \ldots, D^N),
\]
where the tableau $\tilde y^{*} = (D^{1}, \ldots, D^{i-1}, (D^{i})^*) \in \max \mathfrak{T}(i, n)$ is obtained from
\[
\tilde y =\bigl(D^{1}, \ldots, D^{i-1}, D^{i-1} + D^{i+1}-D^{i}\bigr) \in \mathfrak{T}(i, n)
\]
by the following procedure. First, move all cells labelled $i$ in $\tilde y$ upward as far as possible within their columns. Then, if the number of cells in the first two rows of $\tilde y$ with labels $\leqslant i$ is exactly $i+1$, distinguish two cases according to the distribution of the cells between the first and second rows:
\begin{enumerate}
    \item[1.] If the numbers of such cells in the first and second rows of $\tilde y$ are equal, then delete all cells containing $i$ from the last column of $\tilde y$ if their number is even; otherwise, delete all such cells from the last column of $\tilde y$ except the one in the first row, see figure \ref{fig:corD1-case1-odd}
    \item[2.] If the numbers of such cells in the first and second rows of $\tilde y$ are different, then, delete the cell containing $i$ from the first row, then delete the cell containing $i$ from the second row, and finally move all remaining cells containing $i$ upward as far as possible within their columns, see figure \ref{fig:corD1-case1}.
\end{enumerate}
\end{corollary}

\begin{proof}
The proof is analogous to the one of Corollary \ref{cor_B1}. The only real difference is the behavior under the action of the root operator $\tilde e_n$. The description given in Corollary \ref{cor_D1} matches the one in Proposition \ref{prop_D3}. Indeed, to obtain the highest weight element of the connected component of
\[
y'=\bigl(D^{1}, \ldots, D^{i-1}, D^{i-1} + D^{i+1}-D^{i}\bigr)
\]
in $\mathfrak{T}(i, n)$, one first moves all cells labelled $i$ upward as far as possible within their columns, using the operators $\tilde e_j$ with $j \neq n$. Then if the total number of cells in the first two rows is exactly $i+1$, it follows that each of these rows contains exactly one cell labelled $i$. Using $\tilde e_n$, we delete these $2$ cells, and then again move the remaining cells labelled $i$ upward within their columns (in first case we might need to repeat this operation couple of times). At the end, the resulting tableau is semistandard, and its first two rows contain at most $i$ cells. Since the subtableau consisting of cells with labels less than $i$ is already a transposed short semistandard Young tableau of type $D$ and is left untouched by this process (we only move or delete cells labelled $i$, according to Proposition~\ref{prop_D3}), it follows that the whole tableau is a transposed short semistandard Young tableau of type $D$.

\end{proof}

As proved earlier, the set $\max \mathfrak{T}(N, n)$ equals the set $\operatorname{SSSYT}^D(N,n)^t$. The next theorem expresses the action of the local generators $\mathbf{t}_i$ of the cactus group $\mathcal{C}_N$ on $\max \mathfrak{T}(N,n)$ via the Bender--Knuth involution of type $D$ on short semistandard Young tableaux, see Subsection \ref{Bender-Knuth}.

\begin{theorem}
\label{th_D1}
Let $y \in \max \mathfrak{T}(N, n)$. Then
\[
(\mathbf{t}_i \cdot y)^{t} = \tau_i^D(y^{t}),
\]
where $\tau_i^{D}$ denotes the Bender--Knuth involution on short semistandard Young tableaux of type $D$ defined in Subsection \ref{Bender-Knuth}.
\end{theorem}

\begin{proof}
The statement follows from Corollary \ref{cor_D1} together with the explicit description of the involution $\tau_i^{D}$ from subsection \ref{Bender-Knuth}. It is similar to the proof of the theorem \ref{th_B1}.
\end{proof}

Theorem \ref{th_D1} provides a combinatorial interpretation of the action of the local generators $\mathbf{t}_i$ on $\max \Cr{B}_{S}^{\tens N}$.

\section{Coordinate formulas for the local action.}
\label{coordinate_formulas}
In this section we shall give the precise formulas for the action of local generators $\mathbf{t}_i \in \Cr{C}_N$  on the $N$-th tensor power of a generalized minuscule crystal $\Cr{B}_{msq}^{\tens N}$ in case $\mathfrak{g} = A_n, B_n, C_n$.

\subsection{Free intervals}

Throughout this section $\mathfrak{g}$ is a complex semisimple Lie algebra, and $I$ denotes the set of vertices of its Dynkin diagram. For a weight $\nu \in P$, write
\[
\nu = \sum_{i \in I} \nu^{(i)} \Lambda_i,
\qquad
\nu^{(i)} := \langle \nu, \alpha^{\vee}_i\rangle.
\]

\begin{definition}
\label{def_4.1}
Let $\Cr{B}_{msq}$ be a generalized minuscule crystal. For a pair $(\lambda, \mu)$, where $\lambda \in P_+$ and $\mu \in \Cr{B}_{msq}$, we define \textbf{the set of free intervals} denoted by $\mathfrak{F}_{\lambda,\mu}$. A \textbf{free interval} is a pair $(F, \theta)$, where $F$ is a maximal (with respect to inclusion) subset of $I$ satisfying the following conditions:
\begin{itemize}
    \item $\lambda^{(i)} = 0$ for all $i \in F$;
    \item the vertices corresponding to the simple roots $\{\alpha_i \mid i \in F\}$ form a connected subdiagram of the Dynkin diagram of $\mathfrak{g}$,
\end{itemize}
and $\theta : F \to \{0, \pm 1\}$ is the map defined by $\theta(i) = \mu^{(i)}$.
\end{definition}

\begin{definition}
\label{def_4.2}
We say that a free interval $(F, \theta) \in \mathfrak{F}_{\lambda, \mu}$ is \textbf{positive} if $\theta(i) \geqslant 0$ for all $i \in F$. Otherwise we call $(F,\theta)$ \textbf{negative}. We denote the set of negative free intervals by $\mathfrak{F}_{\lambda, \mu}^{-}$. We say that a free interval $(F, \theta)$ is \textbf{non-degenerate} if $\theta \not \equiv 0$.  Any negative free interval is non-degenerate. 
\end{definition}

From now on we assume that $\mathfrak{g}$ is one of the classical Lie algebras $A_n$, $B_n$, $C_n$, $D_n$, so that $I = \{1, 2, \ldots, n\}$. For a free interval $(F,\theta) \in \mathfrak{F}_{\lambda,\mu}$, we denote by $F_{\min}$ the minimal index in $F$ and by $F_{\max}$ the maximal index in $F$.

\begin{definition}
\label{def_4.3}
The \textbf{type of a free interval} $(F, \theta) \in \mathfrak{F}_{\lambda, \mu}$ is the type of the Dynkin diagram of the semisimple Lie subalgebra $\mathfrak{g}_F \subset \mathfrak{g}$ associated with $F$, see Definition \ref{def_1.5}.
\end{definition}

We denote by $\mathfrak{F}^{X}_{\lambda, \mu}$ the subset of free intervals of type $X \in \{A, B, C, D\}$ in $\mathfrak{F}_{\lambda, \mu}$. Clearly,
\[
\mathfrak{F}_{\lambda, \mu} = \mathfrak{F}^{A}_{\lambda, \mu} \cup \mathfrak{F}^{B}_{\lambda, \mu} \cup \mathfrak{F}^{C}_{\lambda,\mu} \cup \mathfrak{F}^{D}_{\lambda,\mu}.
\]
The set of negative free intervals of type $X$ in $\mathfrak{F}_{\lambda, \mu}$ is denoted by ${\mathfrak{F}_{\lambda, \mu}^{X}}^{-}$. 
\begin{remark}
\label{rem_4.1}
If $\mathfrak{g} = A_n$, then $\mathfrak{F}_{\lambda, \mu} = \mathfrak{F}^{A}_{\lambda, \mu}$. Otherwise $\mathfrak{F}_{\lambda, \mu} = \mathfrak{F}^{A}_{\lambda, \mu} \cup \mathfrak{F}^{X}_{\lambda, \mu}$, where $X \in \{B,C,D\}$ is the type of $\mathfrak{g}$.
\end{remark}


\subsection{Cases $\mathfrak{g} = A_n, B_n, C_n$}

In this subsection we consider the case $\mathfrak{g} = A_n, B_n, C_n$ and compute the highest weight element of the connected component of $(b_\lambda, \mu)$ in $\Cr{B}_\lambda \tens \Cr{B}_{msq}$, for arbitrary $\lambda \in P_+$ and $\mu \in \Cr{B}_{msq}$.

\begin{notation}
For a negative free interval $(F, \theta) \in \mathfrak{F}_{\lambda, \mu}^{-}$, let $j_{\min}$ (resp.\ $j_{\max}$) be the smallest (resp.\ largest) index $j \in F$ with $\theta(j) \neq 0$, and set
\[
\theta_{\min} := \theta(j_{\min}), \qquad \theta_{\max} := \theta(j_{\max}), \qquad \theta_{sum} := \sum_{i \in F} \theta(i).\
\]
\end{notation}

\begin{definition}
\label{def_4.4}
For a non-degenerate free interval $(F, \theta) \in \mathfrak{F}_{\lambda, \mu}$, define the \textbf{center of mass}, denoted by $\mathbf{c}_{(F, \theta)}$, by
\begin{equation}
\label{formula_0}
    \mathbf{c}_{(F, \theta)} =
    \begin{cases}
    \displaystyle\sum_{j \in F} \theta(j) \cdot j - \min(0, \theta_{\max}) (F_{\max} + 1) - \min(0, \theta_{\min})(F_{\min} - 1), & \text{if } (F, \theta) \in \mathfrak{F}_{\lambda, \mu}^{A}; \\[2mm]
    F_{\max}, & \text{if } (F, \theta) \in \mathfrak{F}_{\lambda, \mu}^{B}; \\[1mm]
    F_{\min}, & \text{if } (F, \theta) \in \mathfrak{F}_{\lambda, \mu}^{C}.
    \end{cases}
\end{equation}
\end{definition}

\begin{proposition}
\label{prop_4.2}
Let $\mathfrak{g}$ be one of the Lie algebras $A_n$, $B_n$, $C_n$. Let $\Cr{B}_{msq}$ be a generalized minuscule crystal and let $\mu \in \Cr{B}_{msq}$. Also let $\lambda \in P_+$ be a dominant integral weight.

For a negative free interval $(F, \theta) \in \mathfrak{F}_{\lambda, \mu}^{-}$, recall that $\Cr{B}_{msq}^{F}$ is the $\mathfrak{g}_F$-crystal obtained from $\Cr{B}_{msq}$ by restriction to the associated semisimple Lie subalgebra $\mathfrak{g}_F \subset \mathfrak{g}$ (see Definition \ref{def_1.5}), and that $\operatorname{wt}_F$ denotes its weight map. Then
\[
\operatorname{wt}_F\big(\mathbf{hwe}(\Cr{B}_{msq}^{F}, \mu)\big) = \Lambda^{F}_{\mathbf{c}_{(F, \theta)}}.
\]
Here $\Lambda_i^{F} \in P_F$ denotes the restriction of the fundamental weight $\Lambda_i \in P$ to the Cartan subalgebra $\mathfrak{h}_F$.
\end{proposition}

\begin{proof}
First, any connected component of $\Cr{B}_{msq}^{F}$ is a minuscule $\mathfrak{g}_F$-crystal. Indeed, for any $\mu \in \Cr{B}_{msq}$, the restriction $\operatorname{res}_F(\mu) \in P_F$ is a minuscule weight of $\mathfrak{g}_F$. Hence, every element of $\Cr{B}_{msq}^{F}$ has a minuscule weight.

We consider three cases.

If $(F, \theta) \in \mathfrak{F}_{\lambda, \mu}^{B}$ (resp.\ $(F, \theta) \in \mathfrak{F}_{\lambda, \mu}^{C}$), then by the classification of dominant minuscule weights there is a unique minuscule crystal in the category of $\mathfrak{g}_F$-crystals, namely $ \Cr{B}_{\Lambda_{F_{\max}}^{F}}$ (resp.\ $\Cr{B}_{\Lambda_{F_{\min}}^{F}}$). Thus the highest weight element of the connected component containing $\mu \in \Cr{B}^{F}_{msq}$ has weight $\Lambda_{F_{\max}}^{F} = \Lambda^{F}_{\mathbf{c}_{(F,\theta)}}$ (resp.\ $\Lambda_{F_{\min}}
^{F} = \Lambda^{F}_{\mathbf{c}_{(F, \theta)}}$).

It remains to consider the case $(F, \theta) \in \mathfrak{F}_{\lambda, \mu}^{A}$. By the classification of dominant minuscule weights, the connected component of $\Cr{B}_{msq}^{F}$ containing $\mu$ is isomorphic to some $\Cr{B}_{\Lambda_i^{F}}$ with $i \in F$. Hence
\[
\operatorname{wt}_F(\mathbf{hwe}(\Cr{B}_{msq}^{F}, \mu)) = \Lambda_i^{F}
\]
for some $i \in F$. We show that $i = \mathbf{c}_{(F,\theta)}$.

Let $\mu' := \tilde e_j \mu$ for some $j \in F$ with $\theta(j) = -1$. Clearly $\mathbf{hwe}(\Cr{B}_{msq}^{F}, \mu) = \mathbf{hwe}(\Cr{B}_{msq}^{F}, \mu')$. For $\mathfrak{g} = A_n$ we have
\[
\alpha_j = -\Lambda_{j-1} + 2 \Lambda_j - \Lambda_{j+1},
\]
where we set $\Lambda_0 = \Lambda_{n+1} = 0$. Therefore
\begin{equation} \label{formula_1}
\operatorname{wt}_{F}(\mu') = \operatorname{res}_{F}(\mu') = \operatorname{res}_F(\mu) - \Lambda_{j-1}^{F} + 2\Lambda_{j}^{F} - \Lambda_{j+1}^{F}.
\end{equation}
Let $(F, \theta') \in \mathfrak{F}_{\lambda, \mu'}$ be the free interval with the same underlying set $F$ as $(F,\theta)$. Such an interval exists, since the underlying sets of free intervals depend only on $\lambda$. We claim that $\mathbf{c}_{(F, \theta)} = \mathbf{c}_{(F, \theta')}$.

If $j \neq F_{\min}, F_{\max}$, then $\theta_{\min} = \theta'_{\min}$ and $\theta_{\max} = \theta'_{\max}$, and $j-1, j, j+1 \in F$. Hence, by \eqref{formula_0} and \eqref{formula_1},
\[
\mathbf{c}_{(F, \theta)} - \mathbf{c}_{(F, \theta')} = \sum_{i \in F} (\theta(i) - \theta'(i)) \cdot i = (j-1) - 2j + (j+1) = 0.
\]
If $j = F_{\min}$ (resp.\ $j = F_{\max}$), then $\theta(F_{\min}) = -1$ (resp.\ $\theta(F_{\max}) = -1$), so $\theta_{\min} = \theta(F_{\min})$ (resp.\ $\theta_{\max} = \theta(F_{\max})$), while $\theta'_{\min} = \theta'(F_{\min}) = 1$ (resp.\ $\theta'_{\max} = \theta'(F_{\max}) = 1$). Hence, by \eqref{formula_0} and \eqref{formula_1},
\[
\mathbf{c}_{(F, \theta)} - \mathbf{c}_{(F, \theta')} = \sum_{i \in F} (\theta(i) - \theta'(i))\cdot i + \delta_{j, F_{\min}} (F_{\min} - 1) + \delta_{j, F_{\max}} (F_{\max} + 1) = 0.
\]

Now applying a composition of crystal operators $\tilde e_i$, $i \in F$, to $\mu \in \Cr{B}_{msq}^{F}$, we eventually obtain the highest weight element $\mu^{*} := \mathbf{hwe}(\Cr{B}_{msq}^{F}, \mu)$. Let $(F, \theta^{*}) \in \mathfrak{F}_{\lambda, \mu^{*}}$ be the free interval with the same underlying set $F$. Applying the argument above repeatedly, we conclude that $\mathbf{c}_{(F, \theta)} = \mathbf{c}_{(F, \theta^{*})}$. On the other hand, as noted above, $\operatorname{wt}_F(\mu^*) = \Lambda_k^{F}$ for some $k \in F$, and by \eqref{formula_0} we have $\mathbf{c}_{(F, \theta^{*})} = k$. Therefore
\[
\operatorname{wt}_F\big(\mathbf{hwe}(\Cr{B}_{msq}^{F}, {\mu})\big) = \operatorname{wt}_F({\mu^*}) = \Lambda^{F}_{\mathbf{c}_{(F, \theta^{*})}} = \Lambda_{\mathbf{c}_{(F, \theta)}}^{F},
\]
as desired.
\end{proof}

\begin{theorem}
\label{th_4.1}
Let $\mathfrak{g}$ be one of the classical Lie algebras $A_n, B_n, C_n$. Let $\mu$ be an element of a generalized minuscule crystal $\Cr{B}_{msq}$, let $\lambda \in P_+$, and let $b_{\lambda}$ denote the highest weight element of the highest weight crystal $\Cr{B}_{\lambda}$. Then
\[
\mathbf{hwe}( \Cr{B}_\lambda \tens \Cr{B}_{msq}, b_\lambda \tens \mu) = b_\lambda \tens \mu^{*},
\]
where
\begin{equation}
\label{formula_-1}
\begin{split}
    \mu^{*} &= \mu - \sum_{(F,\theta) \in \mathfrak{F}_{\lambda, \mu}^{-}} \Big(\sum_{j \in F} \theta{(j)} \Lambda_j - \Lambda_{\mathbf{c}_{(F, \theta)}}\Big) - \\ - \sum_{(F, \theta) \in {\mathfrak{F}^{A,B}_{\lambda, \mu}}^{-}} \min(0, \theta_{\max}) \cdot \langle \alpha_{F_{\max}}, \alpha^{\vee}_{F_{\max} + 1}  \rangle \Lambda_{{F}_{\max}+1} &+ \min(0, \theta_{\min}) \cdot \langle \alpha_{F_{\min}}, \alpha^{\vee}_{F_{\min} - 1}  \rangle \Lambda_{{F}_{\min}-1} - \\
    - \sum_{(F, \theta) \in {\mathfrak{F}^{C}_{\lambda, \mu}}^{-}} \min(0, \theta_{\max}) \cdot \langle \alpha_{F_{\max}}, \alpha^{\vee}_{F_{\max} + 1}  \rangle \Lambda_{{F}_{\max}+1} &+  (|\theta_{sum}|+ 1)\cdot \langle \alpha_{F_{\min}}, \alpha^{\vee}_{F_{\min} - 1}  \rangle \Lambda_{{F}_{\min}-1} 
\end{split}
\end{equation}
Here we assume that $\Lambda_{0} = \Lambda_{n+1} = 0$ and $\alpha_{0}^{\vee} = \alpha_{n+1}^{\vee} = 0$.
\end{theorem}

\begin{proof}
We prove the formula by induction on the number of negative free intervals $|\mathfrak{F}_{\lambda,\mu}^-|$. In the induction step we choose one negative interval $(F,\theta)$, apply the corresponding composition of root operators to $\mu$, and use the induction hypothesis.

\smallskip
\noindent\textit{Induction base.} Let $|\mathfrak{F}_{\lambda,\mu}^-| = 0$. Then for every free interval $(F, \theta) \in \mathfrak{F}_{\lambda, \mu}$ we have $\theta \geqslant 0$. Hence, for any $j \in \{1, \ldots, n\}$ we have $\langle \lambda +\mu, \alpha_j^{\vee}\rangle = \lambda^{(j)} + \mu^{(j)} \geqslant 0$, which means that $\lambda + \mu \in P_+$. Then Proposition \ref{prop_2.5} implies that $(b_\lambda, \mu)$ is a highest weight element in $\Cr{B}_{\lambda} \tens \Cr{B}_{msq}$ and $\mu^{*} =\mu$.

\smallskip
\noindent\textit{Induction hypothesis.} The theorem holds for $|\mathfrak{F}_{\lambda, \mu}^{-}| \leqslant k$.

\smallskip
\noindent\textit{Induction step.} We prove the theorem for $|\mathfrak{F}_{\lambda, \mu}^{-}| = k+1$. Consider a negative free interval $(F, \theta) \in \mathfrak{F}_{\lambda, \mu}^{-}$. Denote by $\mu'$ the element of $\Cr{B}_{msq}$ defined by $\mu' := \mathbf{hwe}(\Cr{B}_{msq}^{F}, \mu)$, and let $\tilde{\mathbf{e}}_{(F, \theta)}$ denote the composition of root operators $\tilde e_i$, $i \in F$, such that $\mu' = \tilde{\mathbf{e}}_{(F, \theta)} \mu$. Then
\[
\tilde{\mathbf{e}}_{(F, \theta)}(b_\lambda, \mu) = (b_\lambda, \tilde{\mathbf{e}}_{(F, \theta)}\mu) = (b_\lambda, \mu').
\]
The latter follows from the definition of the tensor product and the fact that $\varphi_i(b_\lambda) = \lambda^{(i)} = 0$ for any $i \in F$. Hence
\[
\mathbf{hwe}(\Cr{B}_{\lambda} \tens \Cr{B}_{msq}, b_\lambda \tens \mu) = \mathbf{hwe}(\Cr{B}_{\lambda} \tens \Cr{B}_{msq}, b_\lambda \tens \mu') = b_\lambda \tens \mu^{*}.
\]

Proposition \ref{prop_4.2} implies that
\[
\operatorname{wt}_F(\mu') = \operatorname{res}_F(\mu') = \sum_{i \in F} \mu'^{(i)} \Lambda_i^{F} = \Lambda_{\mathbf{c}_{(F, \theta)}}^{F}.
\]
Thus $\mu'^{(i)} = \delta_{i, \mathbf{c}_{(F, \theta)}}$ for all $i \in F$.

Recall that $\tilde{\mathbf{e}}_{(F, \theta)}$ contains only root operators $\tilde e_i$ with $i \in F$. Applying $\tilde e_i$ to an element of $\Cr{B}_{msq}$ adds $\alpha_i$ to it. Since $\mathfrak{g}$ is one of $A_n, B_n, C_n$, we have $\langle \alpha_i, \alpha_j^{\vee} \rangle \neq 0$ unless $j \in \{i-1, i, i+1\}$. Hence, for $i \notin F \cup \{F_{\max} + 1, F_{\min} - 1\}$, we have $\mu'^{(i)} = \mu^{(i)}$. Thus, to compute $\mu'$, it remains to determine the coefficients $\mu'^{(F_{\min} - 1)}$ and $\mu'^{(F_{\max} + 1)}$ (if $F_{\max} = n$ or $F_{\min} = 1$, these coefficients are $0$). Clearly,
\[
\mu'^{(F_{\min} - 1)} - \mu^{(F_{\min} - 1)} = m_{F_{\min}} \langle \alpha_{F_{\min}}, \alpha_{F_{\min}-1}^{\vee}\rangle,
\]
where $m_{F_{\min}}$ is the number of occurrences of $\tilde e_{F_{\min}}$ in the composition $\tilde{\mathbf{e}}_{(F, \theta)}$. One checks directly in concrete models for minuscule crystals that, unless $(F, \theta)$ is of type $C$, the operator $\tilde e_{F_{\min}}$ appears exactly once in $\tilde{\mathbf{e}}_{(F, \theta)}$ if $\theta_{\min} = -1$, and does not appear otherwise. Hence
\[
m_{F_{\min}} = - \min (0, \theta_{\min}).
\]
If $(F, \theta)$ is of type $C$, 
then $m_{F_{\min}} = |\theta_{sum}| + 1$.  The latter can be checked directly for the only nontrivial minuscule crystal $\Cr{B}_{\Lambda_1}$ in type $C$.  

Similarly,
\[
\mu'^{(F_{\max} + 1)} - \mu^{(F_{\max} + 1)} = m_{F_{\max}} \langle \alpha_{F_{\max}}, \alpha_{F_{\max}+1}^{\vee}\rangle,
\]
where $m_{F_{\max}} = - \min (0, \theta_{\max})$. The latter is true for the type $A$ intervals and for the other types we have $F_{\max} =n$, so $\alpha_{F_{\max} + 1}^{\vee} = 0$. Hence 
\begin{equation}\label{formula_4}
\begin{split}
\mu' - \mu &= \Lambda_{\mathbf{c}_{(F, \theta)}} - \sum_{i \in F} \theta(i) \Lambda_i - \\
&- \min (0, \theta_{\min})\langle \alpha_{F_{\min}}, \alpha_{F_{\min}-1}^{\vee}\rangle \Lambda_{F_{\min}-1} \\&- \min (0, \theta_{\max})\langle \alpha_{F_{\max}}, \alpha_{F_{\max}+1}^{\vee}\rangle \Lambda_{F_{\max}+1}
\end{split}
\end{equation}
if $(F, \theta) \notin \mathfrak{F}^{C}_{\lambda, \mu}$ and 

\begin{equation}\label{formula_4.1}
\begin{split}
\mu' - \mu &= \Lambda_{\mathbf{c}_{(F, \theta)}} - \sum_{i \in F} \theta(i) \Lambda_i - \\
&- (|\theta_{sum}| + 1)\langle \alpha_{F_{\min}}, \alpha_{F_{\min}-1}^{\vee}\rangle \Lambda_{F_{\min}-1}\\ &- \min (0, \theta_{\max})\langle \alpha_{F_{\max}}, \alpha_{F_{\max}+1}^{\vee}\rangle \Lambda_{F_{\max}+1}
\end{split}
\end{equation}

otherwise.  Here we used that $\theta(i) = \mu^{(i)}$ by definition.

Observe that
\begin{enumerate}
    \item $\mu'^{(i)} \geqslant 0$ for all $i \in F$;
    \item $\mu^{(j)} = \mu'^{(j)}$ for all $j \in G$, where $G$ is the underlying set of a free interval different from $(F,\theta)$.
\end{enumerate}
It follows that
\[
\mathfrak{F}_{\lambda,\mu'}^{-} = \mathfrak{F}_{\lambda, \mu}^{-} \setminus \{(F, \theta)\}.
\]
By the induction hypothesis,
\begin{equation} \label{formula_5}
\begin{split}
    \mu^{*}& = \mu' - \sum_{(F,\theta) \in \mathfrak{F}_{\lambda, \mu'}^{-}} \Big(\sum_{j \in F} \theta{(j)} \Lambda_j - \Lambda_{\mathbf{c}_{(F, \theta)}}\Big) - \\ - \sum_{(F, \theta) \in {\mathfrak{F}^{A,B}_{\lambda, \mu'}}^{-}} \min(0, \theta_{\max}) \cdot \langle \alpha_{F_{\max}}, \alpha^{\vee}_{F_{\max} + 1}  \rangle \Lambda_{{F}_{\max}+1} &+ \min(0, \theta_{\min}) \cdot \langle \alpha_{F_{\min}}, \alpha^{\vee}_{F_{\min} - 1}  \rangle \Lambda_{{F}_{\min}-1} - \\
    - \sum_{(F, \theta) \in {\mathfrak{F}^{C}_{\lambda, \mu'}}^{-}} \min(0, \theta_{\max}) \cdot \langle \alpha_{F_{\max}}, \alpha^{\vee}_{F_{\max} + 1}  \rangle \Lambda_{{F}_{\max}+1}& +  (|\theta_{sum}|+ 1)\cdot \langle \alpha_{F_{\min}}, \alpha^{\vee}_{F_{\min} - 1}  \rangle \Lambda_{{F}_{\min}-1}.  
\end{split}
\end{equation}
Adding \eqref{formula_4}  or \eqref{formula_4.1} to \eqref{formula_5} completes the induction step.
\end{proof}


\renewcommand\refname{References}

\end{document}